\documentclass[12pt]{amsart}

\usepackage[margin=1in]{geometry}

\usepackage{amsthm}
\usepackage{amsmath}
\usepackage{amssymb}
\usepackage{tikz}
\usetikzlibrary{matrix}
\usepackage{tikz-cd}
\usepackage{hyperref}
\usepackage{enumerate}
\usepackage{comment}
\usepackage{cleveref}
\usepackage{tikz-cd}
\usepackage{mathtools}

\newtheorem{theorem}{Theorem}[section]
\newtheorem{corollary}[theorem]{Corollary}
\newtheorem{lemma}[theorem]{Lemma}
\newtheorem{proposition}[theorem]{Proposition}
\numberwithin{equation}{section}
\newtheorem*{theorem*}{Theorem}

\theoremstyle{definition}
\newtheorem{remark}[theorem]{Remark}
\newtheorem{conjecture}{Conjecture}

\def\Z{\mathbb{Z}}
\def\Q{\mathbb{Q}}
\def\R{\mathbb{R}}
\def\C{\mathbb{C}}

\def\ind{{\rm ind}}

\DeclareSymbolFont{bbold}{U}{bbold}{m}{n}
\DeclareSymbolFontAlphabet{\mathbbold}{bbold}

\DeclareMathOperator{\Gal}{Gal}
\DeclareMathOperator{\Sur}{Sur}
\DeclareMathOperator{\Hom}{Hom}

\DeclareMathOperator{\Fr}{Fr}
\DeclareMathOperator{\disc}{disc}
\DeclareMathOperator{\Aut}{Aut}
\DeclareMathOperator{\Br}{Br}

\newcommand{\legendre}[2]{\genfrac{(}{)}{}{}{#1}{#2}}

\makeatletter
\def\l@subsection{\@tocline{2}{0pt}{2.5pc}{5pc}{}}
\def\l@subsubsection{\@tocline{3}{0pt}{4.5pc}{5pc}{}}
\makeatother

\title{On the number of octic $D_8$ fields with bounded discriminant containing $\Q(i)$}

\begin{document}

\begin{abstract}

We establish that the number of octic extensions $F/\Q$ containing $\Q(i)$ whose Galois closure has Galois group $D_8$, the dihedral group of order $16$, with $\disc(F) \leq X$  is asymptotic to $c X^{1/3}$ as $X \rightarrow \infty$. This is an example of the twisted number field counting conjecture of Alberts. We also give an explicit leading coefficient and verify that it agrees with the prediction of Loughran--Santens. As far as the authors are aware, this is the first proof of a case of Loughran--Santens' conjecture for a nonconstant nonabelian group scheme appearing in the literature. 

\end{abstract}

\author[B. Alberts]{Brandon Alberts}
\address{Department of Mathematics \& Statistics, Eastern Michigan University, Ypsilanti, MI~48197}
\email{balbert1@emich.edu}

\author[H. G. Grundman]{Helen G. Grundman}
\address{Department of Mathematics, Bryn Mawr College, Bryn Mawr, PA 19010}
\email{grundman@brynmawr.edu}

\author[S. Mandal]{Shilpi Mandal}
\address{Department of Mathematics, University of North Texas, Denton, TX 76203}
\email{shilpi.mandal@unt.edu}

\author[A. Slamen]{Alexander Slamen}
\address{Department of Mathematics, University of Toronto, Toronto, ON, M5S 2E4}
\email{alexanderslamen@gmail.com}

\author[A. Tucker]{Amanda Tucker}
\address{Department of Mathematics, University of Rochester, Rochester, NY 14627}
\email{abeeson@ur.rochester.edu}


\maketitle

\tableofcontents

\section{Introduction}
Let $k$ be a number field. Fix an algebraic closure $\overline{k}$ of $k$, $n \geq 2$, $G$ a transitive subgroup of $S_n$, and $X \in \R^+$.  Define 
\[
    {\mathcal F}_{n,k}(G;X) = \{F : F \subset \bar{k},\ [F : k] = n,\ \Gal(\widetilde{F}/\Q)\cong G,\ |N_{k/\Q}(\disc(F/k))| \leq X\},
\]
where $\widetilde{F}\subseteq \overline{k}$ denotes the Galois closure of $F$ and $\Gal(\widetilde{F}/\Q)\cong G$ is an isomorphism of permutation groups acting on the $n$ embeddings $F\hookrightarrow \widetilde{F}$. The goal of much of the area of number field counting is the determination of asymptotics for ${\mathcal F}_{n,k}(G;X)$ as $X$ increases without bound.

Our main result concerns the asymptotic size of the subset of $\mathcal{F}_{8,\Q}(D_8;X)$ consisting of octic fields that contain $\Q(i)$, where $D_8$ is the dihedral group of order $16$ in the transitive degree $8$ representation
\[
    D_8 = \langle (12345678), (28)(37)(46)\rangle\subseteq S_8.
\]
The following asymptotic expansion is our main result.

\begin{theorem}\label{thm:main}
As $X\to \infty$,
\[
\#\{F\in {\mathcal F}_{8,\Q}(D_8;X): \Q(i)\subseteq F\}  = \frac{1}{2}\left(\prod_p c_p\right)X^{1/3} + O(X^{1/3}(\log X)^{-1})
\]
where
\begin{align*}
c_p &= \begin{cases}
        (2^{-8/3} + 2^{-13/3} + 7\cdot 2^{-6})(1-2^{-1}) & p=2\\
        (1+p^{-4/3}+p^{-2})(1-p^{-1}) & p\equiv 3\pmod 4\\
        (1+2p^{-1}+p^{-4/3}+p^{-2})(1-p^{-1}) & p\equiv 1\pmod 4.
    \end{cases}
\end{align*}
\end{theorem}

We are motivated by the twisted number field counting conjecture introduced by the first author in \cite{AlbertsTwisted}, which is a generalization of Malle's Conjecture. Fixing a specific intermediate field $E$ and a normal subgroup $T\trianglelefteq G$ of index $[E:k]$, the subset 
\[
    \{(F,\phi) : F\in {\mathcal F}_{n,k}(G;X),\ \phi:\Gal(\widetilde{F}/\Q)\overset{\sim}{\to}G,\ (\tilde{F})^{\phi^{-1}(T)} = E\}
\]
is in bijection with a set of crossed homomorphisms $Z^1(k,T(\pi_E))$, where $\phi$ is an isomorphism of permutation groups and $T(\pi_E)$ is the abstract group $T$ together with a certain Galois action induced from the field $E$, see \cite[Lemma 1.3]{AlbertsTwisted}. The first author conjectured
\begin{conjecture}[{\cite[Conjecture 3.10]{AlbertsTwisted}}]\label{conj:TwistedNumberFieldCounting}
With notation as above, there exist constants $a$, $b$, $c > 0$ depending on $k$, $G$, $T$, and $E$ such that
\[\#\{(F,\phi) : F\in {\mathcal F}_{n,k}(G;X),\ \phi:\Gal(\widetilde{F}/\Q)\overset{\sim}{\to}G,\ (\tilde{F})^{\phi^{-1}(T)} = E\} \sim
cX^{1/a}(\log X)^{b-1}
\]
as $X \rightarrow \infty$.
\end{conjecture}
The first author gives explicit predictions for the values of $a$ and $b$.  This counting function can be interpreted as (a multiple of) the number of isomorphism classes of rational points of $BT$ for $T$ viewed as a certain group scheme; in that setting, Loughran--Santens give a prediction for the leading constant $c$ in \Cref{conj:TwistedNumberFieldCounting}  when $T$ is balanced (that is, generated by minimum index elements, see \Cref{conj:LS} for the full statement). Their prediction expresses $c$ as a finite sum of products of local densities.

In the context of Theorem \ref{thm:main}, $\Q(i)$ is precisely the subfield of the Galois closure that is fixed by the normal subgroup $D_4^{(1)} \coloneqq \langle (1357)(2468), (28)(37)(46)\rangle$. The group $D_4^{(1)}$ is abstractly isomorphic to $D_4$, and we show that it is balanced when viewed as a group scheme. Theorem~\ref{thm:main} confirms the case of Conjecture \ref{conj:TwistedNumberFieldCounting} with $T=D_4^{(1)}$ and $E=\Q(i)$. We prove that $a$ and $b$ agree with the values predicted by the first author in \cite{AlbertsTwisted} and that the leading constant agrees with Loughran--Santens' prediction \cite{loughran-santens}.

\begin{theorem}\label{thm:leading_constant}
    The leading constant in \Cref{thm:main} agrees with the prediction in \cite[Conjecture 9.1]{loughran-santens}. 
\end{theorem}

\Cref{thm:main} also immediately proves Malle's predicted lower bound for $\#\mathcal{F}_{8,\Q}(D_8;X)$, posed in \cite{WeakMalle}. Previously, Malle's predicted lower bound was known for $D_8$ in its degree $16$ representation by work of Kl\"uners--Malle \cite{kluners-malle}, whereas their methods gave the lower bound $\#\mathcal{F}_{8,\Q}(D_8;X)\gg X^{1/4}$ for the degree $8$ representation. Combined with the known upper bounds for the nilpotent cases of Malle's conjecture \cite{alberts2020,kluners-wang}, we conclude the weak form of Malle's conjecture for $D_8$ in its degree $8$ representation.

\begin{corollary}
    For any $\epsilon > 0$,
    \[
        X^{1/3}\ll \#\mathcal{F}_{8,\Q}(D_8;X) \ll_{\epsilon} X^{1/3+\epsilon}.
    \]
\end{corollary}
We note that in \cite{kluenersnilpotent} Kl\"uners sharpens the upper bound to $\#\mathcal{F}_{8,\Q}(D_8;X) \ll X^{1/3}(\log X)^{3}$.

\subsection{History of Twisted Number Field Counting}

Many cases of Malle's conjecture for the asymptotic size of the full set $\#\mathcal{F}_{n,k}(G;X)$ are known, and we refer to the introduction of \cite{ALOWW} for a good summary; see also \cite{AlbertsBucur,koymans2025asymptotics} for recent examples. Conjecture \ref{conj:TwistedNumberFieldCounting} is relatively new, and our main result pioneers a new direction towards proving cases of this conjecture.

Following initial work in \cite{AlbertsTwisted} to set up the area of twisted number field counting, the first author in joint work with O'Dorney \cite{AlbertsODorney} proved Conjecture \ref{conj:TwistedNumberFieldCounting} when $T\trianglelefteq G$ is an abelian normal subgroup (and the inverse Galois problem has a positive solution for $G$ over the number field $k$). Conjectures for the number of rational points of bounded height on $BG$ for $G$ an abelian group scheme were put forward by Darda--Yasuda in \cite{darda2023torsors}, which are ultimately equivalent to the twisted number field counting conjecture in these cases. They prove these cases, including proposing the removal of a thin subset and giving an explicit formula for the leading coefficient.

There are currently three families of nonabelian cases of Conjecture \ref{conj:TwistedNumberFieldCounting} in the literature.
\begin{itemize}
    \item When $T=S_3^m\trianglelefteq S_3\wr B$, the first author, Lemke Oliver, Wang, and Wood \cite{ALOWW} show that the counting function in Conjecture \ref{conj:TwistedNumberFieldCounting} is equal to the untwisted counting function $\#\mathcal{F}_{3,E}(S_3;X^{1/m})$, for which asymptotics are known. Generally speaking, it is reasonable to expect their approach to apply to $T=H^m\trianglelefteq H\wr B$ and other generalized wreath products to view the twisted counting function as a simpler, untwisted counting function.

    \item For an abelian group $A$, Choudhary \cite{choudhary2026twisted} proves several new cases of Conjecture~\ref{conj:TwistedNumberFieldCounting} of the form $A^m \le T\trianglelefteq A\wr B$. They follow the arguments of \cite{ALOWW} for concentrated groups, using the fact that the minimum index elements are all contained in the abelian normal subgroup $A^m$.

    \item The first author and Bucur \cite{AlbertsBucur} generalize the approach of \cite{ALOWW} to apply to semiconcentrated groups, that is groups whose minimum index elements are contained in the union of proper normal subgroups. Their methods prove Conjecture \ref{conj:TwistedNumberFieldCounting} for $T$ contained in the hypercenter of $G$ such that the minimum index elements of $T$ are contained in the union of abelian normal subgroups. Many of these cases are conditional on sufficiently small subconvexity bounds for Hecke $L$-functions.
\end{itemize}

The choice of normal subgroup $T=D_4^{(1)}\trianglelefteq D_8$ represents a distinct direction from previous cases of Conjecture \ref{conj:TwistedNumberFieldCounting}. The counting function does not reduce to an untwisted counting function, as $D_8$ is not a (generalized) wreath product. Meanwhile, we will see in \Cref{lem:index_8} that each minimum index conjugacy class generates the whole nonabelian group $D_4^{(1)}$, ensuring that it is neither concentrated nor semi-concentrated.

\subsection{Our Approach}
We consider \Cref{conj:TwistedNumberFieldCounting} in the case $G = D_8$ (the dihedral group with 16 elements), $T$ a normal subgroup isomorphic to $D_4$, $k = \Q$, and $E=\Q(i)$.

In Section~\ref{sec:group-theory}, we give the relevant background information needed for the proof, including a parameterizion of quartic $D_4$-extensions containing $\Q(i)$. The group $D_8$ is a central extension of $D_4$, so the corresponding embedding problem has a local-to-global principle. In Section~\ref{sec:local-embedding-problem} we use this to give a parametrization of octic $D_8$-extensions in terms of quadratic symbols.  We compile this parametrization into an expression for the counting function as a character sum in Section~\ref{sec:counting-function}.

The character sum expression has similar structure to the explicit expression for the $4$-ranks of class groups of quadratic fields studied by Fouvry--Kl\"uners \cite{FK}. We use their sieving argument in Section~\ref{sec:FK-sieve} on the resulting character sum, from which we prove the main result in  Section~\ref{sec:asymptotic}.

Finally, Section~\ref{sec:loughran-santens} is a self-contained computation of Loughran--Santens' predicted leading constant for our setting in~\cite[Conjecture 9.1]{loughran-santens}.

\subsection{Notations and Conventions}
We let $D_8$ denote the dihedral group of order $16$. Throughout the paper and we consider a fixed presentation
\[
    D_8 = \langle a, b : a^8 = b^2 = abab = 1 \rangle.
\]
When referring to the degree $8$ transitive representation of $D_8$, we will always refer to the embedding $D_8\hookrightarrow S_8$ sending $a,b\mapsto (12345678),(28)(37)(34)$.

We let $D_4$ denote the dihedral group of order $8$. We give this group the presentation induced by viewing $D_4$ as the quotient by the center $D_8/Z(D_8)$,
\[
    D_4 = \langle \bar{a}, \bar{b} : \bar{a}^4 = \bar{b}^2 = \bar{a}\bar{b}\bar{a}\bar{b} = 1 \rangle.
\]
This follows from $Z(D_8) = \langle a^4\rangle \cong C_2$. We distinguish the quotient $D_4$ from the normal subgroups $D_4^{(1)} = \langle a^2, b \rangle$ and $D_4^{(2)} = \langle a^2, ab\rangle$. See also the subgroup diagram in Figure \ref{fig:subgroup_diagram}.

Throughout the rest of the paper, we also let $T$ denote the abstract group $D_4^{(1)}=\langle a^2,b\rangle$. Where relevant, we assume that $T$ is given the action induced by $G_\Q\to \Gal(\Q(i)/\Q)\twoheadrightarrow \langle ab\rangle\subset D_8$ composed with conjugation.

Given a number $z$ in $\mathbb{Z}$, $\Z[i]$, or $\Z_2[i]$, we define $z_{\rm odd} \coloneqq z(1+i)^{-\nu_{(1+i)}(z)}$ where $\nu_{(1+i)}(z)$ is the valuation of $z$ at $1+i$. We refer to this as the part of $z$ coprime to $(1+i)$ (and therefore to $2$). 
By an abuse of notation, if $d$ is a fundamental discriminant we instead take $d_{\rm odd}$ to be the odd fundamental discriminant of maximal absolute value dividing $d$.

\section*{Acknowledgements}
The authors wish to thank Dan Loughran, Tim Santens, and Lucas Lagarde for helpful conversations, as well as the organizers of the Rethinking Number Theory workshop at which this project began.

\section*{AI Disclosure}
The authors take full responsibility for the results in this paper.  The only use of AI in doing this work was for finding some of the references.

\section{Preliminaries}\label{sec:group-theory}

In this section we collect the group-theoretic, field-theoretic, and analytic preliminaries used throughout the paper.

\subsection{Classification of Quartic $D_4$-extensions Containing $\Q(i)$}

We will require a complete description of degree $4$ extensions containing $\Q(i)$ whose Galois closure has Galois group $D_4$, along with all the subfields of the Galois closure.

\begin{theorem}\label{thm:D4_classification}
    Suppose $k/\Q$ is a degree $4$ extension containing $\Q(i)$ and whose Galois closure $L$ has Galois group $\Gal(L/\Q) \cong D_4$. Then $k = \Q(i,\sqrt{\alpha})$ for some squarefree $\alpha\in \Z[i] - (\Z\cup i\Z)$, where we take squarefree to mean that the ideal $(\alpha)\subset \Z[i]$ is not divisible by the square of a prime ideal.

    Let $q\in \Z_{>0}$ and $x,y\in \Z-\{0\}$ with $\gcd(x,y)=1$ be the unique values satisfying these constraints for which $\alpha = q(x+iy)$ and let $c = x^2 + y^2$. Choose an isomorphism with $D_4$ so that $k$ is the subfield of $L$ fixed by $\langle \bar{b}\rangle$. Then the Galois correspondence gives the following subfields of $L$: \begin{align*}
        1 &\mapsto L&\langle \bar{a}^2,\bar{b}\rangle &\mapsto \Q(i)\\
        \langle \bar{b}\rangle &\mapsto k=\Q(i,\sqrt{\alpha})
        &\langle \bar{a}^2,\bar{a}\bar{b}\rangle &\mapsto \Q(\sqrt{c})\\
        \langle \bar{a}^2\bar{b}\rangle &\mapsto \Q(i,\sqrt{\overline{\alpha}})&\langle \bar{a}\rangle &\mapsto \Q(\sqrt{-c})\\
        \langle \bar{a}^2\rangle &\mapsto \Q(i,\sqrt{c})&D_4 &\mapsto \Q
    \end{align*}

    Conversely, every field of the form $\Q(i,\sqrt{\alpha})$ for squarefree $\alpha\in \Z[i] - (\Z\cup i\Z)$ is a degree $4$ extension whose Galois closure has Galois group $D_4$ as described above.
\end{theorem}

\begin{proof}
    Given that $[k:\Q]=4$ and $\Q(i)\subseteq k$, then it must be that $k/\Q(i)$ is a quadratic extension. Thus, $k = \Q(i,\sqrt{\alpha})$ for some $\alpha\in \Q(i)$. $\Q(i)$ is a UFD, so WLOG we may take $\alpha\in \Z[i]$ and squarefree.

    If $\alpha\in \Z$, then $\Q(i,\sqrt{\alpha})$ is a biquadratic field, contradicting the fact that $K$ is not Galois. Similarly, if $\alpha \in i\Z$ then $\Q(i,\sqrt{\alpha}) \subseteq \Q(\zeta_8,\sqrt{i\alpha})$ is abelian over $\Q$, again contradicting the fact that $K$ is not Galois.

    We now check the Galois correspondence. Certainly, the trivial subgroup corresponds to $L$ and the whole group corresponds to $\Q$. By assumption $\langle \bar{b}\rangle$ corresponds to $\Q(i,\sqrt{\alpha})$. The subgroup $\langle \bar{a}^2\bar{b}\rangle$ is equal to the conjugate $\bar{a}\langle \bar{b}\rangle \bar{a}^{-1}$, so the fixed field must be conjugate to $\Q(i,\sqrt{\alpha})$. We will prove below that $\sqrt{\alpha}$ and $\sqrt{\overline{\alpha}}$ are Galois conjugates. The subgroup $H = \langle \bar{a}^2,\bar{b}\rangle$ is the unique subgroup satisfying $\langle \bar{b}\rangle \subset H \subset D_4$, and so must fix the unique intermediate field $\Q\subset \Q(i)\subset \Q(i,\sqrt{\alpha})$.
    
    We have $\sqrt{c} = q^{-1}\sqrt{\alpha\overline{\alpha}}\in L$, so the remaining quadratic subfields must be $\Q(\sqrt{\pm c})$, corresponding to the other two index $2$ subgroups, and forcing $\langle \bar{a}^2 \rangle$ to correspond to the biquadratic field $\Q(i,\sqrt{c})$. In order to tell the quadratic fields apart, we consider ramification at $\infty$. The subfield $\Q(i)$ forces $L/\Q$ to be ramified at $\infty$, so $I_{\infty}(L/\Q) \cong C_2$ is necessarily cyclic of order $2$. Note that $\Q(i,\sqrt{c}) / \Q(\sqrt{c})$ must be ramified at $\infty$, as $c$ is positive. Thus, $\Gal(L/\Q(\sqrt{c}))$ is necessarily a group of order $4$ (by $[L:\Q(\sqrt{c})] = 4$) that contains an element $g$ of order $2$ (the generator of inertia) for which the coset $g\langle \bar{a}^2\rangle$ generates $\Gal(\Q(i,\sqrt{c})/\Q(\sqrt{c}))$. This cannot be true for $\langle \bar{a}\rangle$ as the only element of order $2$ is $\bar{a}^2$, for which $\bar{a}^2\langle \bar{a}^2\rangle$ is the trivial coset, so it must be that $\Q(\sqrt{c})$ corresponds to $\langle \bar{a}^2,\bar{a}\bar{b}\rangle$.
    
    We now check the converse. The element $\sqrt{\alpha}$ is a root of the polynomial
    \[
        (X^2-\alpha)(X^2-\overline{\alpha}) = X^4 - (2qx)X^2 + (q^2c) \in \Z[X].
    \]
    Clearly the splitting field of this polynomial is $\Q(i,\sqrt{\alpha},\sqrt{\overline{\alpha}})$ which contains $\Q(i,\sqrt{\alpha})$. Moreover, this polynomial is irreducible: $\pm \sqrt{\alpha}$ are necessarily Galois conjugates, and some lift of complex conjugation necessarily sends $\sqrt{\alpha}\mapsto \pm \sqrt{\overline{\alpha}}$. Thus, $\Q(i,\sqrt{\alpha},\sqrt{\overline{\alpha}})$ is the Galois closure of $\Q(i,\sqrt{\alpha})$ with Galois group $C_2\wr C_2$ acting on the partition $\{\sqrt{\alpha},-\sqrt{\alpha}\},\{\sqrt{\overline{\alpha}},-\sqrt{\overline{\alpha}}\}$. The result then follows from the fact that $D_4 = C_2\wr C_2$.
\end{proof}

\subsection{Subgroup and Subfield Diagrams}
We include a diagram of subgroups of $D_8$ for reference, see Figure \ref{fig:subgroup_diagram}. In particular, $D_8$ has two non-conjugate normal subgroups isomorphic to $D_4$, which we label as $D_4^{(1)}$ and $D_4^{(2)}$. We note, however, that the (outer) automorphism sending $b\mapsto ab$ swaps these two groups, so any abstract group-theoretic property we prove for $D_4^{(1)}$ is likewise true for $D_4^{(2)}$.

We also include a subfield diagram. Let $K_1/\Q$ be a degree $8$ extension that contains $\Q(i)$, and whose Galois closure $M$ has $\Gal(M/\Q)\cong D_8$. Figure \ref{fig:field_tower} gives a complete diagram of all the subfields of $M$, where we note that the quartic subfield $\Q(i,\sqrt{\alpha})\subset K_1$ is expressed in the language of Theorem \ref{thm:D4_classification}.

Moreover, if one chooses an isomorphism such that $K_1$ is the field fixed by $\langle b\rangle$, then the positions of subgroups in Figure \ref{fig:subgroup_diagram} match the same positions of fields in Figure \ref{fig:field_tower} (when viewed upside down) under the Galois correspondence.

\begin{figure}[!ht]
\centering
\begin{tikzpicture}
    \node (Q1) at (0, 7) {$D_8$};

    \node (Q2) at (-2.5,6) {$D_4^{(1)} = \langle a^2, b \rangle$};
    \node (Q3) at (0,6) {$\langle a \rangle$};
    \node (Q4) at (2.5,6) {$D_4^{(2)} = \langle a^2, ab \rangle$};
    
    \node (Q5) at (-4,4) {$\langle a^4, b \rangle$};
    \node (Q6) at (-2,4) {$\langle  a^4, a^2b \rangle$};
    \node (Q7) at (0,4) {$\langle a^2 \rangle$};
    \node (Q8) at (2,4) {$\langle a^4, a^3b \rangle$};
    \node (Q9) at (4,4) {$\langle a^4, a^5b \rangle$};

    \node (Q10) at (-6,2) {$\langle b \rangle$};
    \node (Q11) at (-4.5,2) {$\langle a^4 b \rangle$};
    \node (Q12) at (-3,2) {$\langle a^2 b \rangle$};
    \node (Q13) at (-1.5,2) {$\langle a^6 b  \rangle$};
   
    \node (Q14) at (0,2) {$\langle a^4 \rangle$};

    \node (Q15) at (1.5,2) {$\langle a^7 b  \rangle$};
    \node (Q16) at (3,2) {$\langle a^3 b \rangle$};
    \node (Q17) at (4.5,2) {$\langle a^5 b \rangle$};
    \node (Q18) at (6,2) {$\langle a b \rangle$};

    \node (Q19) at (0,0) {$\{1\}$};

    \draw (Q19)--(Q10);
    \draw (Q19)--(Q11);
    \draw (Q19)--(Q12);
    \draw (Q19)--(Q13);
    \draw (Q19)--(Q14);
    \draw (Q19)--(Q15);
    \draw (Q19)--(Q16);
    \draw (Q19)--(Q17);
    \draw (Q19)--(Q18);

    \draw (Q10)--(Q5);
    \draw (Q11)--(Q5);
    \draw (Q14)--(Q5);

    \draw (Q12)--(Q6);
    \draw (Q13)--(Q6);
    \draw (Q14)--(Q6);

    \draw (Q14)--(Q7);

    \draw (Q15)--(Q8);
    \draw (Q16)--(Q8);
    \draw (Q14)--(Q8);

    \draw (Q17)--(Q9);
    \draw (Q18)--(Q9);
    \draw (Q14)--(Q9);

    \draw (Q5)--(Q2);
    \draw (Q6)--(Q2);
    \draw (Q7)--(Q2);

    \draw (Q8)--(Q4);
    \draw (Q9)--(Q4);
    \draw (Q7)--(Q4);

    \draw (Q7)--(Q3);

    \draw (Q2)--(Q1);
    \draw (Q3)--(Q1);
    \draw (Q4)--(Q1);
\end{tikzpicture}
\caption{\label{fig:subgroup_diagram}Subgroup Diagram for $D_8$}

\vskip 20pt

\centering
\begin{tikzpicture}
    \node (Q1) at (0,1) {$\Q$};
    \node (Q2) at (-2,2) {$\Q(i)$};
    \node (Q3) at (0,2) {$\Q(\sqrt{-c})$};
    \node (Q4) at (2,2) {$\Q(\sqrt{c})$};
    
    \node (Q5) at (-4,4) {$\Q(i,\sqrt{\alpha})$};
    \node (Q6) at (-2,4) {$\Q(i,\sqrt{\overline{\alpha}})$};
    \node (Q7) at (0,4) {$\Q(i,\sqrt{c})$};
    \node (Q8) at (2,4) {$k_5$};
    \node (Q9) at (4,4) {$k_7$};

    \node (Q10) at (-6,6) {$K_1$};
    \node (Q11) at (-4.5,6) {$K_2$};
    \node (Q12) at (-3,6) {$K_3$};
    \node (Q13) at (-1.5,6) {$K_4$};
   
    \node (Q14) at (0,6) {$L$};

    \node (Q15) at (1.5,6) {$K_5$};
    \node (Q16) at (3,6) {$K_6$};
    \node (Q17) at (4.5,6) {$K_7$};
    \node (Q18) at (6,6) {$K_8$};

    \node (Q19) at (0,8) {$M$};

    \draw (Q1)--(Q2);
    \draw (Q1)--(Q3);
    \draw (Q1)--(Q4);

    \draw (Q2)--(Q5);
    \draw (Q2)--(Q6);
    \draw (Q2)--(Q7);
    
    \draw (Q3)--(Q7);
    
    \draw (Q4)--(Q7);
    \draw (Q4)--(Q8);
    \draw (Q4)--(Q9);

    \draw (Q5)--(Q10);
    \draw (Q5)--(Q11);
    \draw (Q5)--(Q14);

    \draw (Q6)--(Q12);
    \draw (Q6)--(Q13);
    \draw (Q6)--(Q14);

    \draw (Q7)--(Q14);

    \draw (Q8)--(Q15);
    \draw (Q8)--(Q16);
    \draw (Q8)--(Q14);

    \draw (Q9)--(Q17);
    \draw (Q9)--(Q18);
    \draw (Q9)--(Q14);

    \draw (Q10)--(Q19);
    \draw (Q11)--(Q19);
    \draw (Q12)--(Q19);
    \draw (Q13)--(Q19);
    \draw (Q14)--(Q19);
    \draw (Q15)--(Q19);
    \draw (Q16)--(Q19);
    \draw (Q17)--(Q19);
    \draw (Q18)--(Q19);
\end{tikzpicture}
\caption{\label{fig:field_tower}Field Diagram for a $D_8$-extension with $K_1$ the field fixed by $\langle b\rangle$}
\end{figure}

\subsection{Fields Versus Surjections} 

The introduction is phrased in terms of counting fields. In some ways it is more convenient to count surjections from the absolute Galois group. We make the correspondence between these two perspectives explicit in this subsection.

\begin{lemma}\label{lem:4-to-16 correspondence}
    The map embedding an octic field $K/\Q$ into its Galois closure induces a $4$-to-$16$ correspondence between octic $D_8$-fields $K\subseteq \overline\Q$ containing $\Q(i)$ and pairs $(M,\phi)$ of a Galois $D_8$-field $M$ and an isomorphism $\phi:\Gal(M/\Q) \to D_8$ for which $\phi^{-1}(T) = \Gal(M/\Q(i))$, where $T=D_4^{(1)}$.
\end{lemma}
\begin{proof}
    Each octic $D_8$-field $K$ containing $\Q(i)$ is contained in a Galois $D_8$-field as one of $K_1,K_2,K_3,K_4$ in \Cref{fig:field_tower}. In particular, we claim given an octic $D_8$-field $K\subseteq \overline\Q$ containing $\Q(i)$, there is a unique choice of Galois $D_8$-field $M/\Q$ and four choices of isomorphism $\phi:\Gal(M/\Q) \to D_8$ for which $\phi^{-1}(T) = \Gal(M/\Q(i))$ and $\phi^{-1}(\langle b\rangle) = \Gal(M/K)$ (i.e., so that $K = K_1$ in \Cref{fig:field_tower}).

    We first show that such an isomorphism exists. Fix an isomorphism $\psi:\Gal(M/\Q) \to D_8$ consistent with the Galois correspondence matching \Cref{fig:subgroup_diagram} to \Cref{fig:field_tower} (this is possible up to a choice of outer automorphism of $D_8$), so that $\psi^{-1}(T) = \Gal(M/\Q(i))$. Then $K$ is one of $K_1,K_2,K_3,K_4$, so that $\Gal(M/K) = \psi^{-1}(\langle a^{2j}b\rangle)$. Let $\gamma\in \Aut(D_8)$ be the automorphism sending $a,b\mapsto a,a^{-2j}b$. Then $(\gamma\psi)^{-1}(\langle b\rangle) = \psi^{-1}(\langle a^{2j}b\rangle) = \Gal(M/K)$. Moreover, as $\gamma(T) = T$ we still have $(\gamma\psi)^{-1}(T) = \Gal(M/\Q(i))$. Taking $\phi= \gamma\psi$ proves existence. 

    Any two such isomorphisms $\phi$ and $\psi$  differ by an automorphism $\gamma\in \Aut(D_8)$, that is $\phi = \gamma\psi$. Given that $\phi^{-1}(\langle b\rangle) = \psi^{-1}(\langle b\rangle)$, it must be that $\gamma(b) = b$. There are four such automorphisms, sending $\gamma_j:a,b\mapsto a^{2j+1},b$. As $\gamma_j(b) = b$ and $\gamma_j(T) = T$, it must be that $\phi^{-1}(\langle b\rangle) = (\gamma_j \phi)^{-1}(\langle b\rangle)$ and $\phi^{-1}(T) = (\gamma_j \phi)^{-1}(T)$. Thus, given any such isomorphism $\phi$, $\{\gamma_j\phi : j=0,1,2,3\}$ is the collection of all such isomorphisms.

    Thus, the ``$1$-to-$4$'' correspondence is then
    \[
        K \mapsto \{(M,\phi) , (M,\gamma_1\phi), (M,\gamma_2\phi), (M,\gamma_3\phi)\},
    \]
    where $M$ is the Galois closure of $K$ and $\phi:\Gal(M/\Q)\to D_8$ is any choice of isomorphism with $\phi^{-1}(T) = \Gal(M/\Q(i))$. Combining the contributions of the conjugate fields $K_1,K_2,K_3,K_4$ gives the $4$-to-$16$ correspondence claimed in the lemma.
\end{proof}

Thus, it suffices to count pairs of Galois extensions and isomorphisms. This correspondence implies that
\[
    \#\{F\in\mathcal{F}_{8,\Q}(D_8;X) : \Q(i) \subset F\} = \frac{1}{4}\#\left\{(M,\phi) : \substack{\displaystyle \Gal(M/\Q) \cong D_8,\ \phi:\Gal(M/\Q)\overset{\sim}{\to} D_8\\\displaystyle \phi^{-1}(T) = \Gal(M/\Q(i)),\ |\disc(\phi)|\le X}\right\},
\]
where we interpret $\disc$ as the octic discriminant, namely $\disc(\phi) = \disc(M^{\phi^{-1}(\langle b\rangle)})$. Pre-composing with the canonical quotient map $G_\Q\to \Gal(M/\Q)$, we see that it suffices to count surjections
\[
    \#\{F\in\mathcal{F}_{8,\Q}(D_8;X) : \Q(i)\subset F\} = \frac{1}{4}\#\left\{\varphi\in \Sur(G_\Q,D_8) : \substack{\displaystyle \varphi^{-1}(T) = G_{\Q(i)}\\\displaystyle |\disc(\varphi)|\le X}\right\}.
\]

\subsection{The Associated Weight Function}\label{subsec:a,b_values}
In this subsection, we calculate the weight function associated to the discriminant. The tame part of the discriminant of a $D_8$-extension is determined by Malle's index function: $\ind_n:S_n \to \Z$ defined by $\ind_n(\sigma) = n - \#\{\text{orbits of }\sigma\}$. For any tame prime $p$ and any degree $n$ \'etale algebra $K/\Q$, this is quantified by
\[
    \nu_p(\disc(K/\Q)) = \ind_n(\tau_p),
\]
where $\tau_p$ is a generator of the tame quotient of the inertia group $I_p(K/\Q)$.

The {\em minimum index} of a transitive group $G$ of degree $n$ is defined by
\[
    a(G) = \min_{g\ne 1} \ind_n(g).
\]
When $\langle g\in G : \ind_n(g) = a(G)\rangle = G$ we say $G$ is \emph{balanced} as in \cite{loughran-santens,loughran-santens_surveypaper}.

We summarize the properties of the index for the degree $8$ representation of $D_8$ in the next lemma. The proof is clear from the demonstration.

\begin{lemma}\label{lem:index_8}
    For $D_8$ in its degree $8$ representation, the index of elements is given by 
    \[
    \begin{tabular}{|c|c||c|c|}
        \hline
        $g$ & $\ind_8(g)$ & $a^4g$ & $\ind_8(a^4g)$\\\hline
        $1 = (1)$ & $0$ & $a^4 = (15)(26)(37)(48)$ & $4$\\
        $a = (12345678)$ & $7$ & $a^5 = (16385274)$ & $7$\\
        $a^2 = (1357)(2468)$ & $6$ & $a^6 = (1537)(2648)$ & $6$\\
        $a^3 = (14725836)$ & $7$ & $a^7 = (18765432)$ & $7$\\
        $b = (28)(37)(46)$ & $3$ & $a^4b = (15)(24)(68)$ & $3$\\
        $ab = (12)(38)(47)(56)$ & $4$ & $a^5b = (16)(25)(34)(78)$ & $4$\\
        $a^2b = (13)(48)(57)$ & $3$ & $a^6b = (17)(26)(35)$ & $3$\\
        $a^3b = (14)(23)(58)(67)$ & $4$ & $a^7b = (18)(27)(36)(45)$ & $4$\\
        \hline
    \end{tabular}
    \]
    Moreover,
    \begin{enumerate}[(i)]
        \item $a(D_8) = 3$ for $D_8$ in its degree $8$ representation,
        \item there is one nontrivial conjugacy class of minimal index, $\{b,a^2b,a^4b,a^6b\}$, which generates the subgroup $D_4^{(1)} = \langle a^2,b\rangle$, and
        \item if $g\in D_8-\{1,a^4\}$ then $\ind_8(g) = \ind_8(a^4g)$.
    \end{enumerate}
\end{lemma}

\subsection{Quadratic Symbols}
We require a generalization of the Legendre symbol over $\Q$ as well as a number of analytic lemmas generalizing those used in \cite{FK}, in order to generalize Fouvry--Kl\"uners' sieve.

 Let $\legendre{\cdot}{\cdot}$ denote the usual Legendre symbol over $\mathbb{Z}$. Let $k$ be a quadratic number field and $\mathfrak{p}$ be an odd prime in $\mathcal{O}_k$ with norm $N\mathfrak{p}$.  We define $\left[\frac{\cdot}{\cdot} \right]$ to be the quadratic residue symbol in $\mathcal{O}_k$; that is, for $\alpha \in \mathcal{O}_k$ 
 \[
\left[ \frac{\alpha}{\mathfrak{p}}\right] \coloneqq 
\begin{cases}
1 & \exists \, \xi \in k^{\times} \text{ such that }  \xi^2 \equiv \alpha \pmod{\mathfrak{p}}\\
0 & \alpha\in \mathfrak{p}\\
-1 & \text{otherwise,}
\end{cases}
\]
extended multiplicatively to nonprime ideals.

We will also need the following extension of this quadratic symbol to even primes: suppose $\mathfrak{p}$ is a prime ideal of $\mathcal{O}_k$ dividing $(2)$. For $\alpha\in \mathcal{O}_{k_{\mathfrak{p}}}$, define
\[
    \left[\frac{\alpha}{\mathfrak{p}}\right] = \begin{cases}
        1 & \alpha\in (\mathcal{O}_{k_\mathfrak{p}}^\times)^2\\
        0 & \alpha\in \mathfrak{p}\\
        -1 & \text{otherwise}.
    \end{cases}
\]
It is important to note that when $\mathfrak{p}\mid 2$, the symbol $[-/\mathfrak{p}]$ is not a multiplicative function, and therefore not a character. Nevertheless, it occurs naturally when solving certain embedding problems.

The following lemma from~\cite{lemmermeyer} gives some of the basic properties of this symbol over odd ideals.
\begin{lemma}[{\cite[Proposition 4.2]{lemmermeyer}}]\label{lem:Lemmermeyer_prop4.2} Let $k$ be a quadratic field and $G=\operatorname{Gal}(k/\Q)$. Then 
\begin{enumerate}
\item For every $\sigma \in G$, $\alpha \in k^\times$ and odd ideal $\mathfrak{a}$ of $\mathcal{O}_k$, we have 
\[
\left[ \frac{\alpha}{\mathfrak{a}}\right]^\sigma = \left[ \frac{\alpha^\sigma}{\mathfrak{a}^\sigma}\right]
\]
\item If $p$ is odd and splits (completely) as $\mathfrak{p}\overline{\mathfrak{p}}$ in $\mathcal{O}_k$ and $a \in \Z$ then 
\[
\left[ \frac{a}{\mathfrak{p}}\right] = \legendre{a}{p}
\]
\item If $p \in \mathbb{Z}$ is an odd prime then 
\[
\left[\frac{\alpha}{(p)}\right] = \legendre{N\alpha}{p}
\]

\end{enumerate}
\end{lemma}

Lemmermeyer includes results for all quadratic fields, along with several further generalizations. In the context of this paper, we will only ever need to consider the case $k=\Q(i)$. We abuse notation and write $[-/(\alpha)] = [-/\alpha]$ for each $\alpha\in \Z[i]$, noting that all ideals in $\Z[i]$ are principal. We state the full quadratic reciprocity law in this case.

\begin{proposition}[{\cite[Proposition 5.1]{lemmermeyer}}] \label{prop:Lemmermeyer_prop5.1}
    Let $\pi = a+bi$ and $\lambda=c+di$ be different primes in $\Z[i]$ with $\pi,\lambda \equiv 1 \pmod 2$.  Then
    \begin{align*}
        \left[\frac{\pi\vphantom{\lambda}}{\lambda}\right] &= \left[\frac{\lambda}{\pi}\right];&
        \left[\frac{i}{\pi}\right] &= (-1)^{b/2};&
        \left[\frac{1+i}{\pi}\right] = \left(\frac{2}{a+b}\right).
    \end{align*}
\end{proposition}
In later calculations, expressions of the form $[\overline{\alpha}/\alpha]$ arise and can be simplified using the following lemma.

\begin{lemma}\label{lem:p_over_p_bar}
Let $a+bi \in \mathbb{Z}[i]$ be coprime to $1+i$ and $a-bi$.
Then  
\[
\left[\frac{a-bi}{(a+bi)} \right] = \legendre{2^a}{a^2+b^2} = \left[\frac{i^a}{(a+bi)} \right].
\]
\end{lemma}

\begin{proof} Writing $a = 2^r a_{\rm odd}$, \Cref{lem:Lemmermeyer_prop4.2} implies
\begin{align*}
    \left[\frac{a-bi}{(a+bi)} \right] &= \legendre{2a}{a^2+b^2} = \left(\frac{2^{r+1}a_{\rm odd}}{a^2+b^2}\right).
\end{align*}
Noting that $a^2+b^2\equiv 1\pmod 4$, it now follows from quadratic reciprocity that
\begin{align*}
    \left[\frac{a-bi}{(a+bi)} \right] &= \left(\frac{2^{r+1}}{a^2+b^2}\right)\left(\frac{a^2+b^2}{a_{\rm odd}}\right) = \left(\frac{2^{r+1}}{a^2+b^2}\right)\left(\frac{b^2}{a_{\rm odd}}\right) = \left(\frac{2^{r+1}}{a^2+b^2}\right).
\end{align*}
If $r=0$, then $a$ is odd and $(\frac{2}{a^2+b^2}) = (\frac{2^a}{a^2+b^2})$. If $r$ is odd, then $(\frac{2^{r+1}}{a^2+b^2}) = 1 = (\frac{2^a}{a^2+b^2})$ and we are done. If $r\ge 2$ is even then
\[
    a^2+b^2 = 4^r a_{\rm odd}^2 + b^2 \equiv 1\pmod 8,
\]
so that $(\frac{2^{r+1}}{a^2+b^2}) = (\frac{2}{a^2+b^2}) = 1 = (\frac{2^a}{a^2+b^2})$. This gives the first equality.

Finally, by~\Cref{lem:Lemmermeyer_prop4.2},
\[
\left(\frac{2}{a^2+b^2} \right) = \left[\frac{2}{(a+bi)}\right] = \left[\frac{i}{(a+bi)}\right]
\]
since $2 =i (1-i)^2 $, which gives the second equality.
\end{proof}

The quadratic symbol over even ideals is not a character, but it is a finite linear combination of characters. Therefore, $[-/\mathfrak{p}]$ factors through the quotient by some ideal. In the case $\mathfrak{p} = (1+i)\subseteq \Z[i]$, we show that this is, in fact, the same ideal as the conductor of $[1+i/-]$. 

\begin{lemma}\label{lem:quad_sym_at(1+i)}
The character $[1+i/-]$ has conductor $(4+4i)$ and the function $[-/1+i]:\Z[i]\to \C$ factors through the quotient $\Z[i]/(4+4i)$. In particular, for $\alpha\in \Z_2[i]^{\times}$ we have
    \[
        \left[\frac{\alpha}{1+i}\right] = \begin{cases}
            1 & \alpha \equiv 1,7 \pmod {(4+4i)}\\
            0 & (1+i)\mid \alpha\\
            -1 & \text{otherwise}.
        \end{cases}
    \]
\end{lemma}

\begin{proof}
We first prove that $[1+i/-]$ has conductor dividing $(4+4i)$. Each ideal of $\Z[i]$ that is relatively prime to 2 has four generators, one of which is equivalent to 1 modulo 2. Thus, it suffices to consider $[1+i/a+bi]$ for $a$ odd and $b$ even. If $a+bi\equiv c+di\pmod{(4+4i)}$ then $c$ is also odd and $d$ is also even. Lemma~\ref{prop:Lemmermeyer_prop5.1} then implies 
\[
    \left[\frac{1+i}{a+bi}\right] = \left(\frac{2}{a+b}\right) =  \left(\frac{2}{c+d+8m}\right)
\]
for some integer $m$. The character $(2/-)$ has conductor $8$, so we conclude that
\[
    \left[\frac{1+i}{a+bi}\right] = \left(\frac{2}{c+d}\right) = \left[\frac{1+i}{c+di}\right].
\]
In fact, the conductor of $\left[\frac{1+i}{-}\right]$ is exactly $(4+4i)=(1+i)^5$. By the above, the conductor is $(1+i)^k$ for some $k\le 5$. Suppose towards a contradiction that $k\le 4$, then $(1+i)^k\mid (4)$ and every $x\equiv 1\pmod 4$ satisfies $\left[\frac{1+i}{(x)}\right]=1$. However, $5\equiv 1\pmod 4$ and, by \Cref{lem:Lemmermeyer_prop4.2}(3),
\[
    \left[\frac{1+i}{(5)}\right]=\left(\frac{{\rm Nm}(1+i)}{5}\right) = \left(\frac{2}{5}\right) = -1,
\]
which is a contradiction. Thus, $k=5$ and the conductor is $(1+i)^5 = (4+4i)$.

We next consider the symbol $[-/1+i]$, which we recall is not a character. By definition, $[\alpha/(1+i)] = 1$ if and only if $\alpha$ is a square in $\Z_2[i]^\times$, which occurs if and only if $p_\alpha(x) = x^2 - \alpha \in \Z_2[i][x]$ has a root in $\Z_2[i]^\times$. 
Let $\mathfrak{p} = (1+i)$, and note that $\mathfrak{p}^5 = (4+4i)$.  

Given $b\in \Z_2[i]^\times$ such that $b^2 \equiv \alpha \pmod{\mathfrak{p}^5}$, we have $|b^2-\alpha|_\mathfrak{p} \leq ({\rm Nm}(\mathfrak{p}))^{-5} = 2^{-5}$.  
Since $|b|_\mathfrak{p} = 1$, we have $|p_\alpha(b)|_{\mathfrak{p}} \le 2^{-5} < 2^{-4} = |p'_\alpha(b)|_{\mathfrak{p}}^2 $, and so by Hensel's lemma, there exists $a \in \mathbb{Z}_2[i]$ such that $p_\alpha(a) = 0$.  Hence, $[\alpha/\mathfrak{p}] = 1$.

Finally, the ring $\Z_2[i]/(1+i)^5$ has $32$ elements, with exactly $16$ units. Given that $(1+i)^5 = (4+4i)$ as ideals, we find that $a+bi\equiv c+di \pmod{4+4i}$ if and only if $4\mid (a-c)$, $4\mid (b-d)$, and $8\mid((a-c)-(b-d))$. This makes $\{a+bi : 0\le a < 8,\ 0 \le b < 4\}$ a full set of representatives. Being a unit is equivalent to $(1+i) \nmid (a+bi)$, which is equivalent to $a\not\equiv b\pmod 2$. By squaring each unit, we determine the desired description for $[\alpha/(1+i)]$.
\end{proof}

\subsection{Analytic Lemmas}
In~\Cref{sec:FK-sieve} we follow the sieving argument in \cite{FK}. We require a number of analytic lemmas, which we provide here.

The following lemma is used by Fourvy--Kl\"uners.  

\begin{lemma}[{\cite[Lemma 11]{FK}}]\label{FK11}
There exists an absolute constant $B_0$, such that for every $X\geq 3$,  for every $\ell \geq 0$, we have
\[
\#\{ n\leq X \, | \,  \omega(n) = \ell, \mu^2(n) =1\}\leq B_0 \cdot \frac{X}{\log X} \cdot \frac{(\operatorname{log log} X + B_0)^\ell}{\ell !}
\]
\end{lemma}

We also require the following lemma for bounding counts over ideals in terms of counts over norms. This is important to translate several steps of the sieve to Gaussian integers.

\begin{lemma}\label{lem:norms}
    Let $N$ be an odd squarefree positive integer. Then
    \[
        \#\{\mathcal{D}\in \Z[i] : N={\rm Nm}(\mathcal{D})\} = \begin{cases}
            0 & \exists \text{ prime }p\mid N,\ p\equiv 3 \pmod 4\\
            2^{\omega (N)+2} & \text{otherwise}
        \end{cases}
    \]
    Additionally, for any such $\mathcal{D}$, the ideal $(\mathcal{D})$ is a product of exactly $\omega(N)$ distinct odd prime ideals in $\Z[i]$.
\end{lemma}

\begin{proof}
    The norm of $\mathcal{D}$ is squarefree if and only if $\mathcal{D}$ is squarefree, not divisible by an inert prime, and not divisible by both $\mathfrak{p}$ and $\overline{\mathfrak{p}}$ for any split prime $\mathfrak{p}$. Thus, each prime dividing ${\rm Nm}(\mathcal{D})$ is the norm of a split prime in $\Z[i]$ and so is necessarily $1\pmod 4$, and $N$ cannot be such a norm if it is divisible by some prime $\equiv 3 \pmod 4$
    
    Now, suppose all primes dividing $N$ are $1\pmod 4$, and write $N = \prod_j p_j$.     The Gaussian integers with norm $N$ are exactly $i^\epsilon \prod_j \mathfrak{p}_j$ where $\epsilon \in \{0,1,2,3\}$ and $\mathfrak{p}_j$ is one of the two primes over $p_j$. This totals $4\cdot 2^{\omega(N)}$ choices. The final statement is clear from this parametrization of $\mathcal{D}$.
\end{proof}

The next several lemmas are slight generalizations of the corresponding analytic lemmas in \cite{FK}. The following is a generalization of \cite[Lemma 12]{FK}.

\begin{lemma}\label{lem:FK12replacement} Let $\gamma$ be a positive real number, $a,k,q$ positive integers, and $B\subseteq (\Z/q\Z)^{\times}$. Let $p$ always denote a prime and $\overline{p}$ denote the class of $p$ in $\Z/q\Z$. Then we have
\[
\sum_{\substack{X-Y\leq n \leq X\\p\mid n \Rightarrow \overline{p} \in B\\ n\equiv a \mod k}} \gamma^{\omega(n)} \ll_{k,q,\gamma} Y(\log X)^{\frac{|B|}{\phi(q)}\gamma -1}
\]
uniformly for $2 \leq X\exp(-\sqrt{\log X}) \leq Y < X$.
\end{lemma}
\begin{proof}
    This is an immediate consequence of \cite[Theorem 1]{shiu1980brun}. In fact, Shiu's result gives a much wider range for uniformity in $Y$ than we need, along with a range of uniformity in $k$. Alternatively, a contour shifting argument can be used similar to \cite[Lemma 12]{FK}.
\end{proof}

We require two versions of the large sieve inequality. The first is a slight generalization of \cite[Lemma 15]{FK}.

\begin{lemma}\label{lem:largesieveZ}
    Let $s_{a},t_{b}$ be sequences of complex numbers indexed by positive integers. Then for every $M,N\ge 1$
    \[
        \sum_{a\le M} \sum_{b\le N} s_{a}t_{b}\mu^2(2a)\mu^2(2b)\left(\frac{b}{a}\right) \ll_{\epsilon} (M^{\epsilon}N^{1/2} + M^{1/2}N^{\epsilon})\left(\sum_{a\le M} |s_a|^2\right)^{1/2}\left(\sum_{b\le N} |t_b|^2\right)^{1/2}
    \]
    for each $\epsilon > 0$.
\end{lemma}

\begin{proof}
    The same proof as for \cite[Lemma 15]{FK} also applies to this result, where we no longer bound $\sum |s_a|^2$ and $\sum |t_b|^2$ in the argument.
\end{proof}

We also require an analogous large sieve inequality over $\Z[i]$.

\begin{lemma}\label{lem:largesieveZ[i]}
    Let $s_{a},t_{b}$ be sequences of complex numbers indexed by nonzero Gaussian integers $a,b\in \Z[i]$ in the first quadrant. Then for every $M,N\ge 1$
    \[
        \sum_{{\rm Nm}(a)\le M} \sum_{{\rm Nm}(b)\le N} s_{a}t_{b}\mu^2(2a)\mu^2(2b)\left[\frac{b}{a}\right] \ll_{\epsilon} (M^{\epsilon}N^{1/2} + M^{1/2}N^{\epsilon})\left(\sum_{{\rm Nm}(a)\le M} |s_a|^2\right)^{1/2}\left(\sum_{{\rm Nm}(b)\le N} |t_b|^2\right)^{1/2}
    \]
    for each $\epsilon > 0$.
\end{lemma}

\begin{proof}
The result follows mutatis mutandis from the proof of \cite[Lemma 15]{FK} as applied to~\Cref{lem:largesieveZ} above, replacing the reference~\cite[Theorem 1]{heath1995mean} with~\cite[Theorem 1]{onodera2009bound} and using~\cite[Lemma 7]{wilson1969large} for the appropriate generalization of the large sieve to number fields.
\end{proof}

We use in~\Cref{subsec:fourth_fam} the following number field version of the type of Siegel--Walfisz theorem appearing in~\cite[Lemma 13]{FK}.

\begin{lemma}\label{lem:goldstein_siegel_walfisz}
Let $k$ be a number field with discriminant $\Delta_k$ and $\chi$ be a nontrivial primitive ideal class character of conductor $f_\chi$ with $q=N (f_\chi)$, then, for every $A>0$, we have
\[
\sum_{N\mathfrak{p}\leq x} \chi(\mathfrak{p}) \ll_{A,[k:\Q],\epsilon}  (q|\Delta_k|)^{\epsilon} x (\log x)^{-A}.
\]
uniformly for $x\geq 2$.
\end{lemma}

By an ideal class character of conductor $f$ for some ideal $f$ of $k$, we mean a character on the group of fractional ideals coprime to $f$ that is trivial on the group of principal ideals $\equiv 1 \mod^* f$. The power residue symbol over $\Q$ or $\Q(i)$ is an ideal class character in each entry, as $(x/a) = 1$ or $[x/a]=1$ whenever $x\equiv 1 \pmod a$ and $a\ne 2,1+i$ (the second entry is similar, following from quadratic reciprocity).  

\begin{proof}
    This is a direct consequence of \cite[Main Theorem]{goldsteinS-W}. Ideal class characters have no ``infinite part'', and so belong to the set $\mathcal{B}(0)$ in the notation of \cite{goldsteinS-W}. The result then follows by a comparison via $e^{-x} \ll_B x^{-B}$.
\end{proof}


\section{Solving Central Embedding Problems}\label{sec:local-embedding-problem}

Suppose we have a quartic $D_4$-field $\Q(i,\sqrt{\alpha})$ and a surjective homomorphism $\pi:G_\Q\to D_4$ such that $\pi^{-1}(\langle \overline{b}\rangle) = G_{\Q(i,\sqrt{\alpha})}$.   We will now determine when the (global) embedding problem
\begin{equation}\label{eq:D8_embedding_problem}
\begin{tikzcd}
    {}&&&G_\Q\dar{\pi}\dlar[dashed]\\
    1 \rar & Z(D_8) \rar & D_8\rar & D_4 \rar & 1
\end{tikzcd}
\end{equation}
has a proper (i.e., surjective) solution. We note that the center $Z(D_8)\cong C_2$ is contained in the Frattini subgroup of $D_8$, so that any solution is necessarily a proper solution.

\subsection{Existence of a Solution}
Given a global embedding problem, for each place $p$ fix an embedding $G_{\Q_p}\hookrightarrow G_\Q$ and set $\pi_p = \pi|_{G_{\Q_p}}$ to get a local embedding problem
\begin{equation}\label{eq:D8_local_embedding_problem}
\begin{tikzcd}
    {}&&&G_{\Q_p}\dar{\pi_{p}}\dlar[dashed]\\
    1 \rar & Z(D_8) \rar & D_8\rar & D_4 \rar & 1.
\end{tikzcd}
\end{equation}

A central embedding problem has a solution if and only if the corresponding local embedding problems have a solution for each place, including the infinite place, see \cite[page 12]{Serre}. (Serre states this result for odd kernel, but the proof applies in general.) Thus, in order to find a solution to the global embedding problem it suffices to find a solution to each of the corresponding local embedding problems. 

Finding a solution to the local embedding problem requires a little finesse at the prime $p=2$. Fix a set of representatives $\mathcal{S}_{(1+i)}\subseteq \Z[i]\subseteq \Z_2[i]$ of the finite quotient $\Q_2(i)^{\times}/(\Q_2(i)^{\times})^2\cong (\Z/2\Z)^4$ such that each $\delta\in \mathcal{S}_{(1+i)}$ has $\nu_{(1+i)}(\delta) \in \{0,1\}$. Define
\[
    \mathcal{S}_{(1+i)}^{D_8} = \left\{ \delta \in\mathcal{S}_{(1+i)} : \substack{\displaystyle\text{there exists $\psi:G_{\Q_2}\to D_4$ such that }\\\displaystyle\text{$\psi^{-1}(\langle \bar{b}\rangle) = G_{\Q_2(i,\sqrt{\delta})}$ and the local embedding}\\\displaystyle\text{problem \eqref{eq:D8_local_embedding_problem} corresponding to $\psi$ has a solution}}\right\}.
\]

The following theorem gives conditions for when the local embedding problems have solutions.

\begin{theorem}\label{thm:solutions_to_embedding_problem}
Let $\pi:G_\Q\to D_4$ be a surjective homomorphism such that $\pi^{-1}(\langle \bar{a}^2, \bar{b} \rangle) = G_{\Q(i)}$.  Fix some squarefree $\alpha\in \Z[i] - (\Z\cup i\Z)$ such that $G_{\Q(i,\sqrt{\alpha})} = \pi^{-1}(\langle \bar{b}\rangle)$. Write $\alpha = q(x+iy)$ with $q>0$, $x,y\ne 0$, $x$ and $y$ coprime, and $c = x^2 + y^2$. Then the  embedding problem \eqref{eq:D8_embedding_problem} corresponding to $\pi$ has a solution if and only if \begin{enumerate}[(a)]
     \item $\left(\dfrac{c}{p}\right) = 1$ for each rational prime $p\mid \alpha$, 
        \item $\left[\dfrac{\alpha}{\overline{\mathfrak{p}}}\right] = 1$ for each Gaussian prime $\mathfrak{p} \mid \alpha$ for which $\overline{\mathfrak{p}}\nmid \alpha$, and
        \item $\left[\dfrac{\alpha/\delta}{(1+i)}\right]=1$ for some $\delta \in \mathcal{S}_{(1+i)}^{D_8}$ with $\alpha/\delta$ coprime to $(1+i)$.
    \end{enumerate}
\end{theorem}

\begin{proof}
    The proof of this theorem is separated into several cases, namely $p\equiv 1\pmod 4$, $p\equiv 3\pmod 4$, $p=\infty$, and $p=2$.

    We first consider the odd places, which are at most tamely ramified in $\pi:G_\Q\to D_4$. The tamely ramified quotient of $G_{\Q_p}$ is given by the presentation
    \[
        G_{\Q_p}^{\rm tame} = \langle \tau_p, \Fr_p : \Fr_p \tau_p \Fr_p^{-1} = \tau_p^p\rangle
    \]
    where $\Fr_p$ is Frobenius and $\tau_p$ is a generator of tame inertia \cite[Theorem 7.5.2]{NSW}. The local embedding problem at the odd place $p$ has a solution if and only if $\pi_p(\tau_p)$ and $\pi_p(\Fr_p)$ have lifts to $D_8$ respecting the one relation, i.e., if $(\pi_p(\tau_p),\pi_p(\Fr_p)) = (\bar{x},\bar{y})$ then there exist lifts $x,y\in D_8$ satisfying $xyx^{-1} = y^p$.

    Each odd place is unramified in $\Q(i)/\Q$, so $\pi_p(\tau_p) \in V_4 = \{\bar{1},\bar{a}^2,\bar{b},\bar{a}^2\bar{b}\}$ because $\Q(i)$ is the field fixed by $V_4$. The list of all such elements in $D_8$ lifting these have order dividing $4$, so relation is given by $xyx^{-1} = y$ if $p\equiv 1\pmod 4$ and by $xyx^{-1} = y^3$ if $p\equiv 3\pmod 4$.

    \subsubsection*{$p\equiv 1 \pmod 4$}

    A prime $p\equiv 1\pmod 4$ if and only if it splits in $\Q(i)/\Q$, so that $p = \mathfrak{p}\overline{\mathfrak{p}}$. In this case, $\pi_p(G_{\Q_p}) \subset V_4$. Each element in $V_4$ has two possible lifts, so for a pair $(\pi_p(\tau_p),\pi_p(\Fr_p))=(\bar{x},\bar{y})$ there are four possible pairs of lifts $(x,y)$ for which to check the relation $xyx^{-1}=y$. Checking these exhaustively gives the following table, where a $\checkmark$ indicates the local embedding problem has a solution and a $\times$ indicates it does not.

    \begin{center}
    \begin{tabular}{ c | c c c c}
    $\pi_p(\tau_p)$ & $ \bar{1}$ & $\bar{a}^2$& $\bar{b}$ &$\bar{a}^2\bar{b}$ \\
    $\pi_p(\Fr_p)$ \\
    \hline
    $\bar{1}$ &\checkmark & $\checkmark$  &  \checkmark & \checkmark \\ 
    $\bar{a}^2$ & \checkmark & \checkmark   & $\times$ & $\times$   \\  
    $\bar{b}$& \checkmark &  $\times$ &  \checkmark & $\times$  \\
    $\bar{a}^2\bar{b}$&\checkmark&   $\times$ & $\times$ & \checkmark
    \end{tabular}
    \end{center}

The way that $p$ ramifies is determined by how $p$ relates to $\alpha$. Let $L$ be the Galois closure of $\Q(i,\sqrt{\alpha})$.
\begin{itemize}
    \item $\pi_p(\tau_p) = \bar{1}$ if and only if $\mathfrak{p},\overline{\mathfrak{p}}\nmid \alpha$. \begin{proof}
    This follows from both conditions being equivalent to $p$ being unramified in $L$.
    \end{proof}
    The local embedding problem always has a solution in this case.
    \item $\pi_p(\tau_p) = \bar{a}^2$ if and only if $p\mid \alpha$.
    \begin{proof}
    The subfield of $L$ fixed by $\langle \bar{a}^2\rangle$ is $\Q(i,\sqrt{c})$, so $\pi_p(\tau_p) = \bar{a}^2$ implies $p$ is unramified in $\Q(i,\sqrt{c})/\Q$ and ramified in $L/\Q(i,\sqrt{c})$. This is equivalent to $p\nmid c$ and at least one of $\mathfrak{p}$ or $\overline{\mathfrak{p}}$ being ramified in $\Q(i,\sqrt{\alpha})$, so WLOG $\mathfrak{p}\mid \alpha$. Assume for the sake of contradiction that $\overline{\mathfrak{p}} \nmid \alpha$. When writing $\alpha = q(x+iy)$, any Gaussian prime dividing $\alpha$ whose conjugate does not divide $\alpha$ must have $p = \mathfrak{p}\overline{\mathfrak{p}}\mid c = {\rm Nm}(x+iy)$, which is a contradicion. Thus, it must be that $p=\mathfrak{p}\overline{\mathfrak{p}}\mid \alpha$. The converse is proven similarly.
    \end{proof}
    The local embedding problem has a solution if and only if $\pi_p(\Fr_p)\in \langle\bar{a}^2\rangle$, i.e. $p$ splits completely in $\Q(i,\sqrt{c})$. Given that $p$ splits in $\Q(i)$, this is equivalent to $(c/p) = 1$.
    \item $\pi_p(\tau_p) = \bar{b}$ if and only if $\overline{\mathfrak{p}}\mid \alpha$ and $\mathfrak{p}\nmid \alpha$.
    \begin{proof}
    The subfield of $L$ fixed by $\langle \bar{b}\rangle$ is $\Q(i,\sqrt{\alpha})$ which is non-Galois, so $\pi_p(\tau_p) = \bar{b}$ implies one of the primes above $p$ is unramified in $\Q(i,\sqrt{\alpha})/\Q$ and ramified in $L/\Q(i,\sqrt{\alpha})$. WLOG, let $\mathfrak{p}$ be the prime unramified in $\Q(i,\sqrt{\alpha})/\Q$. Given that $L = \Q(i,\sqrt{\alpha},\sqrt{\overline{\alpha}})$, this implies $\mathfrak{p}\mid \overline{\alpha}$, or equivalently $\overline{\mathfrak{p}}\mid \alpha$. We must have $\mathfrak{p}\nmid \alpha$, otherwise we would be in the previous case with $\pi_p(\tau_p) = \bar{a}^2$.
    \end{proof}
    The local embedding problem has a solution if and only if $\pi_p(\Fr_p)\in \langle\bar{b}\rangle$, i.e. $\overline{\mathfrak{p}}$ splits completely in $\Q(i,\sqrt{\alpha})$. Given that $p$ splits in $\Q(i)$, this is equivalent to $[\alpha/\overline{\mathfrak{p}}] = 1$.
    \item $\pi_p(\tau_p) = \bar{a}^2\bar{b}$ if and only if $\mathfrak{p}\mid \alpha$ and $\overline{\mathfrak{p}}\nmid \alpha$.
    \begin{proof}
    This case is analogous to the case that $\pi_p(\tau_p) = \bar{b}$, just where the field fixed by $\langle \bar{a}^2\bar{b}\rangle$ is $\Q(i,\sqrt{\overline{\alpha}})$.
    \end{proof}
    The local embedding problem has a solution if and only if $\pi_p(\Fr_p)\in \langle\bar{a}^2\bar{b}\rangle$, i.e. $\overline{\mathfrak{p}}$ splits completely in $\Q(i,\sqrt{\overline{\alpha}})$. Given that $p$ splits in $\Q(i)$, this is equivalent to $[\alpha/\mathfrak{p}] = 1$.
\end{itemize}

\subsubsection*{$p\equiv 3 \pmod 4$}

A prime is $3\pmod 4$ if and only if it is inert in $\Q(i)/\Q$, so that $p = \mathfrak{p}$ is prime in $\Z[i]$. In this case, $\pi_p(I_p) \subset V_4$ and $\pi_p(\Fr_p)\not\in V_4$. Once again, for a pair $(\pi_p(\tau_p),\pi_p(\Fr_p))=(\bar{x},\bar{y})$ there are four possible pairs of lifts $(x,y)$ for which to check the relation $xyx^{-1}=y^3$. The following table describes which of local embedding problems have a solution.

\begin{center}
\begin{tabular}{c | c c  c c}
$\pi_p(\tau_p)$ & $ \bar{1}$ & $\bar{a}^2$& $\bar{b}$ &$\bar{a}^2\bar{b}$ \\
$\pi_p(\Fr_p)$ \\
\hline
$\bar{a}\bar{b}$ &\checkmark & \checkmark &  $\times$ & $\times$ \\ 
$\bar{a}^3\bar{b}$ & \checkmark & \checkmark &  $\times$ &  $\times$   \\  
$\bar{a}^3$& \checkmark & $\times$ &  $\times$ & $\times$  \\
$\bar{a}$& \checkmark & $\times$ & $\times$ & $\times$
\end{tabular}
\end{center}

The way that $p$ ramifies is determined by how $p$ relates to $\alpha$. We again let $L$ be the Galois closure of $\Q(i,\sqrt{\alpha})$.
\begin{itemize}
    \item $\pi_p(\tau_p) = \bar{1}$ if and only if $p\nmid \alpha$. \begin{proof}
    This follows from both conditions being equivalent to $p$ being unramified in $L$.
    \end{proof}
    The local embedding problem always has a solution in this case.
    \item $\pi_p(\tau_p) = \bar{a}^2$ if and only if $p\mid \alpha$.

    \begin{proof}
    The subfield of $L$ fixed by $\langle \bar{a}^2\rangle$ is $\Q(i,\sqrt{c})$, so $\pi_p(\tau_p) = \bar{a}^2$ implies $p$ is unramified in $\Q(i,\sqrt{c})/\Q$ and ramified in $L/\Q(i,\sqrt{c})$. This is equivalent to $p\nmid c$ and $p$ being ramified in $\Q(i,\sqrt{\alpha})$. Therefore $p\mid \alpha$. The converse is proven similarly.
    \end{proof}
    The local embedding problem has a solution if and only if $\pi_p(\Fr_p)\in \{\bar{a}\bar{b},\bar{a}^3\bar{b}\}$, i.e. $\pi_p(\Fr_p)\not\in \langle \bar{a}\rangle$ as $p$ inert in $\Q(i)$ forces $\pi_p(\Fr_p)\not\in \langle \bar{a}^2,\bar{b}\rangle$. This is equivalent to $p$ being inert in the subfield fixed by $\langle \bar{a}\rangle$, i.e. $p$ inert in $\Q(\sqrt{-c})/\Q$. This is equivalent to $(-c/p) = -1$. Given that $p$ is inert in $\Q(i)$, this is then equivalent to $(c/p) = 1$.
\end{itemize}

\subsubsection*{$p=\infty$}

The infinite prime is easier to address. The decomposition group is given by the presentation
\[
    G_\R = \langle \tau_{\infty} : \tau_\infty^2 = 1\rangle.
\]
We know that $\infty$ is ramified in $\Q(i)/\Q$. Thus, $\pi(\tau_\infty)$ is some element of order $2$ in $D_4$ that is not contained in $V_4$, and the local embedding problem has a solution if and only if that element has a lift to an element of order $2$ in $D_8$. In fact, there is always such a lift: the elements outside of $V_4$ are $\bar{a},\bar{a}^3,\bar{a}\bar{b},\bar{a}^3\bar{b}$. The only ones of these elements which have order $2$ are $\bar{a}\bar{b}$ and $\bar{a}^3\bar{b}$. Thus $\pi(\tau_\infty)\in \{\bar{a}\bar{b},\bar{a}^3\bar{b}\}$. However, these have lifts of order $2$, namely $ab,a^3b\in D_8$ respectively. Thus, the local embedding problem at $\infty$ always has a solution.

\subsubsection*{$p=2$}

Given $\delta\in \mathcal{S}_{(1+i)}$ with $\alpha/\delta$ coprime to $(1+i)$,
\[
\left[\frac{\alpha/\delta}{(1+i)}\right]=1\text{ if and only if }\Q_2(i,\sqrt{\alpha}) = \Q_2(i,\sqrt{\delta}).
\]
In particular, this implies that for each $\alpha$ there is a unique $\delta\in \mathcal{S}_{(1+i)}$ satisfying the above relations. If this unique $\delta$ belongs to $\mathcal{S}_{(1+i)} - \mathcal{S}_{(1+i)}^{D_8}$, then for each $\psi:G_{\Q_2}\to D_4$ with $\psi^{-1}(\langle \bar{b}\rangle) = G_{\Q_2(i,\sqrt{\delta})}$, the local embedding problem corresponding to $\psi$ does not have a solution. As $\Q_2(i,\sqrt{\delta}) = \Q_2(i,\sqrt{\alpha})$, this is equivalent to $\Q_2(i,\sqrt{\alpha})$ not being contained in an octic $D_8$-\'etale algebra over $\Q_2$.

Meanwhile, if this unique $\delta$ does live in $\mathcal{S}_{(1+i)}^{D_8}$ then by definition there exists a homomorphism $\psi:G_{\Q_2}\to D_4$ with $\psi^{-1}(\langle \bar{b}\rangle) = G_{\Q_2(i,\sqrt{\alpha})}$ such that the local embedding problem corresponding to $\psi$ has a solution (or equivalently, $\Q_2(i,\sqrt{\alpha})$ is contained in some octic $D_8$-\'etale algebra over $\Q_2$). Fix one such solution $\widetilde{\psi}:G_{\Q_2}\to D_8$.

We need to show that the local embedding problem corresponding to $\pi_2:G_{\Q_2}\to D_4$ also has a solution. Given that $\pi_2^{-1}(\langle \overline{b}\rangle) = G_{\Q_2(i,\sqrt{\alpha})} = \psi^{-1}(\langle \bar{b}\rangle) $, it must be that there exists some $\gamma\in \Aut(D_4)$ for which $\gamma\psi = \pi_2$. Given that $Z(D_8)$ is a characteristic subgroup of $D_8$, the quotient map $q:D_8\to D_4$ induces a homomorphism $\Aut(D_8) \to \Aut(D_4)$. This map is surjective, which can be checked by hand: each of the four inner automorphisms of $D_4$ trivially have a lift to $\Aut(D_8)$, and the subgroup of inner automorphisms has index $2$ in $\Aut(D_4)$. Thus, it suffices to find a single outer automorphism with a lift. The outer automorphism sending the generators $\overline{a},\overline{b}\mapsto \overline{a},\overline{a}\overline{b}$ has a lift in $\Aut(D_8)$ that sends the generators $a,b \mapsto a,ab$. Thus, there exists some $\widetilde{\gamma}\in \Aut(D_8)$ that projects on to $\gamma$. In particular, $\widetilde{\gamma}\widetilde{\psi}:G_{\Q_2}\to D_8$ is a homomorphism for which $q\widetilde{\gamma}\widetilde{\psi} = \gamma\psi = \pi_2$, and is therefore a solution to the local embedding problem corresponding to $\pi_2$. This concludes the proof.
\end{proof}

\subsection{Parametrizing Solutions}
Theorem \ref{thm:solutions_to_embedding_problem} classifies when the embedding problem has a solution. In this section, we will parametrize all the solutions to the embedding problem via quadratic twists. 

\begin{theorem}\label{thm:enumerate_K1}
    Let $\pi:G_\Q\to D_4$ be a surjective homomorphism. Let $K$ be the field fixed by $\pi^{-1}(\langle \overline{b}\rangle)$. 
 If $\widetilde{\pi}:G_\Q\to D_8$ is a solution to the embedding problem \eqref{eq:D8_embedding_problem} corresponding to $\pi$, then each of the following is true:  
    \begin{enumerate}[(i)]
        \item The set of all solutions to the embedding problem is
        \[
            \left\{\chi_d*\widetilde{\pi} : d \text{ is a quadratic discriminant}\right\},
        \]
        where $\chi_d:G_\Q\to C_2 = Z(D_8)$ is the quadratic character with discriminant $d$ and $\chi_d*\widetilde{\pi}$ is the map sending $x\mapsto \chi_d(x)\widetilde{\pi}(x)$.
        \item Letting $\mu\in K$ be such that $K(\sqrt{\mu})$ is the  fixed field of $\widetilde{\pi}^{-1}(\langle b\rangle)$, then $K(\sqrt{d\mu})$ is the  fixed field of $(\chi_d*\widetilde{\pi})^{-1}(\langle b\rangle)$. 
        \item There exists a solution to \eqref{eq:D8_embedding_problem} that is ramified at no more than the primes dividing $2\disc(K)\infty$.
    \end{enumerate}
\end{theorem}

\begin{proof}   Given a quadratic discriminant $d$, $\chi_d*\widetilde{\pi}$ is easily seen to be a solution to the embedding problem.  Conversely, if $\varphi : G_{\Q} \rightarrow D_8$ is a solution to the embedding problem then $x \mapsto \varphi(x)\widetilde{\pi}(x^{-1})$ defines a homomorphism (since $C_2$ is central) mapping $G_{\Q} \rightarrow C_2$.  Since $\Hom(G_\Q,C_2)$ is the set of quadratic characters, $\varphi(x)\widetilde{\pi}(x^{-1}) = \chi_d(x)$, for some quadratic discriminant $d$. It follows that $\varphi = \chi_d*\widetilde{\pi}$.

For (ii), let $\sigma \in (\chi_d*\widetilde{\pi})^{-1}(\langle b\rangle)$.  So $\chi_d(\sigma)\widetilde{\pi}(\sigma) = (\chi_d*\widetilde{\pi})(\sigma) \in \langle b\rangle$.  First, if $\chi_d(\sigma) = 1$, then $\widetilde{\pi}(\sigma) \in \langle b\rangle$ and so $\sigma$ fixes both 
$\sqrt{d}$ and $\sqrt{\mu}$.  Now, if $\chi_d(\sigma) = a^4 \in Z(D_8)$, then $\widetilde{\pi}(\sigma) \in \{a^4,a^4b\}$, implying that $\sigma$ fixes neither
$\sqrt{d}$ nor $\sqrt{\mu}$.  In either case, $\sigma$ fixes $\sqrt{d\mu}$.  Therefore, the fixed field of $(\chi_d*\widetilde{\pi})^{-1}(\langle b\rangle)$ is $K(\sqrt{d\mu})$.
    This proves part (ii).

    Part (iii) follows directly from the proof of \cite[Corollary 2.1.8]{Serre} together with the fact that $\pi$ is ramified only at primes dividing $2\disc(K)\infty$. (Note that Serre states this only in the context of odd kernel, but the proof goes through for degree $2$ as well.)
\end{proof}

\subsection{Discriminants of Quadratic Twists}
 
In order to give an asymptotic count of solutions, we need to understand the discriminant of all the homomorphisms parametrized in Theorem \ref{thm:enumerate_K1}. We determine the odd part of the discriminant first. 

\begin{proposition}\label{prop:discriminant}
Let $\varphi:G_\Q\to D_8$ be a homomorphism for which $\varphi^{-1}(\langle a^2,b\rangle)$ fixes $\Q(i)$ and the fixed field of $\varphi^{-1}(\langle a^4,b\rangle)$ is of the form $\Q(i,\sqrt{\alpha})$
for some squarefree $\alpha\in \Z[i] \setminus (\Z\cup \Z i)$, and suppose $\varphi$ is unramified away from primes dividing $2{\rm Nm}(\alpha)\infty$. 

    Then for any quadratic discriminant $d$,
    \[
        |{\rm disc}(\chi_d*\varphi)| = \disc((\chi_d*\varphi)|_{G_{\Q_2}})\frac{d^4}{(d,8{\rm Nm}(\alpha))^4}q^6c_{\rm odd}^3,
    \]
    where $q$ and $c$ are defined as in Theorem \ref{thm:D4_classification} and we recall $c_{\rm odd} = c (1+i)^{-\nu_{(1+i)}(c)} = c 2^{-\nu_2(c)}$ is the odd part of $c$.
\end{proposition}

\begin{proof}

    Let $p\ne 2$ be a prime, $I_p \subseteq G_{\Q_p}$ be the inertia group at $p$, and $\tau_p\in I_p$ be a (representative of a) generator of tame inertia. The only prime that can wildly ramify in a $D_8$-extension is $2$, so it suffices to consider tame ramification in this proof. By assumption, if $\varphi$ ramifies at $p$ then  $p\mid 2{\rm Nm}(\alpha)\infty$, i.e., $p$ must ramify in $\Q(i,\sqrt{\alpha})$, and therefore $\varphi(\tau_p)\not\in \langle a^4\rangle$.

    If $p\nmid d$ then $\chi_d(\tau_p)=1$, so $(\chi_d*\varphi)(\tau_p)=\varphi(\tau_p)$. This implies $\nu_p({\rm disc}(\chi_d*\varphi)) = \nu_p({\rm disc}(\varphi))$. If $p\mid d$ and $\varphi(\tau_p) \ne 1$, then $(\chi_d*\varphi)(\tau_p) = \varphi(\tau_p)a^4$ with $\varphi(\tau_p)\not\in \langle a^4\rangle$. It then follows from Lemma \ref{lem:index_8} that
    \[
        \nu_p({\rm disc}(\chi_d*\varphi)) = \ind_8(\varphi(\tau_p) a^4) = \ind_8(\varphi(\tau_p)) = \nu_p(\disc(\varphi)).
    \]
    Finally, if $p\mid d$ and $\varphi(\tau_p) = 1$ then $(\chi_d *\varphi)(\tau_p)=a^4$. Thus,
    \[
        \nu_p(\disc(\chi_d*\varphi)) = \ind_8(a^4) = 4.
    \]
    Thus, we have proven that the odd part of ${\rm disc}(\chi_d*\varphi)$ is given by
    \[
        \frac{d^4}{(d,8{\rm Nm}(\alpha))^4}\disc(\varphi).
    \]
    It then suffices to calculate the discriminant of $\varphi$. The only finite ramified primes are precisely those dividing $2{\rm Nm}(\alpha) = 2q^2c$, where the conditions on $\alpha$ necessarily make $q$ and $c$ coprime.
    
    If $p\mid q$, then we know that $p$ is unramified in $\Q(i,\sqrt{c})$. Thus $\varphi(\tau_p)$ fixes $\Q(i,\sqrt{c})$, i.e. $\varphi(\tau_p) \in\langle a^2\rangle$. But we know that $p$ ramified in $\Q(i,\sqrt{\alpha})$, so $\varphi(\tau_p) \not\in \langle a^4\rangle$. Thus, $\varphi(\tau_p)\in\{a^2,a^6\}$, each of which has index $6$ by \Cref{lem:index_8}. Thus
    \[
        \nu_p({\rm disc}(\varphi)) = 6.
    \]
    Then, if $p\mid c_{\rm odd}$, it follows that $p$ is unramified in $\Q(i)$ and ramified in $\Q(i,\sqrt{c})$, so that $\varphi(\tau_p)\in \langle a^2,b\rangle$ and $\varphi(\tau_p) \not\in \langle a^2\rangle$. Thus, $\varphi(\tau_p)\in\{b, a^2b, a^4b, a^6b\}$, each of which has index $3$ by Lemma \ref{lem:index_8}. Thus,
    \[
        \nu_p({\rm disc}(\varphi)) = 3.
    \]
    Multiplying the contributions of these primes together concludes the proof, where $\disc((\chi_d*\varphi)|_{G_{\Q_2}})$ is the $2$-part of the discriminant.
\end{proof}

Next, we focus on the $2$-part of the discriminant. Malle's index function only controls the power of tame primes in the discriminant; the wild prime requires some more work.  For $d$ a quadratic discriminant, we write $d=d_2d_{\rm odd}$ with $d_2 \in \{1,-4,8,-8\}$ and $d_{\rm odd}$ an odd quadratic discriminant. 

\begin{proposition}\label{prop:2part}
    Choose $\varphi:G_\Q\to D_8$ and $\alpha\in \Z[i]$  as in \Cref{prop:discriminant} with
    \[
        \disc(\varphi|_{G_{\Q_2}}) = \min_{n\text{ quad.\ disc.}} \disc((\chi_n*\varphi)|_{G_{\Q_2}}).
    \]
    Let $d\in \Z$ be a quadratic discriminant. 
    Let 
    $\delta_{\alpha}\in \mathcal{S}_{(1+i)}^{D_8}$ be the unique element such that 
    $\Q_2(i,\sqrt{\delta_{\alpha}})=\Q_2(i,\sqrt{\alpha})$.    
    Then the $2$-part of the discriminant of $\chi_d*\varphi$ depends only on $\delta_\alpha$ and $d_2$. In other words, there exists a function $h:\mathcal{S}_{(1+i)}^{D_8}\times\{1,-4,8,-8\}\to \Z$ such that
    \[
        \disc((\chi_d*\varphi)|_{G_{\Q_2}}) = 2^{h(\delta_{\alpha},d_2)}.
    \]
\end{proposition}

\begin{proof}
    Let $\pi:G_\Q\to D_4$ be a homomorphism for which  $\pi^{-1}(\langle \bar{b}\rangle) = G_{\Q(i,\sqrt{\alpha})}$. The choice of $\varphi$ implies that $\disc(\varphi|_{G_{\Q_2}})$ is the smallest discriminant of any \'etale algebra solving the local embedding problem over $\pi|_{G_{\Q_2}}$. As $\Q_2(i,\sqrt{\alpha}) = \Q_2(i,\sqrt{\delta_{\alpha}})$ by definition, this implies $\disc(\varphi|_{G_{\Q_2}})$ is determined completely by $\delta_\alpha$.

    Let $I_2$ be the inertia group at $2$. We note that when $d$ is odd, $(\chi_d*\varphi)(I_2)=\varphi(I_2)$.  
    Thus, it follows that
    \begin{align*}
        \disc((\chi_d*\varphi)|_{G_{\Q_2}}) = \disc((\chi_{d_2}*\varphi)|_{G_{\Q_2}}).
    \end{align*}
    Hence, the discriminant depends only on $d_2$ and $\delta_\alpha$, which concludes the proof.
\end{proof}

\section{The Counting Function}\label{sec:counting-function}

The purpose of this section is to combine our work solving embedding problems with our work computing discriminants to prove the explicit description for the counting function as a character sum.

First we set down some notation. Let $D = (D_0, D_1, D_2, \mathcal{D}_3, \mathcal{D}_4) \in (\Z_{>0})^3\times\Z[i]^2$ with each entry coprime to $(1+i)$.  Let $\delta \in \mathcal{S}_{(1+i)}^{D_8}$ and factor $\delta$ as $\delta = \delta_{\text{odd}}(1+i)^{\nu_{(1+i)}(\delta)}$.  Let
\[
    \kappa_\delta(D) = \left[\frac{i^{{\rm Re}(D_1\mathcal{D}_3)}(1+i)^{\nu_{(1+i)}(\delta)}}{\overline{D_1\mathcal{D}_3}}\right]\left(1 + \left[\frac{D_1D_2\mathcal{D}_3\mathcal{D}_4/\delta_{\text{odd}}}{(1+i)}\right]\right),
\]
which we remark is independent of $D_0$. Define
\begin{align}\label{eq:quadratic_symbol_summand}
    f_\delta(D) = \frac{\mu(2D_0 D_1D_2{\rm Nm}(\mathcal{D}_3){\rm Nm}(\mathcal{D}_4))^2}{8}\left(\frac{{\rm Nm}(\mathcal{D}_4)}{D_1}\right)\left(\frac{D_2}{{\rm Nm}(\mathcal{D}_3)}\right)\left[\frac{\mathcal{D}_4}{\overline{\mathcal{D}_3}}\right]\kappa_\delta(D).
\end{align}
We also define notation for certain sums that recur in the coming sections:
    \begin{align*}
         S_\delta(X) = \#\Bigg\{\varphi\in \Sur(G_\Q,D_8) :& \substack{\displaystyle \varphi^{-1}(\langle a^2,b\rangle) = G_{\Q(i)},\ |\disc(\varphi)|\le X,\\\displaystyle \varphi_2^{-1}(\langle a^4,b\rangle) = G_{\Q_2(i,\sqrt{\delta})}}\Bigg\}
    \end{align*}
    and
\[
S(X) = \#\{\varphi\in \Sur(G_\Q,D_8):\varphi^{-1}(\langle a^2,b\rangle)= G_{\Q(i)},\ |\disc(\varphi)|\le X\},
\]
so that $S(X) = \sum_{\delta\in \mathcal{S}_{(1+i)}^{D_8}} S_\delta(X)$.

\begin{theorem}\label{thm:counting_function}
    With the notation above, for each $\delta\in \mathcal{S}_{(1+i)}^{D_8}$ we have 
    \begin{align*}
        S_\delta(X)
        =&  
        \sum_{j\in \{1,-4,8,-8\}}\left(\sum_{\substack{2^{h(\delta, j)}D_0^4D_1^6D_2^6{\rm Nm}(\mathcal{D}_3)^3{\rm Nm}(\mathcal{D}_4)^3\le X \\ \mathcal{D}_3\mathcal{D}_4\not\in\{\pm1,\pm i\}}} f_{\delta}(D)\right),
    \end{align*}
    where $h(x,y)$ is the function appearing in Proposition~\ref{prop:2part} and the sum is over all $D_0,D_1,D_2\in\Z_{>0}$ and $\mathcal{D}_3,\mathcal{D}_4\in \Z[i]$.
\end{theorem}

    It will be useful to know that the sum over the missing terms (i.e., those with $\mathcal{D}_3\mathcal{D}_4 \in\{\pm1,\pm i\}$) is smaller than the main term and so is small enough to be absorbed by the error term.
\begin{lemma}\label{lem:missing-terms-bound} With notation as above, 
        \begin{align*} 
        \sum_{j\in \{1,-4,8,-8\}}\left(\sum_{\substack{2^{h(\delta, j)}D_0^4D_1^6D_2^6{\rm Nm}(\mathcal{D}_3)^3{\rm Nm}(\mathcal{D}_4)^3\le X \\ \mathcal{D}_3\mathcal{D}_4\in\{\pm1,\pm i\}}} f_{\delta}(D)\right) \ll X^{1/4}
    \end{align*}
\end{lemma}
\begin{proof}
   Noting that all quadratic symbols have absolute value $1$, we find that 
    \[
        \sum_{j\in\{1,-4,8,-8\}}\sum_{\substack{2^{h(\delta,j)}D_0^4D_1^6D_2^6{\rm Nm}(\mathcal{D}_3)^3{\rm Nm}(\mathcal{D}_4)^3 \le X\\ \mathcal{D}_3\mathcal{D}_4\in \{\pm 1, \pm i\}}}f_\delta(D)
        \ll 
        \sum_{D_0^4D_1^6D_2^6 \le X} 1  
        \ll X^{1/4}.     \qedhere
    \]
\end{proof}

\subsection{Characteristic Function for the Embedding Problem}
In the proof of~\Cref{thm:counting_function}, we fiber over surjections to $D_4$ and use a characteristic function for the properties in Theorem \ref{thm:solutions_to_embedding_problem}. For $\pi\in\Sur(G_\Q,D_4)$ and squarefree $\alpha\in \Z[i] - (\Z\cup \Z i)$ such that $\pi^{-1}(\langle \bar{b}\rangle)$ fixes $\Q(i,\sqrt{\alpha})$, let $\mathbbold{1}(\delta,\alpha)$ be the characteristic function of the following property: the global embedding problem \eqref{eq:D8_embedding_problem} for $\pi$ has a solution and $\Q_2(i,\sqrt{\delta})$ is the fixed field of $\pi_2^{-1}(\langle\bar{b}\rangle)$. 

\begin{proposition}\label{prop:embedding-soluble-or-not}
    Let $\delta\in \mathcal{S}_{(1+i)}^{D_8}$ and $\pi\in\Sur(G_\Q,D_4)$. Fix some squarefree $\alpha\in \Z[i] - (\Z\cup \Z i)$ such that $ G_{\Q(i,\sqrt{\alpha})} = \pi^{-1}(\langle \bar{b}\rangle)$. Then, if $\nu_{(1+i)}(\alpha) = \nu_{(1+i)}(\delta)$, we have 
    \[
        \mathbbold{1}(\delta,\alpha) = \sum_{D_1D_2\mathcal{D}_3\mathcal{D}_4 = \alpha_{\rm odd}  }\frac{\mu(2D_1D_2{\rm Nm}(\mathcal{D}_3){\rm Nm}(\mathcal{D}_4))^2}{2^{\omega({\rm Nm}(\alpha))-\nu_{(1+i)}(\delta)+3}}\left(\frac{{\rm Nm}(\mathcal{D}_4)}{D_1}\right)\left(\frac{D_2}{{\rm Nm}(\mathcal{D}_3)}\right)\left[\frac{\mathcal{D}_4}{\overline{\mathcal{D}_3}}\right]\kappa_\delta(D),
    \]
    where the sum is over $D_1,D_2\in \Z_{>0}$ and $\mathcal{D}_3,\mathcal{D}_4\in \Z[i]$. Otherwise, if $\nu_{(1+i)}(\alpha)\ne \nu_{(1+i)}(\delta)$ then $\mathbbold{1}(\delta,\alpha) = 0$. 
\end{proposition}
\begin{proof} 
If $\nu_{(1+i)}(\alpha)\ne \nu_{(1+i)}(\delta)$, then $\Q_2(i,\sqrt{\alpha})\ne \Q_2(i,\sqrt{\delta})$, so $\pi_2^{-1}(\langle \bar{b}\rangle)$ does not fix $\Q_2(i,\sqrt{\delta})$. By definition, $\mathbbold{1}(\delta,\alpha) = 0$ in this case.

Given $\alpha$ and $\delta$ as in the theorem with $\nu_{(1+i)}(\alpha) = \nu_{(1+i)}(\delta)$, write $\alpha = q(x+iy)$ for $q>0$ odd, $x,y\ne 0$ and coprime, and let $c = x^2+y^2$. It is immediate from Theorem \ref{thm:solutions_to_embedding_problem} that the characteristic function can be expressed as the following product:
      \[
        \mathbbold{1}(\delta,\alpha)=\left(\frac{1+\left[\frac{\alpha/\delta}{(1+i)}\right]}{2}\right)
        \prod_{p\mid \alpha}\left(\frac{1 + (c/p)}{2}\right) \prod_{\substack{\mathfrak{p}\mid \alpha\\\overline{\mathfrak{p}}\nmid \alpha 
        }}\left(\frac{1 + [\alpha/\overline{\mathfrak{p}}]}{2}\right),
    \]
    where $p$ varies over positive odd rational primes and $\mathfrak{p}$ varies over non-rational prime ideals in $\Z[i]$. Note that, since $(1+i)=(1-i)$ as ideals, the last product naturally excludes $\mathfrak{p} = (1+i)$.     
    It suffices to show that this expression is equivalent to the one in the theorem statement.
    
    A rational prime divides $\alpha$ if and only if it divides $q$, while an odd Gaussian prime divides $\alpha$ and its conjugate does not divide $\alpha$ if and only if it divides $x+iy$. Distributing the products yields the equation 
    \[
        \mathbbold{1}(\delta,\alpha)=\frac{1}{2} \left(1+\left[\frac{\alpha/\delta}{(1+i)}\right]\right)2^{-\omega(q)}\left(\sum_{I\mid (q)} \left(\frac{c}{I}\right)\right) 2^{-\omega(c_{\rm odd})
        }\left(\sum_{\mathfrak{a} \mid (x+iy)} \left[\frac{\alpha}{\overline{\mathfrak{a}}}\right]\right),
    \]
    where $I$ is a rational ideal and $\mathfrak{a}$ is an odd (that is, coprime to $(1+i)$) Gaussian ideal. The factor $2^{-\omega(c_{\rm odd})}$ comes from noting that $x+iy$ being squarefree implies the number of rational primes dividing $c_{\rm odd}$ is the same as the number of odd Gaussian prime ideals dividing $x+iy$. We also note that $\omega(c_{\rm odd}) = \omega(c) - \nu_{(1+i)}(\delta)$, as $\nu_{(1+i)}(\delta) = \nu_{(1+i)}(\alpha) = \nu_{(1+i)}(x+iy)$.

    We let $D_1$, $D_2\in\Z_{>0}$ such that $(D_1)=I$ and $D_2 = q/D_1$.  We further let $\mathcal{D}_3$, $\mathcal{D}_4 \in \Z[i]$ be relatively prime to $1+i$ such that $(\mathcal{D}_3) = \mathfrak{a}$ and $\mathcal{D}_4 = (x+iy)(1+i)^{-\nu_{(1+i)}(\alpha)}/\mathcal{D}_3 = \alpha_{\rm odd}/(q\mathcal{D}_3)$. We note that rational integer ideals have a unique positive generator and Gaussian integers have $4$ associates, so in switching from the ideals $I$ and $\mathfrak{a}$ to the elements $D_1$ and $\mathcal{D}_3$ we pick up a factor of $\frac{1}{4}$.
    
    Pulling the sums to the outside, we now have
    \begin{align*}
        \mathbbold{1}(\delta,\alpha)=\sum_{\substack{D_1D_2=q\\\mathcal{D}_3\mathcal{D}_4 = \alpha_{\rm odd}/q}}& \frac{1}{2^{\omega(q) + \omega(c) - \nu_{(1+i)}(\delta)
        +3}}\left(\frac{2^{\nu_{(1+i)}(\delta)}\mathcal{D}_3\overline{\mathcal{D}_3}\mathcal{D}_4\overline{\mathcal{D}_4}}{D_1}\right)\\
        &\cdot \left[\frac{ (1+i)^{\nu_{(1+i)}(\delta)}D_1D_2\mathcal{D}_3\mathcal{D}_4}{\overline{\mathcal{D}_3}}\right]\left(1+\left[\frac{\alpha/\delta}{(1+i)}\right]\right),
    \end{align*}
    where the sum is over integers $D_1,D_2\in \Z_{>0}$ and Gaussian integers $\mathcal{D}_3,\mathcal{D}_4\in\Z[i]$. 
      
     Note that \Cref{lem:Lemmermeyer_prop4.2} implies that
    \[
    \left(\frac{2^{\nu_{(1+i)}(\delta)}}{D_1 } \right) \left[ \frac{(1+i)^{\nu_{(1+i)}(\delta)}}{\overline{ \mathcal{D}_3}}\right]= 
    \left[\frac{(1+i)^{\nu_{(1+i)}(\delta)}}{D_1 } \right] \left[ \frac{(1+i)^{\nu_{(1+i)}(\delta)}}{\overline{ \mathcal{D}_3}}\right]
    =
    \left[\frac{(1+i)^{\nu_{(1+i)}(\delta)}}{\overline{D_1 \mathcal{D}_3}} \right].
    \]
    \Cref{lem:Lemmermeyer_prop4.2},~\Cref{prop:Lemmermeyer_prop5.1}, Lemma \ref{lem:p_over_p_bar}, and the fact that $D_1$ is an odd integer imply that 
    \[
        \left[\frac{\mathcal{D}_3}{\overline{\mathcal{D}_3}}\right] 
         = \left[\frac{i^{{\rm Re}(\mathcal{D}_3)}}{\overline{\mathcal{D}_3}}\right] = \left[\frac{i^{{\rm Re}(D_1\mathcal{D}_3)}}{\overline{\mathcal{D}_3}} \right] = \left[\frac{i^{{\rm Re}(D_1\mathcal{D}_3)}}{\overline{\mathcal{D}_3}} \right]\left[\frac{i^{{\rm Re}(D_1\mathcal{D}_3)}}{\overline{D_1}} \right] = \left[\frac{i^{{\rm Re}(D_1\mathcal{D}_3)}}{\overline{D_1\mathcal{D}_3}}\right].
    \]
    
Putting this together, we see the expression can be written as
    \[
        \mathbbold{1}(\delta,\alpha)=\sum_{\substack{D_1D_2=q\\\mathcal{D}_3\mathcal{D}_4 = \alpha_{\rm odd}/q}}\frac{1}{2^{\omega(q) + \omega(c)-\nu_{(1+i)}(\delta)+3}}\left(\frac{\mathcal{D}_3\overline{\mathcal{D}_3}\mathcal{D}_4\overline{\mathcal{D}_4}}{D_1}\right)\left[\frac{ D_1D_2\mathcal{D}_4}{\overline{\mathcal{D}_3}}\right]\kappa_\delta(D).
    \]
    Now, given $D_1D_2=q$ and $\mathcal{D}_3\mathcal{D}_4 = \alpha_{\rm odd}/q$, since $\alpha$ is squarefree in $\Z[i]$, $\omega(q) + \omega(c) = \omega({\rm Nm}(\alpha))$ and $\mu(2D_1D_2{\rm Nm}(\mathcal{D}_3){\rm Nm}(\mathcal{D}_4))^2 = 1$.  Thus, in the above expression, 
    \[\frac{1}{2^{\omega(q) + \omega(c)-\nu_{(1+i)}(\delta)+3}} = \frac{\mu(2D_1D_2{\rm Nm}(\mathcal{D}_3){\rm Nm}(\mathcal{D}_4))^2}{2^{\omega({\rm Nm}(\alpha))-\nu_{(1+i)}(\delta)+3}}.
    \]
    Further, we note that this new expression is equal to zero for $D_1, D_2 \in \Z_{>0}$ and $\mathcal{D}_3,\mathcal{D}_4 \in \Z[i]$ such that $D_1D_2\mathcal{D}_3\mathcal{D}_4= \alpha_{\rm odd}$, unless $D_1D_2=q$ and $\mathcal{D}_3\mathcal{D}_4 = \alpha_{\rm odd}/q$.  Thus 
    \[
        \mathbbold{1}(\delta,\alpha)=\sum_{D_1D_2\mathcal{D}_3\mathcal{D}_4 = \alpha_{\rm odd}} \frac{\mu(2D_1D_2{\rm Nm}(\mathcal{D}_3){\rm Nm}(\mathcal{D}_4))^2}{2^{\omega({\rm Nm}(\alpha))-\nu_{(1+i)}(\delta)+3}}\left(\frac{\mathcal{D}_3\overline{\mathcal{D}_3}\mathcal{D}_4\overline{\mathcal{D}_4}}{D_1}\right)\left[\frac{D_1D_2\mathcal{D}_4}{\overline{\mathcal{D}_3}}\right]\kappa_\delta(D),
    \]
    where the sum is over $D_1, D_2 \in \Z_{>0}$ and $\mathcal{D}_3,\mathcal{D}_4 \in \Z[i]$.
    \\
    Finally, we simplify the quadratic symbols. Since $\mathcal{D}_3\overline{\mathcal{D}_3} = {\rm Nm}_{\Q(i)/\Q}(\mathcal{D}_3) \equiv 1 \pmod 4$, it follows from
    by Lemma \ref{lem:Lemmermeyer_prop4.2}(2) that
    \[
        \left(\frac{\mathcal{D}_3\overline{\mathcal{D}_3}}{D_1}\right)\left[\frac{D_1}{\overline{\mathcal{D}_3}}\right] = \left(\frac{\mathcal{D}_3\overline{\mathcal{D}_3}}{D_1}\right)\left(\frac{D_1}{\mathcal{D}_3\overline{\mathcal{D}_3}}\right) = 1,
    \text{  and  }
        \left[\frac{D_2}{\overline{\mathcal{D}_3}}\right] = \left(\frac{D_2}{\mathcal{D}_3\overline{\mathcal{D}_3}}\right) = \left(\frac{D_2}{{\rm Nm}(\mathcal{D}_3)}\right).
    \]
    The proposition is now immediate.
\end{proof}

\subsection{Proof of Theorem \ref{thm:counting_function}}
\begin{proof}
     Fix $\delta\in\mathcal{S}_{(1+i)}^{D_8}$. We compute the size of this set in terms of $f_{\delta}(D)$ by combining \Cref{thm:enumerate_K1}, \Cref{prop:discriminant}, \Cref{prop:2part}, and \Cref{prop:embedding-soluble-or-not}.

    Fix $\pi:G_\Q\to D_4$ for which the embedding problem \eqref{eq:D8_embedding_problem} has a solution and $\pi_2^{-1}(\langle\bar{b}\rangle) = G_{\Q_2(i,\sqrt{\delta})}$. Choose a squarefree $\alpha\in \Z[i]-(\Z\cup \Z i)$ for which $G_{\Q(i,\sqrt{\alpha})} = \pi^{-1}(\langle \bar{b}\rangle)$. Write $\alpha = q(x+iy)$ with $c = x^2+y^2$ as in \Cref{thm:D4_classification}.

Using \Cref{thm:enumerate_K1}, we fix a solution $\widetilde{\pi}$ to the embedding problem that is unramified away from $2{\rm Nm}(\alpha)\infty$ and note that $\chi_d*\widetilde{\pi}$ parametrizes all solutions.

    Then, \Cref{prop:discriminant} and \Cref{prop:2part} imply that
    \[
        |\disc(\chi_d*\widetilde{\pi})| = 2^{h(\delta,d_2)} \frac{d_{\rm odd}^4}{(d_{\rm odd},{\rm Nm}(\alpha))^4}q^6 c_{\rm odd}^3,
    \]
    where $d_2\in\{1,-4,8,-8\}$ and $d=d_2d_{\rm odd}$. In total, we conclude that
    \begin{align*}
        \#\left\{\varphi : \substack{\displaystyle\text{solution to the embedding problem \eqref{eq:D8_embedding_problem}}\\\displaystyle\text{corresponding to }\pi\text{ with }|\disc(\varphi)| \le X}\right\}
        &=\sum_{\substack{d\text{ quad. disc.}\\2^{h(\delta,d_2)}\frac{d_{\rm odd}^4}{(d_{\rm odd},{\rm Nm}(\alpha))^4}q^6 c_{\rm odd}^3\le X}} 1.
    \end{align*}
    
    We decompose $|d_{\rm odd}| = nD_0$ for $D_0>0$ coprime to $2{\rm Nm}(\alpha)$ and $n= (d_{\rm odd}, {\rm Nm}(\alpha))$. The pairs $(n,D_0)$ with $n\ge 1$, $D_0\in \Z_{>0}$, $2nD_0$ squarefree, and $n\mid {\rm Nm}(\alpha)$ correspond bijectively to the absolute values of odd quadratic discriminants. Thus, summing over $j\in \{1,-4,8,-8\}$ and pairs $(n,D_0)$ is equivalent to summing over solutions to the embedding problem, and we can now write
    \begin{align*}
        &\#\left\{\varphi : \substack{\displaystyle\text{solution to the embedding problem \eqref{eq:D8_embedding_problem}}\\\displaystyle\text{corresponding to }\pi\text{ with }|\disc(\varphi)| \le X}\right\}\\
        &= \sum_{j\in\{1,-4,8,-8\}} \sum_{\substack{D_0\in \Z_{>0}\\(D_0,2{\rm Nm}(\alpha))=1\\2^{h(\delta,j)}D_0^4q^6 c_{\rm odd}^3\le X}}\sum_{n\mid {\rm Nm}(\alpha)}\mu(2nD_0)^2\\
        &= \sum_{j\in\{1,-4,8,-8\}}\sum_{\substack{D_0\in \Z_{>0}\\2^{h(\delta,j)}D_0^4q^6 c_{\rm odd}^3\le X}}\mu(2D_0{\rm Nm}(\alpha))^2\left(\sum_{\substack{n\mid {\rm Nm}(\alpha)\\\nu_2(n)=0}}\mu(n)^2\right)\\
        &= \sum_{j\in\{1,-4,8,-8\}}\sum_{\substack{D_0\in \Z_{>0}\\2^{h(\delta,j)}D_0^4q^6 c_{\rm odd}^3\le X}}\mu(2D_0{\rm Nm}(\alpha))^2 2^{\omega({\rm Nm}(\alpha)) - \nu_{(1+i)}(\delta)}.
    \end{align*}
    The collection of homomorphisms we are interested in is partitioned by homomorphisms $\pi:G_\Q\to D_4$, so that 
    \begin{align*}
  S_\delta(X) =\sum_{\pi} \#\left\{\varphi : \substack{\displaystyle\text{solution to the embedding problem \eqref{eq:D8_embedding_problem}}\\\displaystyle\text{corresponding to }\pi\text{ with }|\disc(\varphi)| \le X}\right\},
    \end{align*}
    where the sum is over $\pi\in\Sur(G_\Q,D_4)$ for which $ \pi^{-1}(\langle\bar{a}^2,\bar{b}\rangle) = G_{\Q(i)}$  and $\pi_2^{-1}(\langle\bar{b}\rangle) = G_{\Q_2(i,\sqrt{\delta})}$. 
    A given summand is nonzero if and only if the embedding problem \eqref{eq:D8_embedding_problem} corresponding to  $\pi$ has a solution.  In this case, the summand is quantified by \Cref{prop:embedding-soluble-or-not}.

    To put these results together, it will be convenient to rewrite the sum over $\pi$ as a sum over squarefree $\alpha\in \Z[i] - (\Z\cup \Z i)$. Consider the map
        \[
        \left\{\pi\in \Sur(G_\Q,D_4) : \substack{\displaystyle \pi^{-1}(\langle 
        \bar{a}^2,\bar{b}\rangle)= G_{\Q(i)},\\\displaystyle \pi_2^{-1}(\langle\bar{b}\rangle) = G_{\Q_2(i,\sqrt{\delta})}   }\right\} \to \left\{\alpha\in \Z[i] - (\Z\cup \Z i) : \text{squarefree}\right\}/\{\pm 1\},
    \]
    defined by sending $\pi \mapsto \alpha$ if $\pi^{-1}(\langle \bar{b}\rangle) = G_{\Q(i,\sqrt{\alpha})}$. This map is well-defined as squarefree $\alpha_1,\alpha_2$ satisfy $\Q(i,\sqrt{\alpha_1}) = \Q(i,\sqrt{\alpha_2})$ if and only if $\alpha_1 = \pm \alpha_2$.
    The image of this map is precisely those squarefree $\alpha$ for which $\Q_2(i,\sqrt{\delta}) = \Q_2(i,\sqrt{\alpha})$, or equivalently $\left[\frac{\alpha/\delta}{(1+i)}\right] = 1$.

    Meanwhile, the preimage of a squarefree $\alpha$ in the image of the map is the collection of homomorphisms $\pi$ for which the diagram
    \[
    \begin{tikzcd}
        G_{\Q(i,\sqrt{\alpha})} \rar[hook]\dar[two heads] & G_{\Q(i)} \rar[hook]\dar[two heads] & G_\Q\dar[two heads]{\pi}\\
        \langle\bar{b}\rangle \rar[hook] & \langle \bar{a}^2,\bar{b}\rangle \rar[hook] & D_4
    \end{tikzcd}
    \]
    commutes. Any $\pi$ that fits in this diagram has kernel $\ker\pi = G_{\Q(i,\sqrt{\alpha},\sqrt{\overline{\alpha}})}$, corresponding to the Galois closure of $\Q(i,\sqrt{\alpha})$. Thus, any other $\pi'$ that fits in the same diagram must be of the form $\gamma\pi$ for some $\gamma \in \Aut(D_4)$ for which the diagram 
    \[
    \begin{tikzcd}
        \langle\bar{b}\rangle \rar\dar& \langle \bar{a}^2,\bar{b}\rangle \rar\dar & D_4\dar{\gamma}\\
        \langle\bar{b}\rangle \rar[hook] & \langle \bar{a}^2,\bar{b}\rangle \rar[hook] & D_4
    \end{tikzcd}
    \]
    commutes. The only two such automorphisms are the identity (sending $\bar{a},\bar{b}\mapsto \bar{a},\bar{b}$) and the automorphism sending $\bar{a},\bar{b}\mapsto \bar{a}^3,\bar{b}$. This implies each $\alpha$ in the image of this map has two surjective $\pi$ in its preimage.

    This defines a ``$2$-to-$2$'' correspondence with $\pi,\gamma\pi$ corresponding to $\pm \alpha$. Note that both choices $\pi,\gamma\pi$ of homomorphisms in the preimage of a given $\alpha$ have $\pi_2^{-1}(\langle\bar{b}\rangle)=(\gamma\pi)_2^{-1}(\langle \bar{b}\rangle)$ since $\gamma(\bar{b})=\bar{b}$.  Thus, we can convert the sum over $\pi$ to a sum over $\alpha$ without needing to rescale.  
    This implies 
    \begin{align*}
         S_\delta(X) =\sum_{\substack{\alpha\in\Z[i]-(\Z\cup i\Z)\\\left[\frac{\alpha/\delta}{(1+i)}\right]=1}} \#\left\{\varphi : \substack{\displaystyle\text{solution to the embedding problem \eqref{eq:D8_embedding_problem}}\\\displaystyle\text{corresponding to }\alpha \text{ with }|\disc(\varphi)| \le X}\right\}.
    \end{align*}
   Combining this observation with the earlier discussion gives 
    \begin{align*}
        S_\delta(X)=\sum_{\substack{\alpha\in \Z[i] - (\Z \cup \Z i)\\\left[\frac{\alpha/\delta}{(1+i)}\right]=1}}\sum_{j\in\{1,-4,8,-8\}}\sum_{\substack{D_0\in \Z_{>0}\\2^{h(\delta,j)}D_0^4q^6 c_{\rm odd}^3\le X}}\mu(2D_0{\rm Nm}(\alpha))^2 2^{\omega({\rm Nm}(\alpha)) - \nu_{(1+i)}(\delta)}\mathbbold{1}(\delta,\alpha),
    \end{align*}
    where $\alpha = q(x+iy)$ with $q\in \Z_{>0}$, $x,y\in \Z$ with $x,y\ne 0$ pairwise coprime, and $\mathbbold{1}(\delta,\alpha)$ is the characteristic function for when the embedding problem \eqref{eq:D8_embedding_problem} has a solution corresponding to either homomorphism $\pi$ or $\gamma\pi$ in the preimage of $\alpha$ for which $\Q_2(i,\sqrt{\delta})$ is the fixed field of $\pi_2^{-1}(\langle\bar{b}\rangle)$.

    \Cref{prop:embedding-soluble-or-not} gives a precise description for $\mathbbold{1}(\delta,\alpha)$. Noting that $\mathbbold{1}(\delta,\alpha) = 0$ whenever $\left[\frac{\alpha/\delta}{(1+i)}\right]\ne 1$, we conclude that
    \begin{align*}
       S_\delta(X) =\sum_{j\in\{1,-4,8,-8\}}\sum_{\substack{2^{h(\delta,j)}D_0^4D_1^6D_2^6{\rm Nm}(\mathcal{D}_3)^3{\rm Nm}(\mathcal{D}_4)^3 \le X\\ \mathcal{D}_3\mathcal{D}_4\not\in \Z\cup \Z i}}f_\delta(D),
    \end{align*}
    where the sum is over $D=(D_0,D_1,D_2,\mathcal{D}_3,\mathcal{D}_4)\in \Z_{>0}^3\times \Z[i]^2$, reindexed by setting $q=D_1D_2$ and $(x+iy)(1+i)^{-\nu_{(1+i)}(\alpha)} = \mathcal{D}_3\mathcal{D}_4$. Finally, since $f_\delta(D)$ is supported on $D$ for which ${\rm Nm}(\mathcal{D}_3\mathcal{D}_4)$ is squarefree,  the condition that $\mathcal{D}_3\mathcal{D}_4\not\in \Z\cup \Z i$ implies that this sum is supported on tuples $D$ for which $\mathcal{D}_3\mathcal{D}_4 \not\in \{\pm 1, \pm i\}$, which gives the result.
    \end{proof}

\subsection{Symmetries of $f_\delta$}
The following symmetry is useful when applying Theorem~\ref{thm:counting_function}.
\begin{lemma}\label{lem:f_symmetry}
    For each $\delta\in \mathcal{S}_{(1+i)}^{D_8}$ and each $D_0,D_1,D_2\in \Z_{>0}$ and $\mathcal{D}_3,\mathcal{D}_4\in \Z[i]$,
    \[
        f_\delta(D_0,D_1,D_2,\mathcal{D}_3,\mathcal{D}_4) = \left[\frac{i^{{\rm Re}(\delta_{\rm odd})}(1+i)^{\nu_{(1+i)}(\delta)}}{\overline{\delta_{\rm odd}}}\right]f_{\delta}(D_0,D_2,D_1,\mathcal{D}_4,\mathcal{D}_3).
    \]
\end{lemma}

\begin{proof}
    We remark that $f_\delta$ is supported on $(D_0,D_1,D_2,\mathcal{D}_3,\mathcal{D}_4)$ with each entry coprime to $2$, so we restrict to these tuples.
    
    Since ${\rm Nm}(\mathcal{D}_3) \equiv {\rm Nm}(\mathcal{D}_4) \equiv 1\pmod 4$ quadratic reciprocity implies 
    \[
        \left(\frac{{\rm Nm}(\mathcal{D}_4)}{D_1}\right)\left(\frac{D_2}{{\rm Nm}(\mathcal{D}_3)}\right) = \left(\frac{{\rm Nm}(\mathcal{D}_3)}{D_2}\right)\left(\frac{D_1}{{\rm Nm}(\mathcal{D}_4)}\right).
    \]
    For any $\mathcal{D}\in \Z[i]$ that is not divisible by $1+i$, the associate $i^{{\rm Re}(\mathcal{D})+1}\mathcal{D}$ has odd real part.  Using this fact, together with \Cref{lem:Lemmermeyer_prop4.2} and \Cref{prop:Lemmermeyer_prop5.1}, we deduce that
       \begin{align*}
        \left[\frac{\mathcal{D}_4}{\overline{\mathcal{D}_3}}\right] &= \left[\frac{i^{{\rm Re}(\mathcal{D}_4)+1}}{\overline{\mathcal{D}_3}}\right]\left[\frac{i^{{\rm Re}(\mathcal{D}_4)+1}}{\overline{\mathcal{D}_3}}\right]\left[\frac{\mathcal{D}_4}{(\overline{i^{{\rm Re}(\mathcal{D}_3)+1}\mathcal{D}_3})}\right] 
        = 
\left[\frac{i^{{\rm Re}(\mathcal{D}_4)+1}}{\overline{\mathcal{D}_3}}\right]
        \left[\frac{i^{{\rm Re}(\mathcal{D}_4)+1}\mathcal{D}_4}{(\overline{i^{{\rm Re}(\mathcal{D}_3)+1}\mathcal{D}_3})}\right]\\
        &= \left[\frac{i^{{\rm Re}(\mathcal{D}_4)+1}}{\overline{\mathcal{D}_3}}\right]\left[\frac{\overline{i^{{\rm Re}(\mathcal{D}_3)+1}\mathcal{D}_3}}{(i^{{\rm Re}(\mathcal{D}_4)+1}\mathcal{D}_4)}\right]=
        \left[\frac{i^{{\rm Re}(\mathcal{D}_4)+1}}{\overline{\mathcal{D}_3}}\right]\left[\frac{\overline{i^{{\rm Re}(\mathcal{D}_3)+1}\mathcal{D}_3}}{\mathcal{D}_4}\right] =  \left[\frac{i^{{\rm Re}(\mathcal{D}_4)+1}}{\overline{\mathcal{D}_3}}\right]\left[\frac{i^{{\rm Re}(\mathcal{D}_3)+1}\mathcal{D}_3}{\overline{\mathcal{D}_4}}\right] 
        \\& = \left[\frac{i^{{\rm Re}(\mathcal{D}_4)+1}}{\overline{\mathcal{D}_3}}\right]\left[\frac{i^{{\rm Re}(\mathcal{D}_3)+1}}{\overline{\mathcal{D}_4}}\right]\left[\frac{\mathcal{D}_3}{\overline{\mathcal{D}_4}}\right].
    \end{align*}
    As $D_1,D_2$ are odd integers, we directly see that $[i/D_1]=[i/D_2]=1$, ${\rm Re}(D_1\mathcal{D}_3)\equiv {\rm Re}(\mathcal{D}_3)\pmod 2$, and ${\rm Re}(D_2\mathcal{D}_4)\equiv {\rm Re}(\mathcal{D}_4)\pmod 2$. Thus, we can write 
    \begin{align*}
        \left[\frac{\mathcal{D}_4}{\overline{\mathcal{D}_3}}\right] &= \left[\frac{i^{{\rm Re}(D_1\mathcal{D}_3)+1}}{\overline{D_2\mathcal{D}_4}}\right]\left[\frac{i^{{\rm Re}(D_2\mathcal{D}_4)+1}}{\overline{D_1\mathcal{D}_3}}\right]\left[\frac{\mathcal{D}_3}{\overline{\mathcal{D}_4}}\right].
    \end{align*}
    It is clear from the definition of $\kappa_\delta$ that
    \[
        \kappa_\delta(D_0,D_1,D_2,\mathcal{D}_3,\mathcal{D}_4) = \left[\frac{i^{{\rm Re}(D_2\mathcal{D}_4)}}{\overline{D_2\mathcal{D}_4}}\right]\left[\frac{i^{{\rm Re}(D_1\mathcal{D}_3)}}{\overline{D_1\mathcal{D}_3}}\right]
        \left[\frac{(1+i)^{\nu_{(1+i)}(\delta)}}{\overline{D_1D_2\mathcal{D}_3\mathcal{D}_4}} \right]
        \kappa_{\delta}(D_0,D_2,D_1,\mathcal{D}_4,\mathcal{D}_3).
    \]
    Multiplying everything together yields
    \begin{align*}
        f_\delta(D_0,D_1,D_2,\mathcal{D}_3,\mathcal{D}_4) = \left[\frac{i^{{\rm Re}(D_1\mathcal{D}_3) + {\rm Re}(D_2\mathcal{D}_4)+1}}{\overline{D_1D_2\mathcal{D}_3\mathcal{D}_4}}\right]
        \left[\frac{(1+i)^{\nu_{(1+i)}(\delta)}}{\overline{D_1D_2\mathcal{D}_3\mathcal{D}_4}} \right]
        f_{\delta}(D_0,D_2,D_1,\mathcal{D}_4,\mathcal{D}_3)
    \end{align*}
    Following \Cref{lem:quad_sym_at(1+i)}, the second factor of $\kappa_\delta$ is supported on tuples that satisfy
    \[
        D_1D_2\mathcal{D}_3\mathcal{D}_4\equiv \pm \delta_{\text{odd}} \pmod{4+4i},
    \]
    so it suffices to restrict to such tuples.  Meanwhile, \Cref{lem:quad_sym_at(1+i)} and the supplementary law for $[i/-]$ in \Cref{prop:Lemmermeyer_prop5.1} imply that the character $[i^n(1+i)^m/-]$ factors through $(\Z_2[i]/(4+4i))^{\times}$ as well. Thus,
   \begin{align*}
        f_\delta(D_0,D_1,D_2,\mathcal{D}_3,\mathcal{D}_4) = \left[\frac{i^{{\rm Re}(D_1\mathcal{D}_3) + {\rm Re}(D_2\mathcal{D}_4)+1}}{\pm\overline{\delta_{\text{odd}}}}\right]
        \left[\frac{(1+i)^{\nu_{(1+i)}(\delta)}}{\pm\overline{\delta_{\text{odd}}}} \right]
        f_{\delta}(D_0,D_2,D_1,\mathcal{D}_4,\mathcal{D}_3).
    \end{align*}
    The $\pm$ does not change the value of the quadratic symbol. 

    Lastly, we consider that if $(1+i)\nmid \mathcal{D}$, then ${\rm Im}(\mathcal{D}) \equiv {\rm Re}(\mathcal{D})+1\pmod 2$. Thus,
    \begin{align*}
        {\rm Re}(\delta_{\rm odd}) & \equiv
{\rm Re}(D_1\mathcal{D}_3){\rm Re}(D_2\mathcal{D}_4) - {\rm Im}(D_1\mathcal{D}_3){\rm Im}(D_2\mathcal{D}_4) \pmod 2\\
        &\equiv {\rm Re}(D_1\mathcal{D}_3){\rm Re}(D_2\mathcal{D}_4) + ({\rm Re}(D_1\mathcal{D}_3)+1)({\rm Re}(D_2\mathcal{D}_4)+1) \pmod 2\\
        &\equiv {\rm Re}(D_1\mathcal{D}_3)+{\rm Re}(D_2\mathcal{D}_4)+1 \pmod 2.
    \end{align*}
    Making this substitution, we find that
    \begin{align*}
        \left[\frac{i^{{\rm Re}(D_1\mathcal{D}_3) + {\rm Re}(D_2\mathcal{D}_4)+1}}{\overline{\delta_{\text{odd}}}}\right] &= \left[\frac{i^{{\rm Re}(\delta_{\text{odd}})}}{\overline{\delta_{\text{odd}}}}\right].
        \qedhere
    \end{align*}
\end{proof}

By combining this symmetry with \Cref{thm:counting_function}, we can already observe an interesting property for those $\delta$ such that $\Q_2(i,\sqrt{\delta})$ is contained in a $D_8$-\'etale algebra.  

\begin{corollary}\label{cor:non_vanishing_in_SD8}
    For each $\delta\in \mathcal{S}_{(1+i)}^{D_8}$ and each $D_0,D_1,D_2\in \Z_{>0}$ and $\mathcal{D}_3,\mathcal{D}_4\in \Z[i]$,
    \[
        f_\delta(D_0,D_1,D_2,\mathcal{D}_3,\mathcal{D}_4) = f_{\delta}(D_0,D_2,D_1,\mathcal{D}_4,\mathcal{D}_3).
    \]
\end{corollary}

\begin{proof}
    Fix $\delta\in \mathcal{S}_{(1+i)}^{D_8}$. By \Cref{lem:f_symmetry} it suffices to show that
    \[
        \left[\frac{i^{{\rm Re}(\delta_{\text{odd}})}(1+i)^{\nu_{(1+i)}(\delta)}}{\overline{\delta_{\text{odd}}}}\right] = 1.
    \]
    Taking \Cref{thm:counting_function} and expressing it in two ways via \Cref{lem:f_symmetry} we find that
    \begin{align*}
        S_\delta(X)
        =  
        \frac{1}{2}\left(1 + \left[\frac{i^{{\rm Re}(\delta_{\text{odd}})}(1+i)^{\nu_{(1+i)}(\delta)}}{\overline{\delta_{\text{odd}}}}\right]\right)\sum_{j\in \{1,-4,8,-8\}}\left(\sum_{\substack{2^{h(\delta, j)}D_0^4D_1^6D_2^6{\rm Nm}(\mathcal{D}_3)^3{\rm Nm}(\mathcal{D}_4)^3\le X\\\mathcal{D}_3\mathcal{D}_4\not\in\{\pm 1,\pm i\}}} f_{\delta}(D)\right).
    \end{align*}
    As this quadratic symbol can only be $\pm 1$, it suffices to show that the above quantity does not vanish. By the Galois correspondence, this set is nonempty if and only if there exists an octic $D_8$-field $K/\Q$ such that $\Q(i)\subseteq K$ and the local \'etale algebra $K\otimes \Q_2$ contains $\Q_2(i,\sqrt{\delta})$. By definition, $\delta\in \mathcal{S}_{(1+i)}^{D_8}$ implies that $\Q_2(i,\sqrt{\delta})$ is contained in a $D_8$-\'etale algebra containing $\Q_2(i)$, say $K_2/\Q_2$.
    
    Thus, it suffices to show there exists an octic $D_8$-field $K/\Q$ containing $\Q(i)$ whose localization at $2$ is given by $K_2/\Q_2$. This is a version of the Grunwald problem for a group scheme with underlying group $D_4$, for which the only obstruction is the Brauer--Manin obstruction by work of Demeio \cite{demeio2026solvable}. We study the relevant Brauer group in Section \ref{sec:loughran-santens}, and prove that such a $D_8$-field always exists in \Cref{cor:Grunwald}.
\end{proof}

\section{Fouvry--Kl\"uners Sieve}\label{sec:FK-sieve}
In order to determine the asymptotic growth rate of the sum $S(X)$ defined  in~\Cref{sec:counting-function}, we follow the argument of Fouvry and Kl\"uners \cite{FK} to sieve out those terms for which $f_{\delta}(D)$ contains nontrivial quadratic symbols. Namely, we prove the following result:
\begin{theorem}\label{thm:final_max_unlinked_expression}
    With the notation as in \Cref{thm:counting_function}, we have 
    \begin{align*}
        S(X) = 
        \sum_{j\in\{1,-4,8,-8\}}\sum_{\delta \in \mathcal{S}_{(1+i)}^{D_8} } \sum_{\mathcal{U}}\sum_{\substack{D = (D_0,D_1,D_2,\mathcal{D}_3,\mathcal{D}_4)\\2^{h(\delta, j)}D_0^4D_1^6D_2^6{\rm Nm}(\mathcal{D}_3)^3{\rm Nm}(\mathcal{D}_4)^3\le X\\D\text{ admissible for }\mathcal{U}}} f_{\delta}(D) + O(X^{1/3}(\log X)^{-1}),
    \end{align*}
    where $\mathcal{U}$ is one of $\{0,1,3\}$ or $\{0,2,4\}$, $h(x,y)$ is the function appearing in Proposition~\ref{prop:2part}, and we say $D$ is admissible for $\mathcal{U}$ if whenever $u\not\in \mathcal{U}$, we have $D_u=1$ if $u \in \{1, 2 \}$ and ${\rm Nm}(\mathcal{D}_u) = 1$ if $u\in\{3,4\}$.
\end{theorem}

Fouvry--Kl\"uners use the notion of ``linked" and ``unlinked" variables to capture where cancellation is expected to occur in the sum, and the sieve is organized around this terminology. For our situation, among $\{0,1,2,3,4\}$ we define $\{1,4\}$, $\{2,3\}$, and $\{3,4\}$ to be linked indices and all other pairs to be unlinked. Each pair of linked variables corresponds to one of the quadratic symbols appearing in \eqref{eq:quadratic_symbol_summand}, as we expect the double sum of $\left(\frac{a}{b}\right)$ or $\left[\frac{a}{b}\right]$ to have cancellation.

A \emph{maximally unlinked set} is a maximal set of indices which are pairwise unlinked.   In this setting, the maximally unlinked sets are $\{0,1,2\}$, $\{0,1,3\}$, and $\{0,2,4\}$. We note that $\{0,1,3\}$ and $\{0,2,4\}$ are exactly the sets occurring as $\mathcal{U}$ in \Cref{thm:final_max_unlinked_expression} contributing the main terms.  (The maximally unlinked set $\{0,1,2\}$ does not cancel out, but its contribution turns out to be negligible because the exponents of $D_0,D_1,D_2$ in the sum are all strictly larger than $3$.)

Following~\Cref{thm:counting_function} and~\Cref{lem:missing-terms-bound}, the number of $\varphi\in \Sur(G_\Q,D_8)$ with $\varphi^{-1}(\langle a^2,b\rangle)$ fixing $\Q(i)$ is given by the sum
\[
\sum_{\delta \in \mathcal{S}_{(1+i)}^{D_8}}\sum_{j\in\{1,-4,8,-8\}} \left (\sum_{2^{h(\delta,j)}D_0^4D_1^6D_2^6{\rm Nm}(\mathcal{D}_3)^3{\rm Nm}(\mathcal{D}_4)^3 \le X}f_\delta(D)\right) + O(X^{1/4}).
\]

The two outermost sums are finite, and the error from the innermost sum is larger  than $X^{1/4}$ so we focus on the innermost sum moving forward. We consider fixed $\delta$ and $j$. We also temporarily change variables to ignore the power of $2$ in the discriminant, which we re-include at the end of the argument. That is, we  work with the following sum
\[
    \sum_{D_0^4D_1^6D_2^6{\rm Nm}(\mathcal{D}_3)^3{\rm Nm}(\mathcal{D}_4)^3\le X} 8f_{\delta}(D),
\]
which we recall is given by the following character sum
\begin{align}\label{eq:character_sum_to_sieve}
    \sum_{D_0^4D_1^6D_2^6{\rm Nm}(\mathcal{D}_3)^3{\rm Nm}(\mathcal{D}_4)^3\le X}\kappa_\delta(D)
    \mu(2D)^2\left(\frac{{\rm Nm}(\mathcal{D}_4)}{D_1}\right)\left(\frac{D_2}{{\rm Nm}(\mathcal{D}_3)}\right)\left[\frac{\mathcal{D}_4}{\overline{\mathcal{D}_3}}\right],
\end{align}
with $\mu(2D) = \mu(2D_0D_1D_2{\rm Nm}(\mathcal{D}_3){\rm Nm}(\mathcal{D}_4))$ where $D=(D_0,D_1,D_2,\mathcal{D}_3,\mathcal{D}_4)\in \Z_{>0}^3\times \Z[i]^2$.

In the following subsections, we first establish that discriminants where the divisors have too many prime factors contribute only to the error term. Then we stratify the sum into dyadic intervals, and sieve out four families of summands by leveraging cancellation in character sums. The end result is that the main term comes from the summands that have each of the quadratic symbols in $f_\delta(D)$ equal to $1$, as described in Theorem \ref{thm:final_max_unlinked_expression}.

\begin{remark}
    Appealing to the quasi-Riemann hypothesis (QRH) would greatly shorten the following argument, essentially replacing the application of the large sieve and Siegel--Walfisz in the third and fourth families below. (See \cite[Section 7E]{klys2020distribution} for one such example of how to adjust the argument.) A proof of QRH for the $L$-functions of primitive Hecke characters of finite order has recently appeared in a preprint by Cureton--Thorner \cite{cureton2026quasi}, following work of OpenAI's internal models \cite{openAI2026quasi11/12,openAI2026quasi7/8}. We have opted to keep the argument in this paper independent of QRH.
\end{remark}

Define $N_u$ to be $D_u$ if $u=0,1,2$ and ${\rm Nm}(\mathcal{D}_u)$ if $u=3,4$, and note that $N_u$ is always positive. 
We will repeatedly bound sums over $\mathcal{D}_u$ by sums over $N_u$, using~\Cref{{lem:norms}}.

\subsection{Number of Prime Factors}
In this subsection, we sieve out discriminants with many prime factors. Let $\Omega = 20e(\log \log(X^{1/3}) + B_0)$ with $B_0$ as in~\Cref{FK11}. We consider the terms
\begin{align*}
    \Sigma_0 &= \sum_{\substack{D_0^4 D_1^6 D_2^6 {\rm Nm}(\mathcal{D}_3)^3{\rm Nm}(\mathcal{D}_4)^3 \le X\\\omega(N_u) > \Omega \text{ for at least one }u}} \kappa_\delta(D) \mu(2D)^2\left(\frac{{\rm Nm}(\mathcal{D}_4)}{D_1}\right)\left(\frac{D_2}{{\rm Nm}(\mathcal{D}_3)}\right)\left[\frac{\mathcal{D}_4}{\overline{\mathcal{D}_3}}\right].
\end{align*}
Each factor in the summand is uniformly bounded, so it suffices to consider the upper bound
\begin{align*}
    \Sigma_0 &\ll \sum_{\substack{D_0^4 D_1^6 D_2^6 {\rm Nm}(\mathcal{D}_3)^3{\rm Nm}(\mathcal{D}_4)^3 \le X\\\omega(N_u) > \Omega \text{ for at least one }u}} \mu(D_0D_1D_2{\rm Nm}(\mathcal{D}_3){\rm Nm}(\mathcal{D}_4))^2.
\end{align*}
Using~\Cref{lem:norms}, we can bound the sum above by
\begin{align*}
    \Sigma_0 &\ll \sum_{\substack{N_0^4 N_1^6 N_2^6 N_3^3 N_4^3 \le X\\\omega(N_u) > \Omega \text{ for at least one }u}} \mu(N_0N_1N_2N_3N_4)^22^{\omega(N_3 N_4)}.
\end{align*}
We now take $n = N_0N_1N_2N_3N_4$ squarefree. There are $\tau_5(n) = 5^{\omega(n)}$ many choices for $N_u$ that give this integer. Thus,
\begin{align*}
    \Sigma_0 &\ll\sum_{\substack{ n^3 \le X\\\omega(n) > \Omega }} \mu^2(n)\tau_5(n) 2^{\omega(N_3 N_4)} 
    \ll \sum_{\ell > \Omega} 10^\ell \cdot \# \{n \leq X^{1/3} \mid \mu^2(n) = 1, \ \omega(n) = \ell\}
\end{align*}
We can use~\Cref{FK11} and then Stirling's Formula to bound this sum
\begin{align*}
    \Sigma_0 
    &\ll \frac{X^{1/3}}{\log X} \sum_{\ell > \Omega} (10e)^\ell \left(\frac{\log\log X^{1/3} + B_0}{\Omega}\right)^\ell 
    \ll \frac{X^{1/3}}{\log X},
\end{align*}
which lands in the error.

\subsection{Stratifying the Series into Dyadic Ranges}
Following Fouvry--Kl\"{u}ners, we will now look to stratify the sum
\begin{equation*}
    \sum_{\substack{D_0^4 D_1^6 D_2^6 {\rm Nm}(\mathcal{D}_3)^3{\rm Nm}(\mathcal{D}_4)^3 \le X\\\omega(N_u) \leq \Omega \text{ for all }u}}\kappa_\delta(D) \mu(2D)^2 \left(\frac{{\rm Nm}(\mathcal{D}_4)}{D_1}\right)\left(\frac{D_2}{{\rm Nm}(\mathcal{D}_3)}\right)\left[\frac{\mathcal{D}_4}{\overline{\mathcal{D}_3}}\right]
\end{equation*}
based on the sizes of the $N_u$. We consider a parameter $\Delta = 1 + (\log X)^{-4}$ and variables $A_0, A_1, A_2, A_3, A_4$ which take on values in $1, \Delta, \Delta^2, \dots$. Our sums will be split into subseries $A_u \leq N_u < \Delta A_u$ for each tuple $(A_u)$.

For each tuple $\mathbf{A} = (A_u)$, define
\[
    S(\mathbf{A};X) = \sum_{\substack{D_0^4 D_1^6 D_2^6 {\rm Nm}(\mathcal{D}_3)^3{\rm Nm}(\mathcal{D}_4)^3 \le X\\\omega(N_u) \leq \Omega \text{ for all }u\\A_u\le N_u < \Delta A_u}}\kappa_\delta(D) \mu(2D)^2 \left(\frac{{\rm Nm}(\mathcal{D}_4)}{D_1}\right)\left(\frac{D_2}{{\rm Nm}(\mathcal{D}_3)}\right)\left[\frac{\mathcal{D}_4}{\overline{\mathcal{D}_3}}\right].
\]
The previous subsection implies that the character sum \eqref{eq:character_sum_to_sieve} equals
\[
\sum_{\mathbf{A}} S(\mathbf{A};X) + O(X^{1/3}(\log X)^{-1}).
\]
Below, we define four families of tuples $\mathbf{A}$ to sieve out.

\subsection{First Family}
In the spirit of Fouvry--Kl\"{u}ners, we define the first family to be the set of all tuples $\mathbf{A}$ satisfying
\begin{align}\label{eq:firstfamily}
    A_0^4A_1^6A_2^6A_3^3A_4^3 \geq \Delta^{-22}X
\end{align}
and  $\Sigma_1 $ to be the sum of $S(\mathbf{A};X)$ over the $\mathbf{A}$ in the first family.

We can bound this sum by fairly lazy means. To start, notice that
\begin{equation*}
    X \geq N_0^4N_1^6N_2^6N_3^3N_4^3 \geq A_0^4A_1^6A_2^6A_3^3A_4^3 \geq \Delta^{-22}X.
\end{equation*}
Now, bounding the quadratic symbols and $\mu^2$ above in absolute value by $1$, changing variables to $a = N_0N_1N_2$ and $b = N_3N_4$ and accounting for multiplicities (including \Cref{lem:norms}), applying~\Cref{lem:FK12replacement}, and then using a Taylor expansion to show $1-\Delta^{-22/3} \ll (\log X)^{-4}$, we see 
\begin{align*}
    \Sigma_1 &\ll \sum_{\Delta^{-22}X \leq a^4b^3 \leq X} 3^{\omega(a)}4^{\omega(b)}
    \ll \sum_{a^4 \leq X} 3^{\omega(a)}a^{-4/3} X^{1/3}(1 - \Delta^{-22/3})\log(X^{1/3})^3
    \ll X^{1/3}(\log X)^{-1},
\end{align*}
which lands in the error.

Since this family contributes only to the error, we can focus on families with $A_0^4A_1^6A_2^6A_3^3A_4^3 < \Delta^{-22}X$, so if we know $A_u \leq N_u < \Delta A_u$ for all $u$ then
\begin{equation*}
    N_0^4N_1^6N_2^6N_3^3N_4^3 \leq \Delta^{22} A_0^4A_1^6A_2^6A_3^3A_4^3 \leq X.
\end{equation*}
This means that the $N_u$ can vary independently within the intervals $A_u \leq N_u < \Delta A_u$; the inequality $N_0^4N_1^6N_2^6N_3^3N_4^3 \leq X$ will not impose any additional conditions on them. This will be important for the third and fourth families, where we need to sum over contiguous intervals to guarantee character cancellation.

\subsection{Second Family}

For this family, we need to define the quantity
\begin{equation*}
    X^{\ddagger} = \text{ the least } \Delta^\ell \geq \exp(\sqrt{\log X})
\end{equation*}
where $\ell \in \Z_{\geq 0}$.
The second family consists of those $\mathbf{A}$ for which 
\begin{align}\label{eq:secondfamily}
    \begin{cases}
        \mathbf{A}\text{ does not satisfy }\eqref{eq:firstfamily}\\
        A_3,A_4 < X^{\ddagger}
    \end{cases}
\end{align}
Let $\Sigma_2$ be the sum of $S(\mathbf{A};X)$ over the  $\mathbf{A}$ in the second family.  Then
\begin{align*}
    \Sigma_2 &\ll \sum_{\mathbf{A}} \sum_{\substack{N_0^4N_1^6N_2^6N_3^3N_4^3 \le X\\p\mid N_3\Rightarrow p \equiv 1 \pmod 4\\p\mid N_4\Rightarrow p\equiv 1 \pmod 4\\\omega(N_u) \leq \Omega \text{ for all }u \\ A_u \leq N_u < \Delta A_u \text{ for all }u}} \mu(N_0N_1N_2N_3N_4)^2 2^{\omega(N_3 N_4)}
\end{align*}

For $u=3, 4$, we show $N_u \leq X^\ddag$ as follows:  since we have $A_u = \Delta^t$ for some $t \in \Z_{\geq 0}$, and we have $A_u < X^\ddag = \Delta^\ell$, we must have $t < \ell$. Then $N_u < \Delta A_u$ implies $N_u < \Delta^{t+1} \leq \Delta^\ell = X^\ddag$. Therefore, through similar arguments as in the first family, we see
\begin{align*}
  \Sigma_2  &\ll \sum_{N_3^3N_4^3 \leq (X^{\ddagger})^{6}} \left(\sum_{N_0^4N_1^6N_2^6\le X/N_3^3N_4^3}\mu(N_0N_1N_2N_3N_4)^2 2^{\omega(N_3 N_4)}\right)\\
    &\ll \sum_{N_3^3N_4^3 \leq (X^{\ddagger})^{6}} \mu(N_3N_4)^2 2^{\omega(N_3 N_4)} \sum_{n^4\le X/N_3^3N_4^3} 3^{\omega(n)}\\
    &\ll X^{1/4}(\log X)^2 \sum_{m^3 \leq (X^{\ddagger})^{6}} 4^{\omega(m)}\\
    &\ll X^{1/4}(\log X)^2 (X^{\ddagger})^{2}\log(X^{\ddagger})^3
    \end{align*}
    Note that $X^\ddag \leq \Delta^{\ell+1} \leq \Delta\exp(\sqrt{\log X)}$ by minimality of $\ell$, so $ X^\ddag \leq (1+ (\log X)^{-4})\exp(\sqrt{\log X}) \ll_\epsilon X^\epsilon$ for every $\epsilon>0$. Thus, we have shown that
    \[
        \Sigma_2 \ll_\epsilon X^{1/4+\epsilon} \ll X^{1/3}(\log X)^{-1},
    \]
    so the second family is in the error as well.

\subsection{Third Family}
For this family, we need to define the quantity
\begin{equation*}
    X^{\dagger} = (\log X)^{83}.
\end{equation*}
The third family consists of those $\mathbf{A}$ for which
\begin{align}\label{eq:thirdfamily}
    \begin{cases}
        \mathbf{A}\text{ does not satisfy }\eqref{eq:firstfamily}\\
        \text{there exists a linked pair }(u,v)\text{ for which }A_u,A_v \geq X^{\dagger}.
    \end{cases}
\end{align}
Let $\Sigma_3$ be the sum of $S(\mathbf{A};X)$ over the  $\mathbf{A}$ in the third family.

The linked pairs are precisely $(1,4)$, $(2,3)$ and $(3,4)$. Suppose $\mathbf{A}$ belongs to this family with $A_2,A_3\ge X^{\dagger}$. Then the corresponding summand is bounded by 
\begin{align*}
    S(\mathbf{A};X) &\ll \sum_{\substack{D_0,D_1,\mathcal{D}_4\\A_u \le N_u< \Delta A_u\text{ for }u\ne 2,3}} \left\lvert\sum_{\substack{D_2,\mathcal{D}_3\\(N_2N_3,2)=1\\ A_2 \le N_2 < \Delta A_2\\A_3 \le N_3 < \Delta A_3}} \left[\frac{i^{{\rm Re}(\mathcal{D}_3)}(1+i)^{\nu_{(1+i)}(\delta)}}{\overline{D_1\mathcal{D}_3}}\right]\left[\frac{\mathcal{D}_4}{\overline{\mathcal{D}_3}} \right]\left(1 + \left[\frac{\alpha/\delta}{(1+i)}\right]\right)\left(\frac{D_2}{{\rm Nm}(\mathcal{D}_3)}\right)\right\rvert,
\end{align*}
where $\alpha\coloneqq(1+i)^{\nu_{(1+i)}(\delta)}D_1D_2\mathcal{D}_3\mathcal{D}_4$. 

At this point, we want to use the large sieve \Cref{lem:largesieveZ}, however, the quadratic symbol $[-/(1+i)]$ is not multiplicative and so cannot directly be separated into $s_{D_2}$ and $t_{\mathcal{D}_3}$ sequences. Instead, we partition the sum into congruence classes modulo $4+4i$. For each $h_1,h_2,h_3,h_4\in (\Z[i]/(4+4i))^{\times}$, we restrict to $D_u\equiv h_u\pmod{4+4i}$ and $\mathcal{D}_u \equiv h_u\pmod {4+4i}$. With these restrictions, \Cref{lem:quad_sym_at(1+i)} implies
\[
    \left[\frac{i^{{\rm Re}(\mathcal{D}_3)}(1+i)^{\nu_{(1+i)}(\delta)}}{\overline{D_1\mathcal{D}_3}}\right]\left(1+\left[\frac{\alpha/\delta}{(1+i)}\right]\right) = \left[\frac{i^{{\rm Re}(h_3)}(1+i)^{\nu_{(1+i)}(\delta)}}{\overline{h_1h_3}}\right]\left(1 + \left[\frac{(1+i)^{\nu_{1+i}(\delta)}h_1h_2h_3h_4/\delta}{(1+i)}\right]\right)
\]
is a constant depending only on $\delta,h_1,h_2,h_3,h_4$. Thus, the part of the sum corresponding to a fixed choice of $h_1,h_2,h_3,h_4$ is bounded above by
\begin{align*}
    &\ll \sum_{\substack{D_0,D_1,\mathcal{D}_4\\D_1\equiv h_1\pmod{4+4i}\\ \mathcal{D}_4\equiv h_4\pmod{4+4i}\\ A_u \le N_u< \Delta A_u\text{ for }u\ne 2,3}} \left\lvert\sum_{\substack{D_2,N_3\\ A_2 \le N_2 < \Delta A_2\\A_3 \le N_3 < \Delta A_3}} s_{D_2}t_{N_3}\left(\frac{D_2}{N_3}\right)\right\rvert,
\end{align*}
where
\begin{align*}
    s_{D_2} &= \begin{cases}
        1 & D_2\equiv h_2\pmod{4+4i}\\
        0 & \text{else}
    \end{cases}, & 
    t_{N_3} &= \sum_{\substack{\mathcal{D}_3\\{\rm Nm}(\mathcal{D}_3)=N_3\\\mathcal{D}_3\equiv h_3\pmod{4+4i}}} \left[\frac{\mathcal{D}_4}{\overline{\mathcal{D}_3}}\right].
\end{align*}
Now we can apply \Cref{lem:largesieveZ} and \Cref{lem:norms} to bound this above by
\begin{align*}
    &\ll \sum_{\substack{D_0,D_1,\mathcal{D}_4\\D_1\equiv h_1\pmod{4+4i}\\ \mathcal{D}_4\equiv h_4\pmod{4+4i}\\ A_u \le N_u< \Delta A_u\text{ for }u\ne 2,3}} \left((\Delta A_2)^{\epsilon}(\Delta A_3)^{1/2} + (\Delta A_2)^{1/2}(\Delta A_3)^{\epsilon}\right) \left(\sum_{D_2\le \Delta A_2} |s_{D_2}|^2\right)^{1/2}\left(\sum_{N_3\le \Delta A_3} |t_{N_3}|^2\right)^{1/2}\\
    &\le \sum_{\substack{D_0,D_1,\mathcal{D}_4\\ N_u< \Delta A_u\text{ for }u\ne 2,3}} \left((\Delta A_2)^{\epsilon}(\Delta A_3)^{1/2} + (\Delta A_2)^{1/2}(\Delta A_3)^{\epsilon}\right) \left(\sum_{n\le \Delta A_2} 1\right)^{1/2}\left(\sum_{n\le \Delta A_3} 2^{2\omega(n)}\right)^{1/2}.
\end{align*}
Applying \Cref{lem:FK12replacement}, the bound $\Delta \ll 1$, and setting $\epsilon = 1/6$ we can simplify this bound to
\begin{align*}
    &\ll \sum_{\substack{D_0,D_1,\mathcal{D}_4\\A_u \le N_u< \Delta A_u\text{ for }u\ne 2,3}} A_2A_3(\log A_3)^{3/2}( A_2^{-1/3} + A_3^{-1/3})\\
    &\ll A_0A_1A_2A_3A_4(\log A_3)^{3/2}(A_2^{-1/3} + A_3^{-1/3}).
\end{align*}

We assumed that $A_2,A_3\ge X^{\dagger}$. Meanwhile, we also assumed that $\mathbf{A}$ does not belong to the first family, which means that $A_0^4A_1^6A_2^6A_3^3A_4^3 \le \Delta^{-22}X$. Thus, we can bound
\begin{align*}
    A_0A_1A_2A_3A_4(\log A_3)^{3/2}(A_2^{-1/3} + A_3^{-1/3}) & \ll (A_0^4A_1^6A_2^6A_3^3A_4^3)^{1/3}(\log X)^{3/2}(X^{\dagger})^{-1/3}\\
    &\ll X^{1/3}(\log X)^{3/2}(X^{\dagger})^{-1/3}.
\end{align*}
Taking a sum over the finitely many choices for $h_1,h_2,h_3,h_4$ give this bound for the case that $A_2,A_3\ge X^{\dagger}$.

The case that $\mathbf{A}$ satisfies $A_1,A_4\ge X^{\dagger}$ proceeds similarly. Meanwhile, the case that $\mathbf{A}$ satisfies $A_3,A_4\ge X^{\dagger}$ uses \Cref{lem:largesieveZ[i]} instead of \Cref{lem:largesieveZ}. In this case, the sequences $s_{\mathcal{D}_3}$ and $t_{\mathcal{D}_4}$ are all bounded above in absolute value by $1$, and following the same manipulations as above we produce a sharper bound of $X^{1/3}(X^{\dagger})^{-1/3}$.

Consider that $\log \Delta = (\log X)^{-4} + O((\log X)^{-8})$, so that $\#\{\ell \ge 1 : \Delta^{\ell} \le X\}$ is no more than
\[
    \frac{\log X}{\log\Delta} =\frac{\log X}{(\log X)^{-4} + O((\log X)^{-8})}\ll (\log X)^{5}.
\]
Given that each $A_u$ is some power of $\Delta$, we determine that there are at most $O((\log X)^{25})$ many $\mathbf{A}$s. Thus, recalling that $\Sigma_3$ is the sum of $S(\mathbf{A};X)$ over the relevant $\mathbf{A}$ and that $X^\dagger = (\log X)^{83}$, we have
\[
    \Sigma_3 \ll X^{1/3}(\log X)^{53/2}(X^{\dagger})^{-1/3} \ll X^{1/3}(\log X)^{-1},
\]
which is once again in the error.

\subsection{Fourth Family}\label{subsec:fourth_fam}
Finally, we define the fourth family to be those $\mathbf{A}$ satisfying
\begin{align}\label{eq:fourthfamily}
    \begin{cases}
        \mathbf{A}\text{ does not satisfy }\eqref{eq:firstfamily}\\
        \mathbf{A}\text{ does not satisfy }\eqref{eq:thirdfamily}\\
        \text{there exists an index }u\text{ for which }A_u \geq X^{\ddagger}\text{ and }\\
        \hspace{1cm}\text{at least one index }v\text{ linked to }u\text{ with }\Delta \le A_v < X^{\dagger}.
    \end{cases}
\end{align}
Let $\Sigma_4$ be the sum of $S(\mathbf{A};X)$ over the relevant $\mathbf{A}$.

By excluding the third family \eqref{eq:thirdfamily}, we already know that if $A_u\ge X^{\ddagger} > X^{\dagger}$ and $u$ is linked to $v$, then $A_v < X^{\dagger}$. By removing this fourth family, we exclude the possibility that any $v$ linked to $u$ could have $A_v$ be anything other than $1$.

The only linked pairs are $(1,4)$, $(2,3)$, and $(3,4)$. Suppose $\mathbf{A}$ belongs to this family with $\Delta\leq A_2 <X^{\dagger}$ and $A_3 \geq X^\ddagger$. We bound
\begin{align*}
    S(\mathbf{A};X) &\ll \sum_{\substack{D_0,D_1,D_2,\mathcal{D}_4\\A_u \le N_u< \Delta A_u\text{ for }u\ne 3}} \left\lvert\sum_{\substack{\mathcal{D}_3\\A_3 \le N_3 < \Delta A_3}} \mu(2D)^2\left[\frac{i^{{\rm Re}(\mathcal{D}_3)}(1+i)^{\nu_{(1+i)}(\delta)}}{\overline{\mathcal{D}_3}}\right]\left(1 + \left[\frac{\alpha/\delta}{(1+i)}\right]\right)\left(\frac{D_2}{N_3}\right)\right\rvert,
\end{align*}
where $\alpha \coloneqq (1+i)^{\nu_{(1+i)}(\delta)}D_1D_2\mathcal{D}_3\mathcal{D}_4$. We partition the sum by congruence classes mod $4+4i$, so that, proceeding as in the third family, it suffices to bound
\begin{align*}
    &\sum_{\substack{D_0,D_1,D_2,\mathcal{D}_4\\A_u \le N_u< \Delta A_u\text{ for }u\ne 3}} \left\lvert\sum_{\substack{\mathcal{D}_3\equiv h_3\pmod{4+4i}\\A_3 \le N_3 < \Delta A_3}} \mu(2D)^2\left(\frac{D_2}{N_3}\right)\right\rvert
\end{align*}
for each choice of $h_1,h_2,h_3,h_4\in (\Z[i]/(4+4i))^{\times}$.

Next, we factor $(\mathcal{D}_3)$ as a product of prime ideals. $\mathcal{D}_3$ has at most $\Omega$ prime factors, so we take a sum over $\ell\le \Omega$ and write $(\mathcal{D}_3) = \mathfrak{p}_1\mathfrak{p}_2\cdots\mathfrak{p}_{\ell}$ where the primes are ordered by increasing norm. These prime ideals determine $\mathcal{D}_3$ (up to $4$ associates). We take the absolute value of only the innermost sum over $\mathfrak{p}_\ell$ to bound the sum above by
\begin{align*}
    \ll \max_{\kappa\in (\Z[i]/(4+4i))^{\times}}&\sum_{\substack{D_0,D_1,D_2,\mathcal{D}_4\\A_u \le N_u< \Delta A_u\text{ for }u\ne 3}} \sum_{0< \ell\le \Omega}\sum_{\mathfrak{p}_1,\mathfrak{p}_2,\dots ,\mathfrak{p}_{\ell-1}}
    &\left\lvert\sum_{\substack{\mathfrak{p}_\ell\equiv \kappa \pmod{4+4i}\\A_3 \le {\rm Nm}(\mathfrak{p}_1\mathfrak{p}_2\cdots\mathfrak{p}_\ell) < \Delta A_3}} \mu(2D)^2\left(\frac{D_2}{{\rm Nm}(\mathfrak{p}_\ell)}\right)\right\rvert,
\end{align*}
where we now let $D = D_0D_1D_2{\rm Nm}(\mathfrak{p}_1)\cdots{\rm Nm}(\mathfrak{p}_{\ell}){\rm Nm}(\mathcal{D}_4)$. Note that we don't include $\ell = 0$ because ${\rm Nm}(\mathcal{D}_3) \ge A_3 > 1$, so that $\mathcal{D}_3$ has at least one prime factor.

We note that the terms with $\mu(2D)^2 = 0$ in the inner sum are precisely those with $\mathfrak{p}_\ell\in \{\mathfrak{p}_1,\dots,\mathfrak{p}_{\ell-1}\}\cup\{\mathfrak{p} \mid 2D_0D_1D_2\mathcal{D}_4\}$. There are at most $5\Omega\ll \log\log X$ many such primes. Including these primes in the innermost sum makes it a sum over primes satisfying a congruence condition of values of a nontrivial primitive character of conductor $\ll D_2$. Treating the restriction to $\mathfrak{p}_\ell \equiv \kappa$ via a linear combination of characters increases the conductors by at most $4+4i$.

We now have that \Cref{lem:goldstein_siegel_walfisz} bounds the innermost sum above by
\[
    \ll_{A,\epsilon} D_2^{\epsilon}\frac{\Delta A_3}{{\rm Nm}(\mathfrak{p}_1\cdots \mathfrak{p}_{\ell-1})}\left(\log \frac{\Delta A_3}{{\rm Nm}(\mathfrak{p}_1\cdots \mathfrak{p}_{\ell-1})}\right)^{-A} + \log\log X.
\]
As $\mathfrak{p}_\ell$ is the prime factor of largest norm, it must be that ${\rm Nm}(\mathfrak{p}_\ell) \ge A_3^{1/\ell} > (X^{\ddagger})^{1/\ell}$ and ${\rm Nm}(\mathfrak{p}_1\cdots\mathfrak{p}_{\ell-1}) < \Delta A_3^{1-1/\ell}$. Using this to bound the $\log$ factor in the inner sum we can bound the whole expression above by
\begin{align*}
    &\ll_{A,\epsilon} \sum_{\substack{D_0,D_1,D_2,\mathcal{D}_4\\A_u \le N_u< \Delta A_u\text{ for }u\ne 3}} \sum_{0< \ell\le \Omega}\sum_{\substack{\mathfrak{p}_1,\mathfrak{p}_2,\dots\mathfrak{p}_{\ell-1}\\ {\rm Nm}(\mathfrak{p}_1\cdots\mathfrak{p}_{\ell-1}) < \Delta A_3^{1-1/\ell}}}\left(D_2^{\epsilon}\frac{\Delta A_3}{{\rm Nm}(\mathfrak{p}_1\cdots \mathfrak{p}_{\ell-1})}\left(\log\left((X^{\ddagger})^{1/\ell}\right)\right)^{-A} + \log\log X\right)
\end{align*}
Consider that
\begin{align*}
    \log\left((X^{\ddagger})^{1/\ell}\right) \ge \frac{\sqrt{(\log X)}}{\Omega} \gg (\log X)^{1/4}.
\end{align*}
This lower bound, combined with bounds on the remaining sums and $\Delta \ll 1$, gives a total bound of the form
\begin{align*}
    S(\mathbf{A};X) &\ll_{A,\epsilon} A_0A_1A_2A_3^{1-1/\Omega}A_4(A_2^{\epsilon}(\log A_3)(\log X)^{-A/4} + \log\log X)\\
    &\le (A_0^4A_1^6A_2^6A_3^3A_4^3)^{1/3}\left((X^{\dagger})^{\epsilon}(\log X)(\log X)^{-A/4} + (X^{\ddagger})^{-1/\Omega}\log\log X\right)\\
    &\le X^{1/3}(\log X)^{1+83\epsilon-A/4}.
\end{align*}

Choosing $A$ sufficiently large in terms of $\epsilon$, we conclude that this contributes at most $X^{1/3}(\log X)^{-26}$. Taking a sum over the finitely many possible values of $h_1,h_2,h_3,h_4$ and the $O((\log X)^{25})$ many $\mathbf{A}$'s concludes this case. The other five cases, in which $(u,v)$ is one of the remaining ordered linked pairs with $A_u\ge X^{\ddagger}$ and $\Delta\le A_v<X^{\dagger}$,
proceed similarly.

\subsection{Maximally Unlinked Sets}
By removing all four families of $\mathbf{A}$, we conclude the following:

\begin{proposition}\label{prop:conclusion_from_all_families}
    The character sum in \eqref{eq:character_sum_to_sieve} is equal to
    \[
        \sum_{\mathbf{A}} S(\mathbf{A};X) + O(X^{1/3}(\log X)^{-1}),
    \]
    where $\mathbf{A}$ satisfies the following:
    \begin{align*}
        \begin{cases}
            A_0^4A_1^6A_2^6A_3^3A_4^3 < \Delta^{-22}X\\
            A_u\ge X^{\ddagger}\text{ for at least one }u\in \{3,4\}\\
            \text{if }u\text{ and }v\text{ are linked, then at least one of }A_u,A_v\text{ is }<X^{\dagger}\\
            \text{if }A_u\ge X^{\ddagger}\text{ and }v\text{ is linked to }u\text{ with }A_v < X^{\dagger}\text{, then }A_v = 1.
        \end{cases}
    \end{align*}
\end{proposition}

For $\mathbf{A}$ satisfying the conditions above, we see that $\{u : A_u\ge X^{\ddagger}\}$ is an unlinked set containing $3$ or $4$,
namely, subsets of either $\{0,1,3\}$ or $\{0,2,4\}$.

\begin{proposition}\label{prop:sieve_to_max_unlinked}
The character sum in \eqref{eq:character_sum_to_sieve} is equal to
\[
        \sum_{\mathcal{U}}\left(\sum_{\mathbf{A}\text{ admissible for }\mathcal{U}} S(\mathbf{A};X)\right) + O(X^{1/3}(\log X)^{-1}),
    \]
    where $\mathcal{U}$ varies over the maximally unlinked sets containing $3$ or $4$ (namely $\{0,1,3\}$ and $\{0,2,4\}$), and we say that $\mathbf{A}$ is admissible for $\mathcal{U}$ if it satisfies:
    \begin{align*}
        \begin{cases}
            A_0^4A_1^6A_2^6A_3^3A_4^3 < \Delta^{-22}X\\
            \text{if } 3 \in \mathcal{U}\text{ then } A_2=A_4 = 1\\
            \text{if } 4 \in \mathcal{U}\text{ then } A_1=A_3 = 1.
        \end{cases}
    \end{align*}
\end{proposition}

\begin{proof}
    Following \Cref{prop:conclusion_from_all_families}, the collection of $\mathbf{A}$ in the main term can be distilled to those for which
    \begin{align*}
        \begin{cases}
            A_0^4A_1^6A_2^6A_3^3A_4^3 < \Delta^{-22}X\\
            \text{exactly one of } A_3\text{ or }A_4\text{ is }\ge X^{\ddagger}\\
            \text{if } A_3\ge X^{\ddagger} \text{ then } A_2=A_4 = 1\\
            \text{if } A_4\ge X^{\ddagger} \text{ then } A_1=A_3 = 1.
        \end{cases}
    \end{align*}
    The collection of $\mathbf{A}$ in the statement of this proposition is precisely the collection above together with those $\mathbf{A}$ satisfying
    \begin{align*}
        \begin{cases}
            A_0^4A_1^6A_2^6A_3^3A_4^3 < \Delta^{-22}X\\
            A_3,A_4 < X^{\ddagger}\\
            A_2=A_4=1\text{ or }A_1=A_3=1.
        \end{cases}
    \end{align*}
    The sum of $S(\mathbf{A};X)$ over this latter family is $O(X^{1/3}(\log X)^{-1})$ by the count of the second family, so re-including these terms does not affect the main term.
\end{proof}

Applying \Cref{prop:sieve_to_max_unlinked} to the summands of \Cref{thm:counting_function} proves~\Cref{thm:final_max_unlinked_expression}.

\section{The Asymptotic}\label{sec:asymptotic}

The purpose of this section is to prove \Cref{thm:main} from \Cref{thm:final_max_unlinked_expression}. We give the proof subject to the following three lemmas, which are proven in the subsections below.

The first lemma states that, as a consequence of \Cref{thm:final_max_unlinked_expression}, the main term is determined by summands without quadratic symbols.
\begin{lemma}\label{lem:evaluate_fdelta}
    With notation as in \Cref{thm:final_max_unlinked_expression}, for each fixed $\delta\in \mathcal{S}_{(1+i)}^{D_8}$ and $j\in \{1,-4,8,-8\}$
    \[
        \sum_{\mathcal{U}}\sum_{\substack{D = (D_0,D_1,D_2,\mathcal{D}_3,\mathcal{D}_4)\\2^{h(\delta, j)}D_0^4D_1^6D_2^6{\rm Nm}(\mathcal{D}_3)^3{\rm Nm}(\mathcal{D}_4)^3\le X\\D\text{ admissible for }\mathcal{U}}} f_{\delta}(D) = \sum_{\substack{h_2\in (\Z/8\Z)^\times\\ h_4\in (\Z_2[i]/(4+4i))^\times\\ h_2h_4 = \pm \delta(1+i)^{-\nu_{(1+i)}(\delta)}}}\sum_{\substack{2^{h(\delta,j)} D_0^4D_2^6{\rm Nm}(\mathcal{D}_4)^3\le X\\D_2\equiv h_2\ (\textrm{mod } 8)\\\mathcal{D}_4\equiv h_4\ (\textrm{mod} (4+4i))}}2\mu(2D_0D_2{\rm Nm}(\mathcal{D}_4))^2.
    \]
\end{lemma}

The second lemma is an application of a Tauberian theorem to the inner sum above.

\begin{lemma}\label{lem:Tauberian_application}
    For each fixed $\delta\in \mathcal{S}_{(1+i)}^{D_8}$, $j\in \{1,-4,8,-8\}$, $h_2\in (\Z/8\Z)^{\times}$, and $h_4\in (\Z[i]/(4+4i))^{\times}$,
    \begin{align*}
        \sum_{\substack{2^{h(\delta,j)} D_0^4D_2^6{\rm Nm}(\mathcal{D}_4)^3\le X\\D_2\equiv h_2\ (\textrm{mod } 8)\\\mathcal{D}_4\equiv h_4\ (\textrm{mod } (4+4i))}}2\mu(2D_0D_2{\rm Nm}(\mathcal{D}_4))^2 =& \left(\sum_{\chi\ (\textrm{mod } 8)} \frac{\chi(h_2^{-1})}{2^{h(\delta,j)/3+4}}\prod_{p\ne 2} c_p(\chi)\right) X^{1/3} + O(X^{1/3}(\log X)^{-1}),
    \end{align*}
    where
    \[
        c_p(\chi) = \begin{cases}
            (1+p^{-4/3}+\chi(p)p^{-2})(1-p^{-1}) & p\equiv 3\pmod 4\\
            (1+2p^{-1}+p^{-4/3}+\chi(p)p^{-2})(1-p^{-1}) & p\equiv 1\pmod 4.
        \end{cases}
    \]
\end{lemma}

The third lemma is a computation for the Euler factor at $p=2$.

\begin{lemma}\label{lem:c2}
    \[
        \sum_{j\in\{1,-4,8,-8\}}\sum_{\delta \in \mathcal{S}_{(1+i)}^{D_8}}\frac{1}{2^{h(\delta,j)/3+1}} = 2^{-8/3} + 2^{-13/3} + 7\cdot 2^{-6}.
    \]
\end{lemma}

We now prove our main theorem.

\begin{proof}[Proof of \Cref{thm:main}]
By inserting \Cref{lem:evaluate_fdelta} and \Cref{lem:Tauberian_application} into \Cref{thm:final_max_unlinked_expression}, we conclude that
\begin{align*}
    S(X)  = \sum_{j\in\{1,-4,8,-8\}}\sum_{\delta \in \mathcal{S}_{(1+i)}^{D_8}}\sum_{\substack{h_2\in (\Z/8\Z)^\times\\ h_4\in (\Z_2[i]/(4+4i))^\times\\ h_2h_4 = \pm \delta(1+i)^{-\nu_{(1+i)}(\delta)}}}\left(\sum_{\chi\pmod 8} \frac{\chi(h_2^{-1})}{2^{h(\delta,j)/3+4}}\prod_{p\ne 2} c_p(\chi)\right) X^{1/3} + O\left(X^{1/3}(\log X)^{-1}\right).
\end{align*}
The summands no longer depend on $h_4$, so we can add together the two possibilities $h_4 = \pm \delta(1+i)^{-\nu_{(1+i)}(\delta)}h_2^{-1}$ to introduce an extra factor of $2$. The sum over $h_2$ vanishes unless $\chi=1$, in which case it introduces an extra factor of $4$. This simplifies to 
\begin{align*}
    S(X)
    =\left(\sum_{j\in\{1,-4,8,-8\}}\sum_{\delta \in \mathcal{S}_{(1+i)}^{D_8}}\frac{1}{2^{h(\delta,j)/3+1}}\right)\left(\prod_{p\ne 2} c_p(1)\right) X^{1/3} + O\left(X^{1/3}(\log X)^{-1}\right).
\end{align*}
Since $c_p(1) = c_p$ as described in \Cref{thm:main}, the theorem now follows from \Cref{lem:c2}.
\end{proof}

\subsection{The Summands From Maximally Unlinked Sets}

\begin{proof}[Proof of \Cref{lem:evaluate_fdelta}]
We note that when $D_1 = {\rm Nm}(\mathcal{D}_3) = 1$, we get 
\begin{align}
    f_\delta(D) = \frac{\mu(2D_0 D_2{\rm Nm}(\mathcal{D}_4))^2}{8}\kappa_\delta(D).
\end{align}
By evaluating $\kappa_{\delta}(D)$, we note that
\[
    f_{\delta}(D_0,1,D_2,i^k,\mathcal{D}_4) = f_{\delta}(D_0,1,D_2,1,i^k\mathcal{D}_4).
\]
By reindexing the sum on the left hand side the expression appearing in~\Cref{lem:evaluate_fdelta} over $\mathcal{D}_4$  by the unit $i^k$ we see that the contribution from $\mathcal{U} = \{0,2,4\}$ is
\[
    \sum_{k=0}^3 \sum_{2^{h(\delta,j)}D_0^4D_2^6{\rm Nm}(\mathcal{D}_4)^3 \le X} f_\delta(D_0,1,D_2,i^k,\mathcal{D}_4) = 4\sum_{2^{h(\delta,j)}D_0^4D_2^6{\rm Nm}(\mathcal{D}_4)^3 \le X} f_\delta(D_0,1,D_2,1,\mathcal{D}_4).
\]

Similarly, when $D_2={\rm Nm}(\mathcal{D}_4) = 1$ the symmetry in \Cref{cor:non_vanishing_in_SD8} implies the contribution from $\mathcal{U} = \{0,1,3\}$ is equal to the above. In total,  the left hand side the expression appearing in~\Cref{lem:evaluate_fdelta} is equal to
\[
    \sum_{2^{h(\delta,j)}D_0^4D_2^6{\rm Nm}(\mathcal{D}_4)^3\le X}\left(1 + \left[\frac{(1+i)^{\nu_{(1+i)}(\delta)}D_2\mathcal{D}_4/\delta}{(1+i)}\right]\right)\mu(2D_0D_2{\rm Nm}(\mathcal{D}_4))^2.
\]

Following Lemma~\ref{lem:quad_sym_at(1+i)}, the first factor vanishes unless $D_2\mathcal{D}_4 \equiv \pm \delta(1+i)^{-\nu_{(1+i)}(\delta)} \pmod{4+4i}$. We partition the sum by (representatives of) equivalence classes $h_u\in (\Z_2[i]/(4+4i))^{\times}$ with $D_2 \equiv  h_2$ and $\mathcal{D}_4 \equiv h_4$. The only square classes are $\pm 1 \in (\Z_2[i]/(4+4i))^{\times}$ so 
\[
    \left[\frac{(1+i)^{\nu_{(1+i)}(\delta)}D_2\mathcal{D}_4/\delta}{(1+i)}\right] = 1
\]
if and only if $h_2h_4 \equiv \pm \delta (1+i)^{-\nu_{(1+i)}(\delta)}$. Finally, as $D_2 \in \Z_{>0}$, we need only consider classes of $D_2 \pmod{8}$, i.e., $h_2 \in \left(\Z/8\Z \right)^\times$ where we abuse notation and consider $\Z/8\Z$ as a subring of $\Z_2[i]/(4+4i)$ via the map $\Z\to \Z_2[i]/(4+4i)$. Putting this all together gives the right hand side of the expression in the statement of the lemma, thus completing the proof.
\end{proof}

\subsection{Applying a Tauberian Theorem}

\begin{proof}[Proof of \Cref{lem:Tauberian_application}]
We first fix $\delta$ and $j$ and analyze the sum on the left hand side of the expression in~\Cref{lem:Tauberian_application} for fixed $h_2\in (\Z/8\Z)^{\times}$ and $h_4\in (\Z[i]/(4+4i))^{\times}$ with $h_2h_4\equiv \pm \delta(1+i)^{-\nu_{(1+i)}(\delta)}\pmod{4+4i}$. The corresponding generating Dirichlet series is 
\begin{align*}
    \sum_{\substack{D_0, D_2, \mathcal{D}_4\\\text{squarefree, odd, coprime}\\h_2^{-1}D_2 \equiv 1\ (\textrm{mod } 8) \\ h_4^{-1}\mathcal{D}_4 \equiv 1\ (\textrm{mod} (4+4i))\\ p|{\rm Nm}(\mathcal{D}_4) \implies p \equiv 1 \pmod 4  }}(D_0^4D_2^6({\rm Nm}(\mathcal{D}_4))^3)^{-s}.
\end{align*}
The congruence conditions for $D_2$ and $\mathcal{D}_4$ are cut out by linear combinations of characters on $\left(\Z/8\Z \right)^\times$ and $\left(\Z[i]/(4+4i)\right)^\times$ respectively, from which we will see that the Dirichlet series is a linear combination of Euler products. Written out explicitly, the Dirichlet series equals
\begin{align*}
    &\sum_{\substack{D_0, D_2, \mathcal{D}_4\\\text{squarefree, odd, coprime}\\p|{\rm Nm}(\mathcal{D}_4) \Rightarrow p \equiv 1 \pmod 4  }}\left(\frac{1}{4}\sum_{\chi\pmod 8} \chi(h_2^{-1}D_2)\right)\left(\frac{1}{16}\sum_{\psi\pmod{(4+4i)}}\psi(h_4^{-1}\mathcal{D}_4)\right)(D_0^4D_2^6({\rm Nm}(\mathcal{D}_4))^3)^{-s}\\
    &= \frac{1}{64}\sum_{\substack{\chi\pmod 8\\\psi\pmod{(4+4i)}}}\sum_{\substack{D_0, D_2, \mathcal{D}_4\\\text{squarefree, odd, coprime}\\p|{\rm Nm}(\mathcal{D}_4) \implies p \equiv 1 \pmod 4  }}\chi(h_2^{-1}D_2)\psi(h_4^{-1}\mathcal{D}_4)(D_0^4D_2^6({\rm Nm}(\mathcal{D}_4))^3)^{-s}.
\end{align*}
The characters $\chi,\psi$ are multiplicative, so that the inner sum is necessarily given by an Euler product. We remark that while $D_0,D_2\in \Z_{>0}$, there is an extra Euler factor coming from the associate values of $\mathcal{D}_4\in \Z[i]$. The generating series is then given by
\begin{align*}
\frac{1}{64}\sum_{\substack{\chi\pmod 8\\\psi\pmod{(4+4i)}}}&\chi(h_2^{-1})\psi(h_4^{-1})\left(\sum_{r=0}^{3}\psi(i^r)\right)\\
&\cdot\prod_{p\ne 2} \left(1 + \frac{1}{2}(\psi(\pi_1) + \psi(\pi_2))(1+\chi_{-4}(p))p^{-3s} + p^{-4s} + \chi(p)p^{-6s}\right),
\end{align*}
where if $p\equiv 1 \pmod 4$ we write $\pi_1,\pi_2 \in \mathbb{Z}[i]$ for representatives lying in the first quadrant of the prime ideals above $p$ (if $p\equiv 3\pmod 4$, these terms are omitted as $1+\chi_{-4}(p) = 0$). The first row vanishes unless $\psi(i) = 1$, which implies $\psi$ factors through the group of fractional ideals making it a Hecke character. We now write $\mathfrak{p}_j = (\pi_j)$. The generating series is then 
\begin{align*}
    \frac{1}{16}\sum_{\substack{\chi\pmod 8\\\psi\pmod{(4+4i)}}}&\chi(h_2^{-1})\psi(h_4^{-1})\prod_{p\ne 2} \left(1 + \frac{1}{2}(\psi(\mathfrak{p}_1) + \psi(\mathfrak{p}_2))(1+\chi_{-4}(p))p^{-3s} + p^{-4s} + \chi(p)p^{-6s}\right),
\end{align*}
where we consider the sum to be over Dirichlet characters $\chi$ and Hecke characters $\psi$. We can construct a meromorphic continuation by factoring out a copy of the Hecke $L$-function $L_{\Q(i)}(3s,\psi)$ lying over $\Q(i)$, so that the generating Dirichlet series is given by 
\[
    \frac{1}{16}\sum_{\substack{\chi\pmod 8 \\\psi\pmod{(4+4i)}}}\chi(h_2^{-1})\psi(h_4^{-1}) L_{\Q(i)}(3s,\psi) \prod_{p} Q_p(s,\chi,\psi),
\]
where
\[
Q_p(s,\chi,\psi) = \begin{cases}
    1-\psi(1+i)2^{-3s} & p = 2\\
    (1+p^{-4s}+\chi(p)p^{-6s})(1-\psi(p)p^{-6s}) & p\equiv 3\pmod 4\\
    (1 + (\psi(\mathfrak{p}_1)+\psi(\mathfrak{p}_2))p^{-3s} + p^{-4s}+\chi(p)p^{-6s}) & \\
    \hspace{0.5cm}\cdot(1-\psi(\mathfrak{p}_1)p^{-3s})(1-\psi(\mathfrak{p}_2)p^{-3s}) & p\equiv 1\pmod 4.
\end{cases}
\]
In particular, $Q_p(s,\chi,\psi) = 1 + O(p^{-4s})$ for all $p > 2$, so that the remaining Euler product converges absolutely on the right halfplane ${\rm Re}(s) > 1/4$. Thus, only the trivial character $\psi=1$ contributes to the pole at $s=1/3$.

By a standard Tauberian theorem, such as \cite[Theorem A]{PTBW-TauberianTheoremsGuide}, we conclude that the left hand side of the expression in~\Cref{lem:Tauberian_application} equals
\begin{align*}
     \frac{1}{16}\sum_{\chi\pmod 8}\chi(h_2^{-1})L(1,\chi_{-4})\prod_{p} Q_p(1/3,\chi,1)\frac{X^{1/3}}{2^{h(\delta,j)/3}} + O\left(X^{1/3}(\log X)^{-1}\right),
\end{align*}
and the result follows.
\end{proof}

\subsection{Evaluating the Finite Sums}
\begin{proof}[Proof of \Cref{lem:c2}]
When $p=2$, we wish to compute 
    \[
        \sum_{j\in\{1,-4,8,-8\}}\sum_{\delta \in \mathcal{S}_{(1+i)}^{D_8}}\frac{1}{2^{h(\delta,j)/3+1}}.
    \]
Recall that $2^{h(\delta,j)}$ is the discriminant of the $D_8$-\'etale algebra corresponding to $\delta$ and $j$ as in \Cref{prop:2part}. We will express the above sum as a sum over isomorphism classes of octic $D_8$-\'etale algebras.

We first note that if $\sqrt{m}$ is in a field, then a twist by $m$ preserves the field, and hence the discriminant. Second, $\Q_2(\sqrt{5})/\Q_2$ is unramified, so a twist by $5$ does not change the discriminant. Lastly, $\{\pm 1, \pm 2, \pm 5, \pm 10 \}$ is a complete set of a representatives for $\Q_2^\times / (\Q_2^\times)^2$ so these parametrize the possible quadratic twists.

We break the summands into three cases, depending on $\delta\in \mathcal{S}_{(1+i)}^{D_8}$. Since there is no $C_4$-extension of $\Q_2$ containing $\Q_2(i)$, the field $\Q_2(i,\sqrt{\delta})$ is either $\Q_2(i)$, a $C_2\times C_2$-field, or a non-Galois $D_4$-field.

If $\delta = 1$, then $\Q_2(i,\sqrt{\delta}) = \Q_2(i)$. Let $\varphi:G_{\Q_2}\to D_8$ be a homomorphism with minimal discriminant for which $\varphi^{-1}(\langle a^2, b\rangle) = G_{\Q_2(i)}$. Clearly the map that factors through the surjective homomorphism $G_{\Q_2}\to \langle ab\rangle$ corresponding to $\Q_2(i)$ has this property. Thus, the corresponding $D_8$-\'etale algebra is $\Q_2(i)^4$ so that $2^{h(1,1)} = \disc(\Q_2(i))^4$. 
The twist $\chi_8*\varphi$ has image $\langle a^4,ab\rangle$ and corresponds to the \'etale algebra $\Q_2(i,\sqrt{2})^2$.  Thus,
\[
    \sum_{j\in\{1, -4,8,-8\}}2^{-h(1,j)/3} = 2|\disc(\Q_2(i))|^{-4/3} + 2|\disc(\Q_2(i,\sqrt{2}))|^{-2/3}.
\]
Noting that $\disc(\Q_2(i))^2 = \disc(\Q_2(i,\sqrt{5}))$ and $\disc(\Q_2(i,\sqrt{2})) = \disc(\Q_2(i,\sqrt{10}))$,
we strategically rewrite this sum so that every $C_2\times C_2$ extension of $\Q_2$ containing $\Q_2(i)$ appears:
\begin{align*}
     \sum_{j\in\{1, -4,8,-8\}}2^{-h(1,j)/3} = \sum_{j\in\{1,2,5,10\}}2^{-h(1,j)/3} =& 
    |\disc(\Q_2(i))|^{-4/3} + |\disc(\Q_2(i,\sqrt{5}))|^{-2/3}\\
    & + |\disc(\Q_2(i,\sqrt{2}))|^{-2/3} + |\disc(\Q_2(i,\sqrt{10}))|^{-2/3}.
 \end{align*}

If $\delta \in \{ i, 5, 5i \}$, then $\Q_2(i,\sqrt{\delta}) = \Q_2(i,\sqrt{2}),\Q_2(i,\sqrt{5}),\Q_2(i,\sqrt{10})$, respectively, which are in particular Galois $C_2\times C_2$-fields. 
For any $\varphi:G_{\Q_2}\to D_8$ such that $\varphi^{-1}(\langle a^4,b\rangle) = G_{\Q_2(i,\sqrt{\delta})}$, we must have $\langle a^4, b\rangle\cap {\rm im}(\varphi)\trianglelefteq {\rm im}(\varphi)$ of index $4$. This occurs only if
\[
    {\rm im}(\varphi) = \langle a^2, ab\rangle = D_4^{(2)}.
\]
This means $\varphi$ corresponds to a Galois $D_4$-extension of $\Q_2$.  Thus, $\varphi$ corresponds to the field $\Q_2(i,\sqrt{n},\sqrt{\mu_n})$ for some $n \in \{2, 5, 10 \}$ and corresponding $\mu_n\in \Q_2(i,\sqrt{n})$ giving the minimal discriminant. As $\chi_j*\varphi$ is the quadratic twist, it corresponds to $\Q_2(i,\sqrt{n},\sqrt{j\mu_n})$. Therefore, $2^{h(\delta,j)} = 2^{h(n,j) }= |\disc(\Q_2(i,\sqrt{n},\sqrt{j\mu_n}))|$. 

Thus, 
\[
    \sum_{j\in\{1, -4, 8, -8\}}\sum_{\delta\in \{5,i,5i\}} 2^{-h(\delta,j)/3} =  \sum_{j\in\{1,2,5,10\}}\sum_{n\in \{2,5,10\}} |\disc(\Q_2(i,\sqrt{n},\sqrt{j\mu_n})/\Q_2)|^{-1/3}
\]
where we note that twisting by $5$ does not change the discriminant. 
This sum counts all Galois $D_4$-extensions $K/\Q_2$ for which $K^{\langle a^2\rangle} = \Q_2(i)$, with each field appearing twice (once for the twist by $j =1$ and once for the twist by $j= n$ since $\sqrt{j}$ is then in the biquadratic subfield $\Q_2(i,\sqrt{n})$). Thus, we have shown that
\[
    \sum_{j\in\{1,-4,8,-8\}}\sum_{\delta\in \{5,i,5i\}} 2^{-h(\delta,j)/3} =2\sum_{\substack{[K:\Q_2]=8\\\Gal(K/\Q_2)\cong D_4\\K^{\langle a^2\rangle} = \Q_2(i)}} |\disc(K)|^{-1/3}.
\]

Finally, if $\delta\in \mathcal{S}_{(1+i)}^{D_8} - \{1,i,5,5i\}$, then $\Q_2(i,\sqrt{\delta})$ is a quartic $D_4$-field contained in an octic $D_8$-field. Let $\mu_\delta \in \Q_2(i,\sqrt{\delta})$ such that $\Q_2(i,\sqrt{\delta}, \sqrt{\mu_\delta})$ is an octic $D_8$ field extension with $\Q_2(i,\sqrt{\delta})$ of minimal discriminant. Once again introducing a twist by $5$, we find that 
\[
    \sum_{j\in\{1,-4,8,-8\}}\sum_{\delta\in \mathcal{S}_{(1+i)}^{D_8}-\{1,5,i,5i\}} 2^{-h(\delta,j)/3} = \sum_{j\in\{1,2,5,10\}}\sum_{\delta\in \mathcal{S}_{(1+i)}^{D_8}-\{1,5,i,5i\}} |\disc(\Q_2(i,\sqrt{\delta},\sqrt{j\mu_\delta})/\Q_2)|^{-1/3}.
\]
This sum counts all octic $D_8$-extensions containing $\Q_2(i)$ as their unique quadratic subfield, with each isomorphism class appearing four times: the twists $j = \pm {\rm Nm}(\delta)$ produce two isomorphic octic $D_8$-fields, and if $\delta'\in \mathcal{S}_{(1+i)}^{D_8}$ represents the class of $\overline{\delta}$, then $\Q_2(i,\sqrt{\delta})\cong \Q_2(i,\sqrt{\delta'})$ so that the summands corresponding to $\delta$ and $\delta'$ land in the same isomorphism classes of octic $D_8$-fields.
Thus, we conclude that
\begin{align*}
    \sum_{j\in\{1,-4,8,-8\}} \sum_{\delta\in \mathcal{S}_{(1+i)}^{D_8}-\{1,5,i,5i\}} 2^{-h(\delta,j)/3} &=4\sum_{\substack{[K:\Q_2]=8\\\Gal(K/\Q_2)\cong D_8\\\Q_2(i)\subseteq K}} |\disc(K)|^{-1/3}.
\end{align*} 

Putting this all together, we have shown that
\begin{align*}
    \sum_{j\in\{1,-4,8,-8\}}\sum_{\delta \in \mathcal{S}_{(1+i)}^{D_8}}\frac{1}{2^{h(\delta,j)/3+1}} =& \frac{1}{2}|\disc(\Q_2(i))|^{-4/3} + \frac{1}{2}\sum_{\substack{ \Gal(K/\Q_2)\cong C_2 \times C_2 \\ \Q_2(i)\subseteq K}} |\disc(K)|^{-2/3}\\
    &+ \sum_{\substack{[K:\Q_2] = 8\\ \Gal(K/\Q_2)\cong D_4^{(2)}\\ K^{\langle a^2\rangle} = \Q_2(i)}} |\disc(K)|^{-1/3} + 2\sum_{\substack{[K:\Q_2] = 8\\ \Gal(K/\Q_2)\cong D_8\\ \Q_2(i)\subseteq K}} |\disc(K)|^{-1/3}
\end{align*}

Appealing to the LMFDB \cite{LMFDB} for the values of the discriminants, we conclude that
\begin{align*}
\sum_{j\in\{1,-4,8,-8\}}\sum_{\delta \in \mathcal{S}_{(1+i)}^{D_8}}\frac{1}{2^{h(\delta,j)/3+1}} =  2^{-8/3} + 2^{-13/3} + 7\cdot 2^{-6}. &\qedhere
\end{align*} 
\end{proof}

\section{The Loughran-Santens Prediction} \label{sec:loughran-santens}

The purpose of this section is to prove \Cref{thm:leading_constant}, that is to show that the leading constant in \Cref{thm:main} agrees with the predictions of Loughran--Santens in \cite{loughran-santens,loughran-santens_surveypaper}.  

Loughran--Santens phrase their predictions in terms of the number of isomorphism classes of rational points of bounded height on the stack $BG$ associated to a group scheme $G$. In \Cref{subsec:fields_to_BT}, we explain how counting octic $D_8$-extensions containing $\Q(i)$ is equivalent to counting rational points on $BT$ where $T=D_4^{(1)}$ is viewed as a group scheme through the action induced by $\pi:\Gal(\Q(i)/\Q) \twoheadrightarrow \langle ab\rangle \subset D_8$ composed with the conjugation action on $T\trianglelefteq D_8$. The remainder of this section will state and evaluate the constants in Loughran--Santens' prediction to show they agree with \Cref{thm:main}.

\subsection{From Fields to Rational Points}\label{subsec:fields_to_BT}

Let $H:BG(k)\to \R_{\ge 0}$ be a height function associated to a class function $w:G\to \Z_{\ge 0}$ for some non-trivial finite \'etale group scheme $G$ over a number field $k$ which is invariant under the cyclotomic action (see \cite[Section 4]{loughran-santens_surveypaper}). Loughran--Santens made a conjecture for the leading coefficient for counting rational points of $BG$ of bounded height, extending number field counting conjectures in \cite{Malle,AlbertsTwisted}.  In the case that the height function is \emph{balanced}, that is the set $\{ c\subset G \text{ conjugacy class}: w(c) = \min_{g\in G-\{1\}}w(g)\}$ generates $G$, their prediction is given as follows:

\begin{conjecture}[{\cite[Conjecture 7.1]{loughran-santens_surveypaper}},{\cite[Conjecture 9.1]{loughran-santens}}]\label{conj:LS}
	Assume that $H$ is balanced. Then there exists a thin subset $\Omega \subset BG[k]$ such that
	$$\frac{1}{|Z(G)^{G_k}|}\#\{ \varphi \in BG[k] \setminus \Omega : H(\varphi) \leq X\} \sim c(k,G,H) X^{1/a(G,H)} (\log X)^{b(k,G,H)-1}$$
	where 
	\begin{align*}
	a(G,H) & = \min_{g\in G-\{1\}}w(g),   \quad
	\mathcal{M} = \{ c\subset G \text{ conjugacy class}: w(c) = a(G,H)\}, \\
	b(k,G,H) & = \#\mathcal{M}/G_k,
	\end{align*}
	and 
	$$c(k,G,H) = \frac{a(G,H)^{b(k,G,H)-1}\cdot |\Br_{\mathcal{M}} BG / \Br k| \cdot
	\tau_H( BG(\mathbb{A}_k)_{\mathcal{M}}^{\Br})}{\#\widehat{G}^{G_k} (b(k,G,H) - 1)!}.$$
\end{conjecture}

Here, $BG[k]$ denotes the isomorphism classes of points in $BG(k)$, when viewing $BG$ as a groupoid. We will use the identification $BG[k] = H^1(k,G)$ throughout.

While nominally distinct, the isomorphism classes of rational points on $BT$ correspond to the twisted counting problem in \Cref{conj:TwistedNumberFieldCounting}. We make the correspondence explicit in the following proposition when $T = D_4^{(1)}$ is the group scheme induced from the action of $\pi:\Gal(\Q(i)/\Q) \twoheadrightarrow \langle ab\rangle$ by conjugation.

\begin{proposition}\label{prop:fields_to_BT}
    For each $\epsilon > 0$,
    \[
        \#\{F\in\mathcal{F}_{8,\Q}(D_8;X) : \Q(i)\subset F\} = \frac{2}{|Z(T)^{G_{\Q}}|}\cdot \#\{[f]\in BT[\Q] : |\disc(f*\pi)|\le X\} + O_{\epsilon}\left(X^{1/4+\epsilon}\right).
    \]
\end{proposition}

The height function $H([f]) = \disc(f*\pi)$ is associated to the class function $w(g) = \ind_8(g)$ via the inclusions $T \subset D_8\subset S_8$. It follows immediately from \Cref{lem:index_8} that $H$ is balanced and, dropping the $H$ from the notation,
\begin{align*}
    a(T) = 3,\ \quad \mathcal{M} = \{\{b,a^4b\}, \{a^2b,a^6b\}\},\ \quad b(\Q,T) = 1.
\end{align*}
Thus, \Cref{conj:LS} predicts an order of magnitude $X^{1/3}$, consistent with \Cref{thm:main}. To prove \Cref{thm:leading_constant} it then suffices to evaluate the leading constant, $c(\Q,T)$, and confirm that $2c(\Q,T)$ matches the leading constant in \Cref{thm:main}.

\begin{proof}[Proof of \Cref{prop:fields_to_BT}]
    We start from the identity between the field counting function and the surjection counting function
    \[
        \#\{F\in\mathcal{F}_{8,\Q}(D_8;X) : \Q(i)\subset F\} = \frac{1}{4}\#\left\{\varphi\in \Sur(G_\Q,D_8) : \substack{\displaystyle \varphi^{-1}(T) = G_{\Q(i)}\\\displaystyle |\disc(\varphi)|\le X}\right\}.
    \]
    \cite[Lemma 1.3 and 3.5(iii)]{AlbertsTwisted} now imply that
    \[
        \#\{F\in\mathcal{F}_{8,\Q}(D_8;X) : \Q(i)\subset F\} = \frac{1}{4}|T/T^{D_8}|\cdot \#\left\{[f]\in H^1(\Q,T) : \substack{\displaystyle f*\pi\text{ surjective},\\\displaystyle |\disc(f*\pi)|\le X}\right\},
    \]
    where $f*\pi:G_\Q\to D_8$ is the pointwise product $x\mapsto f(x)\pi(x)$ associated to a representative crossed homomorphism $f\in Z^1(\Q,T)$. Noting that $|T/T^{D_8}| = 4$ and $|Z(T)^{G_\Q}| = 2$, we find that
    \[
        \frac{1}{4}|T/T^{D_8}|\cdot \#\left\{[f]\in H^1(\Q,T) : |\disc(f*\pi)|\le X\right\} = \frac{2}{|Z(T)^{G_{\Q}}|}\cdot \#\{[f]\in BT[\Q] : |\disc(f*\pi)|\le X\}.
    \]
    Thus, it suffices to show that those $[f]$ for which $f*\pi$ is not surjective belong to the error.

    Indeed, if $f*\pi$ is not surjective then $(f*\pi)(G_\Q) = H$ for some proper subgroup $H\subsetneq D_8$. As $\pi(G_\Q)\not\subseteq T$, we necessarily have $H\not\subseteq T$. By reapplying \cite[Lemma 1.3]{AlbertsTwisted}, each $[f]\in H^1(\Q,T)$ with $f*\pi$ having image $H$ corresponds to $[f']\in H^1(\Q,T\cap H)$ with $f'*\pi$ surjecting onto $H$ (the image of $(f*\pi)$ may vary by conjugation by an element of $T$ among the choices of representatives for $[f]$, but this effect will be absorbed by the implied constant). Thus, we may use the bound
    \[
        \#\left\{[f]\in H^1(\Q,T) : \substack{\displaystyle f*\pi\text{ not surjective},\\\displaystyle |\disc(f*\pi)|\le X}\right\} \ll \sum_{\substack{H\subsetneq D_8 \\H\not\subseteq T}} \#\left\{[f']\in H^1(\Q,T\cap H) : |\disc(f'*\pi)|\le X\right\}.
    \]
    Given that $T$ is an index $2$ subgroup in $D_8$, $H\ne T, D_8$ implies $T\cap H$ is a proper subgroup of $T$. The only possibilities for $T\cap H$ are $\{1\}$, $\langle a^2\rangle$, or $\langle a^4\rangle$ (see \Cref{fig:subgroup_diagram}), which are all abelian groups for which we know \Cref{conj:TwistedNumberFieldCounting} with $a = a(T\cap H)$ by \cite{AlbertsODorney}. Thus, 
    \[
        \#\left\{[f]\in H^1(\Q,T) : \substack{\displaystyle f*\pi\text{ not surjective},\\\displaystyle |\disc(f*\pi)|\le X}\right\} \ll \sum_{\substack{H\subsetneq D_8\\T\ne H}} O_{\epsilon}(X^{1/a(T\cap H) + \epsilon}).
    \]
    As the index of elements $1,a^2,a^4,a^6$ does not exceed $4$, the result follows.
\end{proof}

\subsection{The Brauer Group}

The partially unramified Brauer group $|{\rm Br}_{\mathcal{M}}(BT)/{\rm Br}(\Q)|$ and the Brauer--Manin adelic points $BT(\mathbb{A}_{\Q})_{\mathcal{M}}^{\rm Br}$ appearing in the predicted leading coefficient $c(\Q,T)$ are present to account for a potential Brauer--Manin obstruction. By explicit computation, we show that the Brauer groups are trivial and there is no Brauer--Manin obstruction.

\begin{proposition}\label{prop:Br_M}
    $|{\rm Br}_{\mathcal{M}}(BT)/{\rm Br}(\Q)| = 1$ and, thus, there is no Brauer--Manin obstruction, i.e.,  $BT(\mathbb{A}_\Q)_{\mathcal{M}}^{\rm Br} = BT(\mathbb{A}_\Q)_{\mathcal{M}}$. 
\end{proposition}

\begin{proof}
    The Brauer group decomposes into an algebraic part and a transcendental part. The transcendental part is trivial if the geometric Brauer group is trivial, that is if ${\rm Br}_{\mathcal{M}}(BT_{\overline{\Q}}) = {\rm Br}(\overline{\Q})$ \cite[Equation (6.6)]{loughran-santens}. All group schemes are constant over the algebraic closure, so ${\rm Br}_{\mathcal{M}}(BT_{\overline{\Q}}) = {\rm Br}_{\mathcal{M}}((BD_4)_{\overline{\Q}})$, which vanishes by \cite[Lemma 6.38]{loughran-santens}.

    The algebraic part of the Brauer group ${\rm Br}_{\mathcal{M},1}(BT)$ is described by \cite[Theorem 6.29]{loughran-santens}, namely
    \[
        {\rm Br}_{\mathcal{M},1}(BT)/{\rm Br}(\Q) = \ker\left(H^1(\Q,\widehat{T}) \to H^1(\Q,\Hom(\mathcal{M},\Q/\Z))\right)
    \]
    where the map is the ``residue map''. Here, $\Hom(\mathcal{M},\Q/\Z)$ is the collection of maps $\mathcal{M}\to \Q/\Z$ together with the induced Galois action, where we view $\Q/\Z$ as carrying the trivial action. Loughran--Santens give three equivalent descriptions of the residue map. We focus on the third description given by \cite[Lemma 6.27]{loughran-santens}, which is valid when $\mathcal{M}$ is a single Galois orbit as it is for our case. Letting $c\in\mathcal{M}$ be a conjugacy class of $T$ and $\Q(c)$ be the fixed field by the stabilizer of $c$ under the Galois action of $\mathcal{M}$, this lemma describes the residue map as the composition
    \[
        \begin{tikzcd}
            H^1(\Q,\widehat{T}) \rar & H^1(\Q(c),\widehat{T}) \rar & H^1(\Q(c),\Q/\Z) \rar{\sim} &H^1(\Q,\Hom(\mathcal{M},\Q/\Z)).
        \end{tikzcd}
    \]
    Here the first map is restriction, the second map is induced by ${\rm age}(-,c):\widehat{T}\to \Q/\Z$ on $H^1$, and the isomorphism is Shapiro's lemma.

    We claim that the algebraic Brauer group is equal to the kernel of restriction, that is
    \[
        {\rm Br}_{\mathcal{M},1}(BT)/{\rm Br}(\Q) = \ker\left(H^1(\Q,\widehat{T}) \to H^1(\Q(c),\widehat{T})\right).
    \]
    In order to prove this, it suffices to show that the image of restriction and the kernel of the homomorphism induced by ${\rm age}(-,c)$ have trivial intersection. Note that the inflation-restriction sequence shows that the image of restriction is contained in $H^1(\Q(c),\widehat{T})^{\Gal(\Q(c)/\Q)}$.

    The age map is defined in \cite[Definition 3.6]{loughran-santens}. As $\mathcal{M}$ consists of elements of order $2$, the age can be directly computed as
    \[
        {\rm age}(\chi,c) = \begin{cases}
            0 & c\subseteq \ker\chi\\
            1/2 & c\not\subseteq \ker \chi
        \end{cases}
    \]
    for each $\chi\in \widehat{T}$. 

    Note that $c$ has nontrivial image in $T^{ab}$, and the action of $\Gal(\Q(c)/\Q)$ permutes the images of $\mathcal{M}$ in $T^{ab}$ and leaves everything else fixed. For convenience, write $\mathcal{M} = \{c,c'\}$ and $T^{ab} = \{1,[c],[c'],[cc']\}$. Let $N = \{\chi\in \widehat{T} : \chi(c) = 1\}$. Then,
    \[
        \ker\left(H^1(\Q(c),\widehat{T}) \to H^1(\Q(c),\Q/\Z)\right) = {\rm im}\left(H^1(\Q(c),N) \to H^1(\Q(c),\widehat{T})\right).
    \]
    The nontrivial element $\sigma\in \Gal(\Q(c)/\Q)$ has $\sigma.c=c'$, so that $N^{\sigma} = \{\chi\in \widehat{T} : \chi(\sigma^{-1}.c) = 1\} = \{\chi\in \widehat{T} : \chi(c') = 1\}$. The Galois fixed elements are then given by
    \begin{align*}
        &H^1(\Q(c),\widehat{T})^{\Gal(\Q(c)/\Q)} \cap {\rm im}\left(H^1(\Q(c),N) \to H^1(\Q(c),\widehat{T})\right)\\
        &\subseteq {\rm im}\left(H^1(\Q(c),N\cap N^{\sigma}) \to H^1(\Q(c),\widehat{T})\right).
    \end{align*}
    As $[c],[c']$ generate $T^{ab}$, it follows that $N\cap N^{\sigma} = 1$. Thus we have proven that the intersection of the image of restriction and the kernel of the homomorphism induced by ${\rm age}(-,c)$ is trivial, and therefore ${\rm Br}_{\mathcal{M},1}(BT)/{\rm Br}(\Q)$ is equal to the kernel of restriction. By the inflation-restriction sequence, this implies
    \[
        {\rm Br}_{\mathcal{M},1}(BT)/{\rm Br}(\Q) \cong H^1(\Gal(\Q(c)/\Q),\widehat{T}).
    \]
    As $\Q(c)/\Q$ is a quadratic extension, a map $f:\Gal(\Q(c)/\Q)\to \widehat{T}$ is a crossed homomorphism if and only if $1=f(\sigma^2) = (\sigma.f(\sigma))f(\sigma)$ for each $\sigma\in \Gal(\Q(c)/\Q)$, or equivalently, $\sigma.f(\sigma) = f(\sigma)^{-1}$. As $\widehat{T}$ is a group of exponent $2$ this occurs only if $f(\sigma)$ is fixed by the Galois action. $\widehat{T}\cong C_2\times C_2$ as Galois modules, where the Galois action permutes the coordinates so $f$ is a crossed homomorphism if and only if $f(\sigma)$ lands in the diagonal for each $\sigma$. Meanwhile, there are two coboundaries $\sigma\mapsto (\sigma.t)t^{-1}$, depending on whether $t$ is in the diagonal or not, corresponding to the two crossed homomorphisms. Thus $H^1(\Gal(\Q(c)/\Q),\widehat{T}) = 1$, and hence $|{\rm Br}_{\mathcal M}(BT)/{\rm Br}(\mathbb{Q})|=1$.

    Since ${\rm Br}_{\mathcal{M}}(BT)/{\rm Br}(\Q) = 1$, every class in ${\rm Br}_{\mathcal{M}}(BT)$ is constant and constant classes pair to zero at every adelic point by the reciprocity law in global class field theory. The Brauer--Manin condition is therefore vacuous and $BT(\mathbb{A}_\Q)_{\mathcal{M}}^{\rm Br} = BT(\mathbb{A}_\Q)_{\mathcal{M}}$.
\end{proof}

We required a variant of the classical Grunwald problem in \Cref{sec:counting-function}, specifically we need to show that each octic $D_8$-\'etale algebra over $\Q_2$ containing $\Q_2(i)$ is realized by some global octic $D_8$-field containing $\Q(i)$. It turns out that we can say more: a true analog of the Grunwald problem has a positive solution in this context, as a consequence of the Brauer's group being trivial.  

\begin{corollary}\label{cor:Grunwald}
    Let $S$ be a finite set of places, and suppose that for each place $\nu\in S$, $K_\nu/\Q_\nu$ is an octic $D_8$-\'etale algebra containing $\Q_\nu(i)$. Then there exists an octic $D_8$-field $K/\Q$ containing $\Q(i)$ such that for each $\nu\in S$, $K\otimes \Q_\nu \cong K_\nu$.
\end{corollary}

The global condition that $K$ contains $\Q(i)$ separates this from the usual Grunwald problem on $D_8$, which is known to have a positive solution for all sets of places as $D_8$ has a generic polynomial \cite{saltman1982generic,black1999deformations,ledet2000generic,chu2004noether}. Instead, this can be naturally viewed as a rephrasing of the Grunwald problem for the group scheme $T = D_4^{(1)}$ with the action induced by $\Gal(\Q(i)/\Q) \twoheadrightarrow \langle ab\rangle \subset D_8$ acting by conjugation.

\begin{proof}[Proof of Corollary~\ref{cor:Grunwald}]
Enlarge the set $S$ to a set $S'$ by adding finite places $\nu$ and corresponding unramified $D_8$-\'etale algebras $K_\nu/\Q_\nu$ until the conjugacy classes of Frobenius at  $\nu\in S'$ generate $D_8$.

    If there exists a global $D_8$-\'etale algebra whose localizations agree with $(K_\nu)_{\nu\in S'}$ then it is automatically an octic $D_8$-field. Thus, it suffices to find a global \'etale algebra with this property.  
    
    Consider the bijection $Z^1(k,T)\to \{\varphi\in\Hom(G_k,D_8) : \varphi^{-1}(T) = G_{k(i)}\}$ given by $f\mapsto f*\pi$, where $\pi:G_\Q\twoheadrightarrow\langle ab\rangle\subset D_8$ induces the action. This fits in the following commutative diagram as the vertical correspondences, while the horizontal maps are given by restriction.
    \[
    \begin{tikzcd}
        \{\varphi\in\Hom(G_\Q,D_8) : \varphi^{-1}(T) = G_{\Q(i)}\} \rar\dar &\displaystyle \prod_{\nu\in S'} \{\varphi\in\Hom(G_{\Q_\nu},D_8) : \varphi^{-1}(T) = G_{\Q_\nu(i)}\}\dar\\
        Z^1(\Q,T) \rar\uar\dar & \displaystyle \prod_{\nu\in S'} Z^1(\Q_\nu,T) \uar\dar\\
        H^1(\Q,T) \rar & \displaystyle \prod_{\nu\in S'} H^1(\Q_\nu,T)
    \end{tikzcd}
    \]
    Choose homomorphisms $(\varphi_\nu)_{\nu\in S'}$ in the top right set corresponding to the \'etale algebras $(K_\nu)_{\nu\in S'}$. There is a choice to be made, but we will see that it does not matter for the proof. Denote by $([f_\nu])_{\nu\in S'}$ the image of $(\varphi_{\nu})_{\nu\in S'}$ in $\prod_{\nu\in S'} H^1(\Q_\nu,T)$.

    Recent work of Demeio \cite[Corollary 1.3]{demeio2026solvable} shows that the Brauer--Manin obstruction is the only obstruction to the Grunwald problem for solvable groups schemes, that is
    \[
        H^1(\Q,T) \to \left(\prod_\nu H^1(\Q_\nu,T)\right)^{{\rm Br}_{\rm ur}BT}
    \]
    has a dense image. Our specific group scheme $T=D_4^{(1)}$ is solvable, and by \Cref{prop:Br_M} ${\rm Br}_{\rm ur}BT\subseteq {\rm Br}_{\mathcal{M}}BT = {\rm Br}\Q$ so there is no Brauer--Manin obstruction. This implies our bottom horizontal map is surjective.
    
    Thus, there exists some $[f]\in H^1(\Q,T)$ which restricts to $([f_\nu])_{\nu\in S'}$. Then $f\in Z^1(\Q,T)$ has ${\rm res}_{\Q_\nu} f \sim f_\nu$ equivalent under the coboundary relation for each $\nu\in S'$. This implies ${\rm res}_{\Q_\nu}f * \pi|_{G_{\Q_\nu}}$ and $f_\nu *\pi|_{G_{\Q_\nu}}$ are conjugate by an element of $T$. Two homomorphisms $G_{\Q_p}\to D_8\subseteq S_8$ that are conjugate specify isomorphic \'etale algebras, as the induced actions of $G_{\Q_p}$ on $\{1,\dots,8\}$ have the same orbits and stabilizers up to permuting the labels. (See \cite[Proposition 8.17]{milne2003fields} for more details on this correspondence.) Thus, we have shown that the \'etale algebra corresponding to the homomorphism $\varphi \coloneqq f*\pi$ has localization given by the \'etale algebra corresponding to $\varphi_\nu$ for each place $\nu\in S'$ concluding the proof.
\end{proof}

\subsection{Tamagawa Measure}
Now that we know there is no Brauer--Manin obstruction, the Tamagawa measure is easier to calculate directly as a convergent Euler product. \cite[Lemma 8.19]{loughran-santens} proves the convergent Euler product representation
\[
    \tau\left(BT(\mathbb{A}_\Q)_{\mathcal{M}}\right) = \prod_{\nu\mid \infty} \tau\left(BT(\Q_\nu)_{\mathcal{M}}\right) \prod_{\nu\nmid \infty} \tau\left(BT(\Q_{\nu})_{\mathcal{M}}\right)(1 - q_\nu^{-1}),
\]
where $q_\nu$ is the size of the residue field of $\Q_{\nu}$. We consider the three cases $\nu$ tame, $\nu=\infty$, and $\nu=2$ separately.

\begin{proposition}\label{prop:tamagawa_tame}
    Let $T=D_4^{(1)}$ carry the action induced by $\Gal(\Q(i)/\Q)\twoheadrightarrow \langle ab\rangle \subset D_8$ via conjugation. If $p\nmid 2\infty$ then
    \[
        \tau\left(BT(\Q_{p})_{\mathcal{M}}\right) = \begin{cases}
            1 + 2p^{-1} + p^{-4/3} + p^{-2} & p\equiv 1 \pmod 4\\
            1 + p^{-4/3} + p^{-2} & p\equiv 3\pmod 4.
        \end{cases}
    \]
\end{proposition}

\begin{proof} This follows from~\cite[Corollary 8.11]{loughran-santens}.
\end{proof}

\begin{proposition}\label{prop:tamagawa_infty}
    Let $T=D_4^{(1)}$ carry the action induced by $\Gal(\Q(i)/\Q)\twoheadrightarrow \langle ab\rangle \subset D_8$ via conjugation. Then $\tau\left(BT(\R)_{\mathcal{M}}\right) = 1/2$.
\end{proposition}
\begin{proof}
    By \cite[Lemma 8.15]{loughran-santens},
    \[
        \tau\left(BT(\R)_{\mathcal{M}}\right) = \frac{|Z^1(\R,T)|}{|T|}.
    \]
    It suffices to count the number of crossed homomorphisms. Let $f:G_\R=C_2\to T$ be a map, and $\sigma\in G_\R$ be complex conjugation. This is a crossed homomorphism if and only if $f(1) = 1$ and $1=f(\sigma^2)=(\sigma.f(\sigma))f(\sigma)$, or equivalently $\sigma.f(\sigma) = f(\sigma)^{-1}$. We know that $\sigma$ acts on $T$ as conjugation by $ab$, so $f$ is a crossed homomorphism if and only if $f(1) = 1$ and $abf(\sigma)(ab)^{-1} = f(\sigma)^{-1}$. Thus, the number of such crossed homomorphisms is equal to the number of $t\in T$ for which $abt(ab)^{-1} = t^{-1}$. One checks exhaustively that this relation holds only for $t \in \{1,a^2,a^4,a^6\}$. Thus, $\tau\left(BT(\R)_{\mathcal{M}}\right) = 4/8 = 1/2$.
\end{proof}

\begin{proposition}\label{prop:tamagawa_2}
    Let $T=D_4^{(1)}$ carry the action induced by $\Gal(\Q(i)/\Q)\twoheadrightarrow \langle ab\rangle \subset D_8$ via conjugation. Then
    \[
        \tau\left(BT(\Q_2)_{\mathcal{M}}\right) = 2^{-8/3} + 2^{-13/3} + 7\cdot 2^{-6}.
    \]
\end{proposition}
\begin{proof}
   By \cite[Equation (8.2)]{loughran-santens}, we have
    \[
        \tau(BT(\Q_2)_{\mathcal{M}}) = \frac{1}{|T|}\left(\sum_{f\in Z^1(\Q_2,T)}|\disc(f*\pi)|^{-1/3}\right).
    \]
    If $\pi:G_\Q\twoheadrightarrow \langle ab\rangle \subset D_8$ is the homomorphism inducing the action, recall that $f\mapsto f*\pi$ is a discriminant preserving bijection from $Z^1(\Q_2,T) \to \{\varphi\in \Hom(G_{\Q_2},D_8) : \varphi^{-1}(T) = G_{\Q_2(i)}\}$. Thus, we can write
    \[
        \tau(BT(\Q_2)_{\mathcal{M}}) = \frac{1}{|T|}\left(\sum_{\substack{\varphi\in \Hom(G_{\Q_2},D_8)\\\varphi^{-1}(T) = G_{\Q_2(i)}}}|\disc(\varphi)|^{-1/3}\right).
    \]
    We show below that
    \begin{align*}
        \frac{1}{|T|}\sum_{\substack{\varphi\in\Hom(G_{\Q_2},D_8)\\\varphi^{-1}(\langle a^2,b\rangle) = G_{\Q_2(i)}}} |\disc(\varphi)|^{-s} =& \frac{1}{2}|\disc(\Q_2(i))|^{-4s} + \frac{1}{2}\sum_{\substack{[K:\Q_2] = 4\\ \Gal(K/\Q_2)\cong V_4\\ \Q_2(i)\subseteq K}} |\disc(K)|^{-2s}\\
        &+ \sum_{\substack{[K:\Q_2] = 8\\ \Gal(K/\Q_2)\cong D_4^{(2)}\\ K^{\langle a^2\rangle} = \Q_2(i)}} |\disc(K)|^{-s} + 2\sum_{\substack{[K:\Q_2] = 8\\ \Gal(K/\Q_2)\cong D_8\\ \Q_2(i)\subseteq K}} |\disc(K)|^{-s},
    \end{align*}
    where the sums are over isomorphism classes of field extensions $K/\Q_2$. By appealing to the LMFDB database for local fields \cite{LMFDB}, this implies
    \begin{align*}
        \frac{1}{|T|}\sum_{\substack{\varphi\in\Hom(G_{\Q_2},D_8)\\\varphi^{-1}(\langle a^2,b\rangle) = G_{\Q_2(i)}}} |\disc(\varphi)|^{-s} = 2^{-8s} + 2^{-12s} + 2^{1-16s}  + 2^{3-24s} + 2^{3-27s}
    \end{align*}
    and the proposition then follows by setting $s=1/3$.

    To prove this claim, we partition the sum according to the image of $\varphi$. If $\varphi(G_{\Q_2}) = H\le D_8$, then $[H:H\cap \langle a^2,b\rangle] = [\Q_2(i):\Q_2] = 2$. The only possibilities are $H=D_8$ or $H\le D_4^{(2)} = \langle a^2,ab\rangle$.  Even though $H=\langle a\rangle$ satisfies the index requirement, there are no cyclic degree eight field extensions of $\Q_2$ containing $\Q_2(i)$.

    We first consider the case that $H = D_8$. Each $\varphi:G_{\Q_2}\twoheadrightarrow D_8$ cuts out a Galois $D_8$-extension $\Q_2^{\ker\varphi}$ necessarily containing $\Q_2(i)$. The number of times each field occurs is equal to the number of automorphisms of $D_8$ which  stabilize the subgroup $\langle a^2,b\rangle$. Each Galois $D_8$-extension containing $\Q_2(i)$ as the fixed field of $\langle a^2, b \rangle$ contains a unique (up to isomorphism) octic $D_8$-subfield that also contains $\Q_2(i)$.  We adopt the notation $\Aut(G,G') = \{\alpha\in \Aut(G) : \alpha(G') = G'\}$ for subgroups $G'\le G$, so that we can write 
    \[
        \frac{1}{|T|}\sum_{\substack{\varphi\in\Sur(G_{\Q_2},D_8)\\\varphi^{-1}(\langle a^2,b\rangle) = G_{\Q_2(i)}}} |\disc(\varphi)|^{-s} = \frac{|\Aut(D_8,\langle a^2,b\rangle)|}{|T|}\sum_{\substack{[K:\Q_2]=8\\\Gal(K/\Q_2)\cong D_8\\ K^{\langle a^2,b\rangle} = \Q_2(i)}} |\disc(K)|^{-s}.
    \]
    The number of such automorphisms can be counted directly. An automorphism must send $a$ to one of $a,a^3,a^5,a^7$, as the only elements of order $8$. Certainly for any of these, $a^2$ is sent to an element in $\langle a^2,b\rangle$, as desired. Meanwhile, $b$ must be sent to an element of order $2$ that does not belong to $\langle a\rangle$, the options for which are $a^n b$ for some $0\le n < 8$. However, only the four elements $a^{2n} b$ are in $\langle a^2,b\rangle$. The relation $bab^{-1} = a^{-1}$ is automatically preserved for any of these choices, giving a total of $16$ automorphisms. Noting that each octic $D_8$-field has a unique quadratic subfield, we conclude that 
    \[
        \frac{1}{|T|}\sum_{\substack{\varphi\in\Sur(G_{\Q_2},D_8)\\\varphi^{-1}(\langle a^2,b\rangle) = G_{\Q_2(i)}}} |\disc(\varphi)|^{-s} = 2\sum_{\substack{[K:\Q_2] = 8 \\ \Gal(K/\Q_2)\cong D_8\\ \Q_2(i)\subseteq K}} \frac{1}{|\disc(K)|^{s}}.
    \]

    Next, we consider the case that $H\le D_4^{(2)}$. The embedding $D_4^{(2)} \hookrightarrow D_8\hookrightarrow S_8$ agrees with the regular representation of $D_4$, so that there is a bijection between $\varphi:G_{\Q_2}\twoheadrightarrow H\subseteq D_4^{(2)}$ and octic $D_4^{(2)}$-\'etale algebras given by
    \[
        \varphi \mapsto \underbrace{(\Q_2^{\ker\varphi}) \times \cdots \times (\Q_2^{\ker \varphi})}_{[D_4^{(2)} : H]},
    \]
    and in particular
    \[
        \disc(\varphi) = \disc(\Q_2^{\ker\varphi})^{[D_4^{(2)}: H]}.
    \]
    The number of times each $H$-extension of $\Q_2$ occurs as $\Q_2^{\ker\phi}$ is exactly $|\Aut(H,H\cap\langle a^2,b\rangle)|$. Thus,
    \[
        \frac{1}{|T|}\sum_{\substack{\varphi\in\Sur(G_{\Q_2},H)\\\varphi^{-1}(\langle a^2,b\rangle) = G_{\Q_2(i)}}} |\disc(\varphi)|^{-s} = \frac{|\Aut(H,H\cap\langle a^2,b\rangle)|}{|T|}\sum_{\substack{\Gal(K/\Q_2)\cong H\\ K^{H\cap \langle a^2,b\rangle} = \Q_2(i)}} \frac{1}{|\disc(K)|^{[D_4^{(2)}:H]s}}.
    \]
    The size of the automorphism group is calculated analogous to the previous case. We list the results in the following table:
    \[
    \begin{tabular}{|c|c|}
    \hline
    $H$ & $|\Aut(H,H\cap \langle a^2,b\rangle)|$\\\hline
    $D_4^{(2)}$ & $8$\\
    $\langle a^4,a^3b\rangle, \langle a^4,a^5b\rangle$ & $2$ \\
    $\langle ab\rangle, \langle a^3 b\rangle, \langle a^5 b\rangle, \langle a^7 b\rangle$ & $1$\\
    \hline
    \end{tabular}
    \]
    If $H\cong C_2$, then $H$-extensions have a unique quadratic subfield. If $H\cong V_4$, then the automorphisms of $H$ act transitively on the index $2$ subgroups. Thus counting isomorphism classes of $H$-extensions containing $\Q_2(i)$ is equivalent to counting isomorphism classes of $H$-extensions with $K^{H\cap \langle a^2,b\rangle} = \Q_2(i)$. If $H=D_4^{(2)}$, then $H\cap \langle a^2,b\rangle = \langle a^2\rangle$ is a characteristic subgroup of $H$. In this case, it is not sufficient to ask that $\Q_2(i)\subseteq K$, as there are other non-characteristic index $2$ subgroups of $\Gal(K/\Q_2)$.

    By adding up the contributions from each of the subgroups $H$, we get coefficients $1/2,1/2,1$ respectively for the sum over $K/\Q_2$ with $\Q_2(i)\subseteq K$ and $\Gal(K/\Q_2)\cong C_2,V_4,D_4$ respectively (with the extra condition $K^{ \langle a^2\rangle} = \Q_2(i)$ in the third case). This concludes the proof.
\end{proof}

\subsection{Proof of \Cref{thm:leading_constant}}\label{subsec:proof_of_1.3}

Loughran--Santens' leading coefficient is given by
\[
 c(\Q,T) = \frac{a(T)^{b(\Q,T)-1}|{\rm Br}_{\mathcal{M}}(BT)/{\rm Br}(\Q)| \tau\left(BT(\mathbb{A}_\Q)_{\mathcal{M}}^{\rm Br}\right)}{\#\widehat{T}^{G_\Q}(b(\Q,T)-1)!}.
\]
Incorporating the known values of $a(T)$ and $b(\Q,T)$, the predicted leading constant is
\begin{align*}
    c(\Q,T) =  \frac{|{\rm Br}_{\mathcal{M}}(BT)/{\rm Br}(\Q)| \tau\left(BT(\mathbb{A}_\Q)_{\mathcal{M}}^{\rm Br}\right)}{\#\widehat{T}^{G_\Q}}.
\end{align*}
The character group is $\widehat{T} = \Hom(T,\mu)$. As $T^{ab} \cong C_2\times C_2$ with the Galois action swapping coordinates, it follows that (as group schemes) $\widehat{T}\cong T^{ab}$, which has $2$ Galois fixed elements.  Thus,
\[
    c(\Q,T) = \frac{1}{2}|{\rm Br}_{\mathcal{M}}(BT)/{\rm Br}(\Q)| \tau\left(BT(\mathbb{A}_\Q)_{\mathcal{M}}^{\rm Br}\right).
\]
Now \Cref{prop:Br_M}, \Cref{prop:tamagawa_tame}, \Cref{prop:tamagawa_infty}, and \Cref{prop:tamagawa_2} imply that 
\begin{align*}
    c(\Q,T) &= \frac{1}{2} \cdot 1\cdot\frac{1}{2}\cdot\left(2^{-8/3} + 2^{-13/3} + 7\cdot 2^{-6}\right)(1-2^{-1}) \cdot \left(\prod_{p\ne 2} c_p\right)\\
    &= \frac{1}{4}\left(\prod_{p} c_p\right),
\end{align*}
with $c_p$ as in \Cref{thm:main}. Following \Cref{prop:fields_to_BT}, we see that $2c(\Q,T)$ is exactly the leading coefficient given by \Cref{thm:main}, proving \Cref{thm:leading_constant}.

\bibliography{proposalbib.bib} 
\bibliographystyle{amsalpha}

\end{document}